\documentclass[preprint]{imsart}

\RequirePackage{amsthm,amsmath,amsfonts,amssymb}
\RequirePackage[numbers]{natbib}

\usepackage{color}
\usepackage{verbatim}

\newcommand{\RR}{{\mathbb R}}
\newcommand{\ZZ}{{\mathbb Z}}
\newcommand{\NN}{{\mathbb N}}

\newcommand{\lm}{\lambda}

\newcommand{\ra}{\rightarrow}
\newcommand{\deq}{\stackrel{\rm d}{=}}

\newcommand{\qandq}{\quad\mbox{and}\quad}
\newcommand{\qifq}{\quad\mbox{if }}

\newcommand{\qforq}{\quad\mbox{for }}

\newcommand{\qasq}{\quad\mbox{as }}
\newcommand{\qinq}{\quad\mbox{in }}
\newcommand{\qforallq}{\quad\mbox{for all }}

\newcommand{\wt}{\widetilde}

\newcommand{\scdot}{\;\cdot\;}

\def\tinf{\rightarrow\infty}

\def\Ra{\Rightarrow}

\def \wh {\widehat}
\newtheorem{lemma}{Lemma}[section]
\newtheorem{corollary}{Corollary}[section]
\newtheorem{theorem}{Theorem}

\newtheorem{proposition}{Proposition}[section]
\newtheorem{remark}{Remark}[section]

\newtheorem{assumption}{Assumption}

\newcommand{\bm}{\boldsymbol}

\startlocaldefs

\endlocaldefs

\begin{document}

\begin{frontmatter}
\title{Infinite-Delay SFDE Limit of Many-Server Queues with Positively Dependent Service and Patience Times}
\runtitle{Infinite-Delay SFDE Limits}
\runauthor{O.\ Perry and L.\ Yu}

\begin{aug}
\author[A]{\fnms{Ohad}~\snm{Perry}\ead[label=e2]{operry@smu.edu}}
\and
\author[B]{\fnms{Lun}~\snm{Yu}\ead[label=e1]{yulun@cuhk.edu.cn}}
\address[A]{Department of Operations Research and Engineering Management, Southern Methodist University, Dallas, Texas 75205\printead[presep={,\ }]{e2}}

\address[B]{School of Data Sciences, The Chinese University of Hong Kong, Shenzhen, Shenzhen, China\printead[presep={,\ }]{e1}}
\end{aug}

\begin{abstract}
We establish a functional central limit theorem for many-server queueing systems operating under the square-root staffing rule, when the service and patience times of each customer are positively dependent. To analyze the limit process, and in particular, its ergodic properties, we present it as the restriction to $\RR_+$ of the unique strong solution to an infinite-delay stochastic functional differential equation (SFDE) defined on $\RR$. Key to our ergodicity results is a comparison principle for nonautonomous infinite-delay SFDEs, which is of independent theoretical interest, and is applicable to a broad class of stochastic delay systems. Thus, our paper also contributes to the literature on infinite-delay SFDEs by extending established ergodicity criteria from autonomous to nonautonomous settings.
  Our limit theorem further shows that square-root staffing does not, in general, ensure that the limit operates in the quality-and-efficiency-driven (QED) regime when service and patience times are dependent. In particular, the limit may be null recurrent or transient even though each prelimit system is ergodic. We characterize when ergodicity is preserved in the limit by identifying a simple necessary and sufficient condition, expressed in terms of two scalars: the square-root staffing parameter and a second parameter determined by the joint distribution of service and patience times. Finally, we establish limiting results for the sequence of diffusion-scaled stationary processes.
\end{abstract}



\end{frontmatter}


\section{Introduction}

We prove a functional central limit theorem (FCLT) in the many-server heavy-traffic regime for service systems with impatient customers, whose patience (for waiting in queue) is positively dependent on their individual service requirements. Such dependence has been documented empirically in a variety of settings, including contact centers \cite{reich2012offered}, hospitals \cite{chan2017impact} and restaurants \cite{de2017worth}, yet it is typically excluded from analytical models due to substantial technical challenges it creates. Indeed, even when the arrival process is Poisson and the marginal distributions of the service and patience times are exponential, the number-in-system process does not admit a finite-dimensional Markov representation when these two distributions are dependent, because realized service-times are a function of the respective delays in queue, and are therefore not exponentially distributed. On the other hand, an infinite-dimensional Markov representation via measure-valued processes introduces substantial technical difficulties, because a key martingale property used to establish functional weak limits relies on the independence of service and patience times; see \cite[Proposition 5.1]{kang2010fluid}. As noted in \cite[p.2211]{kang2010fluid}, the assumption of independence ``is a genuine restriction,'' and ``it would be of interest to consider the case of correlated service and patience times.''

It is significant that positive dependence between the patience and service times has substantial quantitative and qualitative effects on queueing performance, so that assuming independence may provide poor and highly misleading approximations when such dependence is present.
This was demonstrated for overloaded system in \cite{UnifiedFluid} and \cite{wu2018service} via fluid models and simulation, and was rigorously proved in our paper \cite{yu2022many} for critically loaded systems in the special case of perfectly correlated service and patience times. Specifically, in \cite{yu2022many} we have shown that when the marginal service and patience are perfectly correlated exponential random variables, the queue is asymptotically equivalent, under diffusion scaling, to the Halfin-Whitt limit for the $M/M/s$ (Erlang-C) queue, which has no abandonment.  This asymptotic equivalence implies that, when the traffic intensity approaches $1$ from above, the diffusion limit for the system with perfect correlation is transient (drifting to infinity w.p.1), despite the fact that all the systems in the pre-limit are ergodic. In this latter case, a lower-order fluid limit (LOF) was used in \cite{yu2022many} to prove that the sequence of stationary queue lengths scales like $n^{3/4}$.

\paragraph*{Summary of Main Results and Contribution}
In this paper, we prove an FCLT for general joint service-and-patience distributions with exponential marginals. Rather than characterizing the queueing dynamics (and their functional weak limit) via an infinite-dimensional Markovian framework, we employ a novel decomposition of the service times into the convolution of two independent random variables (see Lemma \ref{LemDecompose}) to obtain a one-dimensional limit process. That limit process is then identified as the restriction to $\RR_+$ of the unique strong solution to an infinite-delay stochastic functional differential equation (SFDE) defined on $\RR$. Loosely speaking, this representation via an infinite-delay SFDE ``compresses'' the history of the limit process up to any fixed time $t$ and projects it onto a single scalar. The infinite-delay formulation thus separates “state” from “history,” yielding an analytically tractable description of non-Markovian heavy-traffic behavior; see \S \ref{secSFDE} below.

The infinite-delay representation is particularly advantageous for the analysis of stationary behavior, because ergodicity can be established via Lyapunov drift arguments for a single coordinate. Nevertheless, direct Lyapunov stability analysis is precluded in our setting because the limiting infinite-delay SFDE is nonautonomous, with drift specified by a time-varying functional operator. To address this difficulty, we prove a comparison principle for nonautonomous infinite-delay functional differential equations, which enables a pathwise coupling between the limiting nonautonomous SFDE and an autonomous infinite-delay SFDE, where the difference between the two processes diminishes with time.
Another difficulty is that existing sufficient conditions for ergodicity, as in \cite{SFDE}, are not satisfied for the coupled autonomous infinite-delay SFDE. We therefore employ the comparison principle once again to provide stochastic-order upper and lower sample-path bounds, for which a Lyapunov drift condition can be derived.

Finally, we establish asymptotic results for the sequence of stationary distributions under diffusion scaling: (i) When the limit process is ergodic, its stationary distribution is the weak limit of the diffusion-scaled stationary distributions; specifically, the order in which the limits are taken (whether $n$ or $t$ are taken to infinity first), is immaterial.
(ii) When the limit process is null recurrent or transient, the sequence of expected values of the diffusion-scaled stationary distributions diverges.

\subsection{Preliminaries}
We now present background material used throughout the paper. In \S \ref{secSRS} we review the square-root staffing (SRS) rule and the resulting diffusion limits for the $M/M/n$ (Erlang-C) and $M/M/n+M$ (Erlang-A) queues, which give rise to the Halfin-Whitt regime, also known as the quality-and-efficiency (QED) regime. These diffusion limits also emerge in our setting in important special cases; see \S \ref{SecSC}. In \S \ref{secSRSdep} we summarize previously established asymptotic result for systems with dependence operating under SRS. Finally, in \S\ref{secSFDE} we provide a brief background on infinite-delay SFDEs and the phase space on which their associated history (segment) process is defined.

\subsubsection{Square-Root Staffing and the QED Regime} \label{secSRS}
Consider a sequence of single-pool systems indexed by the number of agents $n$, assuming the agents and the customers are statistically homogeneous.
Let $\lm^n$ denote the arrival rate to system $n$ and let $1/\mu$ denote the mean service time of a customer (the latter does not scale with the system).
The square-root staffing rule for this sequence stipulates that the number of agents and the arrival rate satisfy the asymptotic relation
\begin{equation} \label{Square root}
\lim_{n\tinf} \sqrt{n}(1-\rho^n) = \beta, \qforq \beta \in \RR,
\end{equation}
where $\rho^n := \lm^n/(n\mu)$ is the traffic intensity to system $n$. Throughout the paper we normalize time by the service rate by taking $\mu = 1$.

\paragraph*{The Erlang-C Model}
In the Erlang-C special case, which has Poisson arrivals, exponentially distributed service times and infinitely patient customers (so that there is no abandonment), let $X^n_C := \{X^n_C(t) : t \ge 0\}$ denote the number-in-system process, and let $\wh X^n_C := \{\wh X^n_C(t) : t \ge 0\}$ denote its diffusion-scaled version;
\begin{equation}
\wh X^n_C(t) := n^{-1/2}(X^n_C(t) - n), \quad t \ge 0.
\end{equation}
Theorem 2 in \cite{halfin1981heavy} states that, if
$\wh X^n_C(0) \Ra X_C(0)$ in $\RR$, then $\wh X^n_C \Ra X_C$ uniformly on compact time intervals as $n\tinf$, where $X_C := \{ X_C(t) : t \ge 0\}$ is the unique strong solution to the stochastic integral equation
\begin{equation}
    \label{EqDiffusionC}
    X_C(t)=X_C(0)-\beta t+\int^t_0X_C(s)^-ds+\sqrt{2}B(t),
\end{equation}
with $B : = \{B(t) : t \ge 0\}$ denoting a standard Brownian motion. The diffusion limit $X_C$ is ergodic if and only if $\beta > 0$. 

\paragraph*{The Erlang-A Model}
When customers have exponentially distributed patience with mean $1/\theta < \infty$ that is independent of all other random variables in the model, so that the Erlang-A queue is considered, $\beta$ in \eqref{Square root} can be taken to be nonnegative, because the systems are stable for any value of $\rho^n$ due to abandonment.

Let $X_A^n(t)$ denote the number-in-system process in a sequence of Erlang-A models, constructed similarly to the sequence of Erlang-C systems above, and let
$$\wh X^n_A(t) := n^{-1/2}(X^n_A(t) - n), \quad t \ge 0.$$
Theorem 2 in \cite{Garnett02} proves that, if \eqref{Square root} holds with $\beta \in (-\infty, \infty)$, and in addition, $\wh X_A^n(0) \Ra X_A(0)$ in $\RR$
for some random variable $X_A(0)$, then $\wh X^n_A \Ra X_A$ uniformly over compact time intervals as $n\tinf$, where $X_A$ is the unique strong solution to the stochastic integral equation
\begin{equation}   \label{EqDiffusionA}
    X_A(t)=X_A(0)-\beta t-\theta\int^t_0 X_A(s)^+ds+\int^t_0X_A(s)^-ds+\sqrt{2}B(t).
\end{equation}
Note that the Halfin-Whitt diffusion characterized in \eqref{EqDiffusionC} can be considered as a special case of of the Garnett diffusion characterized in \eqref{EqDiffusionA} when $\theta = 0$.

\paragraph*{The QED Regime}
The diffusion limits in \eqref{EqDiffusionC} and in \eqref{EqDiffusionA} imply that, for large $n$, the number of customers in the system in either the Erlang-C (when it is positive recurrent) and the Erlang-A system is smaller than the number of agents $n$ over non-negligible time intervals, even though the number of idle agents is negligible with respect to $n$ at any time. Thus, under SRS, the system operates efficiently, in the sense that almost all service capacity is utilized at all times, yet customers receive a high-quality of service, in the sense that waiting time are asymptotically negligible, and a non-negligible proportion of the customers enter service immediately upon arrival. When these two characteristics are satisfied simultaneously for a sequence of queueing systems, the sequence is said to satisfy the Halfin-Whiit, or QED, limiting regime.

\subsubsection{Systems with Positive Dependence Operating Under SRS} \label{secSRSdep}

It is significant that the QED regime holds asymptotically under much more general distributional assumptions than those taken in \cite{halfin1981heavy} and \cite{Garnett02}, as long as the systems' primitives, and in particular the service and patience times, are independent; see \cite{kaspi2013spde} and references therein. However, as we demonstrated in \cite{yu2022many}, this need not be the case when service and patience times are positively dependent. In particular, when these two random variables are perfectly correlated, the number-in-system process converges weakly to the Halfin-Whitt diffusion, {\em as if there was no customer abandonment}. Thus, if $\beta$ in \eqref{Square root} is negative, the limiting process is transient, even though each system along the sequence can be shown to be ergodic. To approximate the stationary distribution of such systems, we established a {\em lower-order fluid limit}, obtained as the weak limit under spatial scaling by $n^{3/4}$, and proved that its unique stationary point is the weak limit of the sequence of properly scaled stationary distributions. It then follows that the queues in systems with perfectly correlated service and patience times are of order $n^{3/4}$ if the SRS rule is employed with $\beta < 0$. In this case, the system does not operate in the QED regime, but rather in the efficiency driven (ED) regime, under which the probability that an arrival has to wait for service approaches $1$ as $n\tinf$.

More general settings are considered in \cite{yu2025near}, where we analyze systems with positively dependent service and patience times for which the following {\em dependency scalar} exists.
\begin{equation} \label{gamma}
    \gamma:=\lim_{w\ra0}\frac{\mu E[S1\{T\le w\}]}{\theta w}=\lim_{w\ra0}\mu E[S|T=w]\in[0,1].
\end{equation}
Although no functional limit theorems are proved in \cite{yu2025near}, it is shown that systems with positively dependent service and patience times operate in the QED asymptotic regime if $\beta>0$ or if $\gamma>0$. (Note that $\gamma = 0$ in the perfectly correlated case, and $\gamma = 1$ in the independent case.) In \cite{yu2025near} we conjectured that the opposite is also true, namely that the system operates in the ED regime when $\beta\le0$ and $\gamma=0$. In this work, this conjecture is rigorously verified as a corollary to the FCLT that we prove.

\subsubsection{Infinite-Delays SFDEs and the Phase Space} \label{secSFDE}

In its basic form, an (autonomous) infinite-delay SFDE is a stochastic equation of the form
\begin{equation} \label{SFDEgen}
    d \mathcal{X}(t)=\mathcal{A}(\bm x_t)dt+ \mathcal{B}(\bm x_t)dB(t)
\end{equation}
where $\bm x_t:=\{\mathcal X(t+s): -\infty < s \le 0\}$ is the full history of $\mathcal X$ up to time $t\ge0$, $B$ is a standard Brownian motion, and $\mathcal{A}$ and $\mathcal B$ (the functionals of the SFDE) are Borel measurable mappings to $\RR$ from an appropriate {\em phase space}.

Let $\mathcal F_t := \sigma \{B(u) : 0 \le u \le t\}$ denote the natural filtration, assuming without loss of generality that it satisfies the usual conditions, and set $\mathcal F_t = \mathcal F_0$ for $-\infty < t \le 0$. For $C(\RR_-)$ denoting the space of continuous functions from $\RR_- := (-\infty, 0]$ to $\RR$ and a given initial condition $\bm x_0 = \varphi \in C(\RR_-)$, an $\mathcal F_t$-adapted process $\mathcal X$ is a strong solution to \eqref{SFDEgen} with initial data $\varphi$, if $\mathcal X(t) = \varphi(t)$ for $-\infty < t \le 0$, and
\begin{equation*}
    \mathcal X(t) = \varphi(0) + \int_0^t \mathcal A(x_s) ds + \int_0^t \mathcal B(x_s)dB(s) ~~ w.p.1, \quad t \ge 0.
\end{equation*}

\paragraph*{The Phase Space of Fading Memory} Because the evolution of a solution to \eqref{SFDEgen} depends on its full history at any time $t$, the process must possess a ``fading memory'' in order for it to be ergodic, and it must therefore be analyzed on an appropriate {\em phase space}.  As in \cite{SFDE} and \cite{wang2022stochastic}, we take the phase space to be
\begin{equation} \label{Cr}
    C_r := \left\{\psi \in C(\RR_-) : \sup_{s \in \RR_-} e^{r s} |\psi(s)| < \infty\right\},
\end{equation}
for a given $r > 0$. (The value of $r$ that we take is specified in \eqref{r_value} in \S\ref{secSFDErep}.)
Letting $\|\psi\|_{C_r} := \sup_{s \in \RR_-} e^{r s} |\psi(s)|$, the normed-space $(C_r, \|\cdot\|_{C_r})$ is a Polish Banach space; see, e.g., \cite{wang2022stochastic}. Note that convergence in $C_r$ holds in the topology induced by the norm $\|\cdot\|_{C_r}$.
Clearly, if $\mathcal X$ is a strong solution to \eqref{SFDEgen} with initial data $\bm x_0$ that is an element of $C_r$, then $\bm x_t\in C_r$ for all $t\ge0$. The $C_r$-valued process $\{\bm x_t\}:=\{\bm x_t: t\ge0\}$ is called the {\em segment process} of $\mathcal X$.

\begin{remark}[The Initial Condition]
{\em A key challenge in establishing a stochastic-process limit for a queueing model as an infinite-delay SFDE is to handle the discrepancy between the initialization conditions of the pre-limit systems and the limiting infinite-delay SFDE. Specifically, to provide a full description of the initial condition for the queueing systems, one must specify the number of customers that are initially in service, the time each of them spent waiting in queue, and their elapsed service times. Unfortunately, this information does not capture the entire history of the state process, as required in order to initialize an infinite-delay SFDE.
To circumvent this issue, the limit we establish is such that its infinite history at time $0$ is irrelevant to its evolution beyond time $0$.
Correspondingly, we introduce an auxiliary process to characterize how the initial condition of each queueing system in the pre-limit influences its subsequent evolution, resulting in time-dependent (nonautonomous) limiting dynamics.}
\end{remark}

\subsection{Related Literature} \label{secLit}

Three main challenges arise in establishing many-server heavy-traffic limits in non-Markovian settings: (i) identifying an appropriate Markovian representation of the system from which a weak limit can be derived; (ii) proving that the limit process is ergodic, and hence converges to a unique invariant distribution; and (iii) showing that this invariant distribution coincides with the limit of the stationary distributions of the scaled Markov processes.

It is significant that these three challenges need to each be addressed separately. Indeed, the Markov property of the prelimit processes in \cite{kaspi2013spde} is lost in the limit, making it difficult to establish ergodicity of the limit process, so that both problems (ii) and (iii) remain unsolved in this setting. To circumvent this problem, a different Markov representation of the prelimit processes is used in \cite{aghajani2019ergodicity}, and a diffusion model is proposed as an approximation and shown to be ergodic. The invariant distribution of that diffusion model is shown to be the limit of the stationary distributions of the underlying sequence of $GI/GI/n$ systems in \cite{aghajani2020limit}.
The measure-valued techniques in \cite{kaspi2013spde} for the $GI/GI/n$ model were used to prove a functional weak law of large numbers (FWLLN) for the $GI/GI/n+GI$ model in \cite{kang2010fluid}, but have not yet been used to prove an FCLT for this model. The difficulties in the measure-valued framework of proving that the state process of the $GI/GI/n+GI$ is ergodic and that the sequence of scaled stationary distributions is tight, {\em even under fluid scaling}, is made apparent in \cite{kang2012asymptotic}, which proves these two challenging results. Fluid limits derived via the measure-valued approach have also been used to analyze scheduling in multiclass overloaded systems in \cite{puha2019scheduling}, and to approximate matching queues in \cite{aveklouris2024fluid}, and a single-server processor-sharing queue in \cite{gromoll2002fluid}. Finally, a FWLLN and an FCLT for the $M/GI/\infty$ queue were derived in \cite{decreusefond2008functional} via a point measure-valued process.

The evolution of many-server queues with generally distributed service times can be characterized via history-dependent descriptors. Such a descriptor was first employed in \cite{reed2009g}, which proved an FCLT for the $GI/GI/n$ queue, and characterized the limit process as the unique solution to a one-dimensional delayed equation.
An FCLT for $G/GI/n+GI$ system under SRS, where the limit was also shown to solve a delayed equation, was established in \cite{mandelbaum2012queues}; see also \cite{huang2016unified}. It is significant that stationarity and ergodicity properties of those (non-Markov) limit processes are unknown.

An alternative approach to non-Markovian many-server queues is based on the two-parameter representation introduced in \cite{whitt2006fluid} for the fluid model of the $G/GI/n+GI$ queue, and subsequently developed in a variety of settings. Particularly relevant to the present work are \cite{liu2014many}, which establishes an FCLT for the $G_t/M/s_t + GI$ queue (having time-varying arrival process, exponential service times, time-varying staffing levels, and a generally distributed patience distribution that is independent of the service requirement), and \cite{pang2013two}, which proves an FCLT for an infinite-server queue with dependent service times. See also references therein.

When service and patience times are dependent random variables, the evolution of the process at any time $t$ depends both on the delay and the elapsed service time of every customer that is in service at $t$.
Therefore, neither the measure-valued representation in the papers cited above, nor the full service-history representation as in \cite{mandelbaum2012queues} provide sufficient state descriptors for the instantaneous dynamics. The additional complexity due to the dependence also renders the analysis of ergodicity for the limit process more challenging under either representation.

\paragraph*{Systems with Dependent Service and Patience Times} To the best of our knowledge, the only works that consider systems with dependent service and patience times under square-root staffing are \cite{yu2022many} and \cite{yu2025near}, with \cite{yu2022many} being the only one to establish limit theorems in this setting, including a diffusion limit, a lower-order fluid limit, and limits for the stationary distributions.
Related contributions include \cite{wu2018service}, which developed a stationary fluid model to approximate the stationary distribution of overloaded systems with such dependence, and \cite{UnifiedFluid}, which proposed a unified fluid model—--characterized as the unique solution to a system of partial differential equations—--to approximate the dynamics of systems in which service times depend on customer patience, delay, or both. In addition, \cite{wu2022service} established a strong form of distributional equivalence between these two dependence mechanisms. Finally, \cite{bodas2024useful} derives bounds for functionals of the workload process in a single-server queue with dependent service and patience times and a time-varying arrival process.

\subsection{Notation and Organization}

\paragraph*{Notation}
All the random elements are defined on a complete probability space $(\Omega, \mathcal F, P)$; expectation with respect to $P$ is denoted by $E$.
We let $\RR$ and $\ZZ$ denote the sets of real numbers and integers, respectively, with $\RR_+ := [0,\infty)$, $\ZZ_+ := \ZZ \cap \RR_+$ denoting the nonnegative integers, and $\NN := \ZZ-\{0\}$ denoting the set of strictly positive integers.
For $k \in \NN$, we let $\RR^k$ denote the space of $k$-dimensional vectors with real components. For a set $A$, we denote by $C(A)$ the space of continuous functions from $A$ to $\RR$. We let $D$ denote the space of right-continuous functions from $\RR_+$ to $\RR$ with left limits everywhere, endowed with the $J_1$ topology. For a process $x \in D$, we let $\|x\|_t := \sup_{s\in[0,t]} |x(s)|$ denote the usual supremum norm (not to be confused with the norm $\|\cdot\|_{C_r}$ on the phase space $C_r$, as defined in \S \ref{secSFDE}), and $x(t-):=\lim_{s\uparrow t} x(s)$ denote the left limit of $x$ at $t>0$.
We denote by $\eta\in C(\RR_+)$ the identity process, i.e., $\eta(t)=t$, and for a process $Z\in D$, $\int^\eta_0Z(s)ds$ represents the process $\{\int^t_0X(s)ds:t\ge0\}$.

Let $\Ra$ denote convergence in distribution of a sequence of random elements in the space where they are defined, and $\deq$ denote equality in distribution.
Let $\le_{st.}$ denote the usual stochastic order, namely, for two random variables $X$ and $Y$, we write $X\le_{st.} Y$ if $P(X>x)\le P(Y>x)$ for all $x \in \RR$. When $X$ and $Y$ are random elements in $D$, $X \le_{st.} Y$ represents sample-path stochastic order, i.e., there exists a probability space on which two processes $\bar X$ and $\bar Y$ can be defined, such that $\bar X(t) \le \bar Y(t)$ w.p.1 for all $t \ge 0$, with $\bar X \deq X$ and $\bar Y \deq Y$.

For two sequence of positive real numbers $\{a^n : n \in\ZZ_+\}$ and $\{b^n : n\in\ZZ_+\}$, we write $b^n=o(a^n)$ if $b^n/a^n\ra0$ as $n\tinf$.
For a sequence of random variables $X^n\in \RR$ and $Z^n\in D$, we write $X^n=o_P(a^n)$ and $Z^n=o_P(a^n)$ if $X^n/a^n \Ra 0$ and $\|Z^n/a^n\|_t\Ra 0$ for all $t\ge0$, respectively.

We let $x^+:=\max\{x,0\}$ and $x^-:=-\min\{x, 0\}$ for $x\in\RR$.
For $x$, $y\in\RR$ we let $x\wedge y:=\min\{x,y\}$ and $x\vee y:=\max\{x,y\}$.
Moreover, we let the latter ``min'' and ``max'' operators $\wedge$ and $\vee$ have higher precedence than multiplication, so that $xy\wedge z=x(y\wedge z)$,
and in particular, $x+y\wedge z = x+(y\wedge z)$, for $x, y, z \in \RR$.

\paragraph*{Organization} The rest of the paper is organized as follows.
We describe the model in \S\ref{secModel}. The limit process, the corresponding infinite-delay SFDE representation, and time-asymptotic behavior of the limit are studied in \S \ref{secLimit}. The FCLT and limiting results for the stationary distributions are stated and discussed in \S \ref{secConverge}. The ergodicity results of the limit process are proved in \S \ref{secErgo}, where the comparison principle for nonautonomous infinite-delay SFDEs is also stated in proved. We prove the FCLT in \S \ref{secProof}, the limiting results for the stationary distribution in \S \ref{SecStatConv}, and conclude with a summary of the paper in \S \ref{secConclusion}.
The proofs of supporting lemmas, together with additional supporting results, appear in an appendix.

\section{The Model} \label{secModel}

We consider a system with a single class of customers that arrive according to a Poisson process with rate $\lambda$ and are served by a pool of $n$ statistically homogeneous agents. We denote this system by $M/M_P/n+M_P$, where the first $M$ stands for the Poisson arrival process, the first $M_P$ stands for the service-time distribution, which is assumed to be marginally exponential, $n$ is the number of agents in the pool, and $+M_P$ denotes the marginally exponentially distributed patience times of customers in queue; the subscript $P$ indicates that the service and patience times are positively dependent, as in Assumption \ref{assPDS} below.
In particular, we assume that customer $i$ arrives with a service requirement $s_i$ and patience for waiting $t_i$, such that $\{(s_i,t_i) : i \ge 1\}$ is a sequence of independent and identically distributed (i.i.d.) bivariates.
Let $(S, T)$ denote a bivariate having the marginal and joint distributions as this sequence.
We assume that $S$ and $T$ are exponential random variables with means $1$ and $1/\theta$, respectively; in particular, time is normalized by the mean service time.

A natural way to model positive dependence between $S$ and $T$ is through joint distributions in which larger values of $S$ are associated with stochastically larger values of $T$. More precisely, we require that if the service requirement of one customer exceeds that of another, then the corresponding patience time is stochastically larger. We formalize this notion using positive dependence via stochastic order (PDS), as in \cite{block1985concept}.

\begin{assumption}[PDS] \label{assPDS}
$(S,T)$ is PDS, namely,
        \begin{equation}
        \label{EqPDS}
	  P(T>w|S=s_2)\ge P(T>w|S=s_1), \qforallq s_2\ge s_1\ge0 \quad \text{and } w\ge0.
        \end{equation}
\end{assumption}

A second natural notion of positive dependence is that a customer in service is less likely to depart immediately after spending $s$ time units in service if that customer experienced a delay prior to entering service. This notion of dependence was formalized in  \cite{yu2025near} by assuming that the conditional hazard rate of $S$, conditioned on the event $\{T > w\}$, is bounded above by $1$. (Recall that $S$ is exponentially distributed with mean $1$, so that its marginal hazard function is equal to $1$.)
We now show that this latter notion of positive dependence follows from PDS.
To this end, let
\begin{equation*}
  g(s|T>w):=\frac{P(T>w|S=s)e^{-s}}{P(T>w)}.
\end{equation*}
Since
\begin{equation*}
    P(S\le s|T>w)=\int^s_0g(u|T>w)du \qforallq (s,w)\in \RR^2_+,
\end{equation*}
we can consider the function
\begin{equation*}
    h_S(s|T> w):=\frac{g(s|T>w)}{P(S>s|T>w)}=\frac{P(T>w|S=s)e^{-s}}{P(S>s,T>w)}
\end{equation*}
to be the {\em conditional hazard function} of $S$ given $\{T>w\}$.

\begin{lemma}
    \label{LemHazard}
   $h_S(s|T>w) \le 1$ for all $(s,w)\in \RR^2_+$.
\end{lemma}

{\em Proof.}
It follows from \eqref{EqPDS} and the equality
\begin{align}
\label{EqTailsw}
    P(S>s, T>w)
    =\int^\infty_sP(T>w|S=u)e^{-u}du, \qforallq (s, w)\in \RR^2_+,
\end{align}
that
\begin{equation}
\label{EqTailsw2}
    P(S>s, T>w)\ge P(T>w|S=s)\int^\infty_se^{-u}du = P(T>w|S=s)e^{-s},
\end{equation}
implying the statement of the lemma.
\hfill$\square$

We further assume that $(S,T)$ are {\em locally} jointly continuous in a neighborhood of $(s,0)$ for all $s > 0$. We emphasize that we do not assume that $S$ and $T$ are jointly absolutely continuous, namely, we do not assume that there exists a joint probability density function (pdf) for $(S,T)$.

\begin{assumption} \label{assDensity}
           There exists an open neighborhood $\Gamma \subset \RR^2_+$ of $\{(s, 0): s>0\}$ and a continuous function $f: \Gamma \rightarrow \RR_+$, such that
           \begin{align} \label{eqDensity}
	  P( (S,T)\in A)=\iint_A f(s,t)dsdt, \quad \text{for any Borel set } A \subseteq \Gamma.
        \end{align}

Further,
    \begin{equation} \label{K}
    \limsup_{s\ra 0^+}f(s,0)\le K, \quad \text{for some } K > 0.
    \end{equation}
        \end{assumption}
\noindent We refer to the function $f$ in Assumption \ref{assDensity} as the {\em local density} of $(S,T)$.

Note that Assumption \ref{assDensity} holds for $(S,T)$ with a joint pdf that satisfies \eqref{K}, but it also holds in greater generality.
For a concrete example, consider the case in which $S$ and $T$ are perfectly correlated, so that $S$ is exponentially distributed with mean $1$ and $T = \theta S$.
Let
\begin{equation*}
    g(s,t) =
\begin{cases}
    e^{-s} & s \ge 0 \text{ and } t = \theta s; \\
    0 & \text{otherwise},
\end{cases}
\end{equation*}
and define the measure $\mu(A) := \int_\RR \mathbf{1}_A(s, \theta s) ds$, where $A \subset \RR^2_+$ is Borel-measurable, and $\mathbf{1}_A(s,t)$ denotes the indicator function that is equal to $1$ if $(s,t) \in A$ and to $0$ otherwise. Then the joint distribution of $(S,T)$ is absolutely continuous with respect to $\mu(\cdot)$, and for any Borel set $A \subset \RR^2_+$,
\begin{equation*}
    P((S,T) \in A) = \int_A g(s,t) d\mu(s,t) = \int_{\RR_+} e^{-s} \mathbf{1}_A(s, \theta s)ds.
\end{equation*}
Now, since $g$ is equal to $0$ in a neighborhood of the strictly positive $s$-axis, Assumption \ref{assDensity} is trivially satisfied for any number $K > 0$, with $f$ denoting the restriction of $g$ to the open set $\Gamma := \{(s,t) : 0 < s, 0 \le t < \theta s\} \subset \RR^2_+$, so that $f = 0 \eta$.



We next prove that the dependency scalar $\gamma$ in \eqref{gamma} exists and can be characterized via the local density $f$.
\begin{proposition}
    \label{PropGamma}
     The dependency scalar $\gamma$ in \eqref{gamma} exists and satisfies
      \begin{equation}
      \label{Eqgamma}
\gamma={1 \over \theta}\int^\infty_0sf(s,0)ds\in[0, 1].
      \end{equation}
\end{proposition}

The proof of Proposition \ref{PropGamma} builds on the following technical result.
\begin{lemma}
\label{LemMonotonef}
      The function $s\mapsto e^sf(s, 0)$ is nonincreasing on $(0, \infty)$.
\end{lemma}
{\em Proof.}
It follows from Assumption \ref{assDensity} that $(u,w)\mapsto P(S>u, T>w)$ is continuously differentiable with respect to $u$ and $w$ in a neighborhood of $(s,0)$ for any $s > 0$. By \eqref{EqTailsw} and the fact that $P(S>s)=e^{-s}$,
\begin{align*}
    e^s f(s,0) &= e^s \lim_{w\ra 0^+}w^{-1}\Big(\frac{\partial P(S>s, T>w)}{\partial s}-\frac{\partial P(S>s, T>0)}{\partial s}\Big)
    \\
    &=\lim_{w\ra 0^+}\frac{1-P(T>w|S=s)}{w},
\end{align*}
Since $(S,T)$ is PDS by Assumption \ref{assPDS}, \eqref{EqPDS} implies that, for any $w>0$, the map $s\mapsto w^{-1}(1-P(T>w|S=s))$ is non-increasing in $s$.
Thus, the function $s\mapsto e^{s}f(s,0)$ is the pointwise limit of a sequence of non-increasing functions, and is therefore a non-increasing function of $s$ on $(0, \infty)$ as well.
\hfill$\square$

{\em Proof of Proposition \ref{PropGamma}.}
We first prove the equality in \eqref{Eqgamma} and then show that $\gamma \in [0,1]$. To prove the equality, we establish the following two inequalities:
\begin{align}
\label{Eqgamma1}
  \liminf_{w\ra 0^+} \frac{E[S1\{T\le w\}]}{\theta w}&\ge {1 \over \theta} \int^{\infty}_0 sf(s,0)ds \qandq\nonumber \\
  \limsup_{w\ra 0^+} \frac{E[S1\{T\le w\}]}{\theta w}
  &\le {1 \over \theta}\int^{\infty}_0 sf(s,0)ds.
\end{align}
For the first inequality in \eqref{Eqgamma1}, note that for any $\varepsilon>0$,
\begin{equation*}
    \liminf_{w\ra 0^+} \frac{E[S1\{T\le w\}]}{\theta w}\ge \liminf_{w\ra 0^+} \frac{E[S1\{S\in[\varepsilon, \varepsilon^{-1}], T\le w\}]}{\theta w}.
\end{equation*}
It follows from Assumption \ref{assDensity} that there exist $t_\varepsilon>0$, such that the local density $f$ is continuous on the set $[\varepsilon, \varepsilon^{-1}]\times [0, t_\varepsilon]\subseteq \Gamma$. Therefore,
\begin{equation*}
    E\big[S1\{S\in[\varepsilon, \varepsilon^{-1}], T\le w\}\big]=\int^{\varepsilon^{-1}}_\varepsilon\int^w_0 sf(s,t)dtds,\quad \text{for } w\in[0,t_\varepsilon],
\end{equation*}
so that
\begin{equation}
\label{Eqgamma2}
    \lim_{w\ra 0^+}\frac{E\big[S1\{S\in[\varepsilon, \varepsilon^{-1}], T\le w\}\big]}{\theta w} = {1 \over \theta}\int^{\varepsilon^{-1}}_\varepsilon sf(s,0)ds, \qforallq \varepsilon>0.
\end{equation}
It follows that
\begin{equation*}
\liminf_{w\ra 0^+} \frac{E[S1\{T\le w\}]}{\theta w}\ge \int^{\varepsilon^{-1}}_\varepsilon sf(s,0)ds,\qforallq \varepsilon>0,
\end{equation*}
and the first inequality in \eqref{Eqgamma1} follows upon taking $\varepsilon\ra0$.

To prove the second inequality in \eqref{Eqgamma1}, observe that \eqref{Eqgamma2} implies that, for all $\varepsilon>0$,
\begin{align}
\label{Eqgamma3}
    \limsup_{w\ra 0^+} \frac{E[S1\{T\le w\}]}{\theta w}
    \le& {1 \over \theta}\int^{\infty}_0 sf(s,0)ds+\limsup_{w\ra 0^+}\frac{E\big[S1\{S\not\in[\varepsilon, \varepsilon^{-1}], T\le w\}\big]}{\theta w}.
\end{align}
Our goal is to show that the second term on the right-hand side (RHS) of \eqref{Eqgamma3} converges to $0$ as $\varepsilon\ra0$. To this end, note that
\begin{equation*}
    \limsup_{w\ra 0^+}\frac{E\big[S1\{S<\varepsilon, T\le w\}\big]}{\theta w}\le \varepsilon \limsup_{w\ra 0^+}\frac{P(T<w)}{\theta w}=\varepsilon,
\end{equation*}
where the equality follows from the fact that $T$ is exponentially distributed with rate $\theta$. In addition,
\begin{align}
    E\big[S1\{S>\varepsilon^{-1}, T\le w\}\big]
    &=E\big[SE[1\{T\le w\}|S]1\{S>\varepsilon^{-1}\}\big]\nonumber\\
    &= \int^\infty_{\varepsilon^{-1}} sP(T\le w|S=s)e^{-s}ds\nonumber\\
    &\le P(T\le w|S=\varepsilon^{-1}]\int^\infty_{\varepsilon^{-1}}se^{-s}ds \nonumber \\
    & = P(T\le w|S=\varepsilon^{-1})(\varepsilon^{-1}-1)e^{-\varepsilon^{-1}},\qforallq \varepsilon>0,
    \label{EqExpTail}
\end{align}
where the inequality follows from Assumption \ref{assPDS}.
Using Assumption \ref{assPDS} again, we have
\begin{align}
\label{EqExpTail2}
    &P(T\le w|S=\varepsilon^{-1})\le \frac{\int^{\varepsilon^{-1}}_0 P(T\le w|S=s)e^{-s}ds}{\int^{\varepsilon^{-1}}_0e^{-s}ds}
    =\frac{P(T\le w, S\le \varepsilon^{-1})}{1-e^{-\varepsilon^{-1}}}
    \le \frac{P(T\le w)}{1-e^{-\varepsilon^{-1}}},
\end{align}
for all $\varepsilon>0$. As a result,
\begin{equation*}
    \limsup_{w\ra 0^+}\frac{E\big[S1\{S>\varepsilon^{-1}, T\le w\}\big]}{\theta w}\le \frac{(\varepsilon^{-1}-1)e^{-\varepsilon^{-1}}}{1-e^{-\varepsilon^{-1}}}\limsup_{w\ra 0^+} \frac{P(T\le w)}{\theta w}=\frac{\varepsilon^{-1}-1}{e^{\varepsilon^{-1}}-1},
\end{equation*}
for all $\varepsilon>0$.
To summarize, we have shown that
\begin{align*}
    &\limsup_{w\ra 0^+}\frac{E\big[S1\{S\not\in[\varepsilon, \varepsilon^{-1}], T\le w\}\big]}{\theta w} \nonumber \\
    & \le \limsup_{w\ra 0^+}\frac{E\big[S1\{S<\varepsilon, T\le w\}\big]}{\theta w}+\limsup_{w\ra 0^+}\frac{E\big[S1\{S>\varepsilon^{-1}, T\le w\}\big]}{\theta w}\\
    & \le \varepsilon+\frac{\varepsilon^{-1}-1}{e^{\varepsilon^{-1}}-1} \rightarrow 0 \qasq \varepsilon \rightarrow 0. \nonumber
\end{align*}
Hence, taking the limit as $\varepsilon \ra 0$ in \eqref{Eqgamma3}
gives the second inequality in \eqref{Eqgamma1}, and \eqref{Eqgamma} follows.

Since $\gamma\ge0$ trivially, it remains to show that $\gamma\le 1$. To this end, observe that
\begin{align*}
    E[S1\{T>w\}]&=\int^\infty_0 P(S>u, T>w)du\\
        &\ge\int^\infty_0 P(T>w|S=u)e^{-u}du
    =P(T>w)=e^{-\theta w},
\end{align*}
where the inequality follows from \eqref{EqTailsw2}.
Together with the fact that $E[S]=1$, we have that
\begin{equation*}
    \gamma=\lim_{w\ra 0^+}\frac{E[S1\{T\le w\}]}{\theta w}= \lim_{w\ra 0^+}\frac{E[S]-E[S1\{T>w\}]}{\theta w}\le \limsup_{w\ra 0^+} \frac{1-e^{-\theta w}}{\theta w}=1.\quad\square
\end{equation*}

\section{The Limit Process} \label{secLimit}

To prove the FCLT, we consider a sequence of $M/M_P/n+M_P$ systems indexed by the number of servers $n$. We assume that the The bivariate $(S, T)$ is fixed along the sequence, and is therefore independent of $n$, and that the arrival rate $\lambda^n$ to system $n$ is such that SRS holds, namely,
\begin{equation}
  \label{EqSquareroot}
  \beta^n:=n^{-1/2}(n-\lambda^n)\ra\beta\in\RR \qasq n\tinf, \quad \text{for some } \beta \in (-\infty, \infty).
\end{equation}
Let $X^n(t)$ denotes the total number of customers in system $n$ at time $t$ (waiting in queue and in service) and let $X^n := \{X^n(t) : t\ge 0\}$.
We denote the corresponding diffusion-scaled process by $\wh X^n$, i.e.,
\begin{equation}
\label{EqXhat}
\wh X^n(t):=n^{-1/2}(X^n(t)-n), \quad t\ge 0.
\end{equation}
Our main result proves that, under an appropriate regularity condition for the initial state, $\wh X^n \Ra X$ in $D$ as $n\tinf$, for some process $X \in C$, which we characterize below. Since the descriptor of the initial state requires a careful and lengthy construction, we defer the formal FCLT statement to
\S\ref{secConverge} (see Theorem \ref{ThmFCLTG}) and begin with a study of the limit process $X$. In particular, we first characterize $X$ as the unique strong solution to an integral equation in \S\ref{secLimitX}, and then make a connection between this integral equation and an infinite-delay SFDE in \S\ref{secSFDErep}. An important relation between $X$ and the Halfin-Whitt diffusion $X_C$ in \eqref{EqDiffusionC} and the Garnett diffusion $X_A$ in \eqref{EqDiffusionA} is given in Corollary \ref{CorHW}.

The limit process $X$ is characterized via the parameters $\theta$ and $\beta$ (the latter being a function of the arrival and service rates), the dependencey scalar $\gamma$, and the local density $f$, via the function $\phi: \RR_+ \rightarrow \RR$ defined as follows.
\begin{equation} \label{phi}
    \phi(s):=\int^\infty_sf(u,0)du-\int^\infty_s\int^\infty_uf(v,0)dv du.
\end{equation}
\begin{lemma}
\label{Lemphi}
The following hold for $\phi$ in \eqref{phi} and $K$ in \eqref{K}.
\begin{itemize}
    \item[(i)] $\phi$ is a non-increasing, continuously differentiable function on $(0, \infty)$, satisfying
    \begin{equation}
      \label{Eqphi1}
      0 \le \phi(s)\le Ke^{-s} \qforallq s\ge0 \qandq  \int^\infty_0\phi(s)ds\le \theta\gamma.
    \end{equation}
    \item[(ii)] $\phi'(s)\in[-Ke^{-s}, 0]$~ for all $s\ge0$.
    \item [(iii)] $\phi=0\eta$ if $\gamma \in \{0,1\}$.
\end{itemize}
\end{lemma}

{\em Proof.}
First observe that $f(u, 0)\le K e^{-u}$ for all $u\ge0$ due to Lemma \ref{LemMonotonef} and \eqref{K}, so that
\begin{equation*}
\phi(s)\le \int^\infty_s Ke^{-u}du=Ke^{-s} \qforallq s\ge0.
\end{equation*}
Further,
\begin{equation*}
    \int^\infty_0\phi(s)ds \le \int^\infty_0\int^\infty_sf(u,0)duds=\int^\infty_0sf(s,0)ds=\theta\gamma,
\end{equation*}
where the first and second equalities follow from Fubini's theorem and Proposition \ref{PropGamma}, respectively. Lemma \ref{LemMonotonef} implies that
\begin{equation}
\label{Eqf0int}
    \int^\infty_s f(u,0)du\le \int^\infty_s f(s,0)e^{s-u}du = f(s,0), \qforallq s\in(0,\infty).
\end{equation}
Integrating over $[t,\infty)$ gives that $\phi(s)\ge0$ for all $s\in(0,\infty)$. Thus, we have proved the bounds in (i).

To prove (ii), we take the derivative of $\phi$ to obtain
\begin{equation*}
    \phi'(s)=-f(s,0)+\int^\infty_sf(u,0)du
\end{equation*}
so that $\phi$ is continuously differentiable.
It thus follows from \eqref{K} and \eqref{Eqf0int} that $\phi'(s)\in[-Ke^{-s},0]$ for all $s\ge0$, and in particular, $\phi$ is non-increasing.

Finally, since the statement in (iii) for $\gamma = 0$ follows immediately from \eqref{Eqphi1}, only the case $\gamma = 1$ remains to be proved.
Now, for $f_T(t)=\theta e^{-\theta t}$ denoting the marginal pdf of $T$, it holds that
\begin{align}
\label{EqIBP}
    \theta=\int^\infty_0sf(s,0)ds=\int^\infty_0\int^\infty_sf(u,0)duds\le \int^\infty_0f(s,0)ds\le f_T(0)=\theta,
\end{align}
where the first equality follows from Proposition \ref{PropGamma} and the fact that $\gamma = 1$. Thus, the weak inequalities in \eqref{EqIBP} hold as equalities, so that the weak inequality \eqref{Eqf0int} also holds as equality, namely, $f(s,0)=\int^\infty_sf(u,0)$ for all $s>0$. Thus, $f(s,0)=ce^{-s}$, for some $c>0$. Proposition \ref{PropGamma} and $\gamma=1$ together imply that $c=1$, so that $f(s,0)=e^{-s}$. It then follows from \eqref{phi} that $\phi=0\eta$, as stated.
\hfill $\square$

\subsection{An Integral Representation} \label{secLimitX}

The following theorem characterizes the limit process $X$ as the unique strong solution to a stochastic integral equation. The relation of that integral equation to an infinite-delay SFDE is given in the next section.
Let $B:=\{B(t):t\ge0\}$ denote a standard Brownian motion.
\begin{theorem}
\label{ThmY}
  There exists a unique strong solution to the stochastic integral equation
  \begin{align}
    \label{EqY}
    X(t)=&\;\Phi_0(t)-\beta t-\theta\gamma\int^t_0X^+(s) ds+\int^t_0X^-(s)ds\nonumber\\
    &-\int^t_0X^+(s)\phi(t-s)ds+\sqrt{2}B(t), \quad t\ge0,
  \end{align}
  for any process $\Phi_0 \in C(\RR_+)$ that is nondecreasing w.p.1 and is independent of $B$.
\end{theorem}


Theorem \eqref{ThmY} exposes the impact of positive dependence between service and patience times on the limit process $X$.
First, the process $\Phi_0$ captures the effects of the initial condition on the evolution of the system for all $t \ge 0$.
Second, the function $\phi$ in the third integral of the RHS of \eqref{EqY} imposes dependence of $X(t)$ on its past prior to time $t$, thereby encoding the history dependence of the dynamics. Finally, the dependency scalar $\gamma$ acts as a damping factor on the abandonment rate $\theta$, effectively reducing the drift term of $X^+$ that is directly due to abandonment by a factor of $\gamma$ (recall that $\gamma \le 1$).

{\em Proof of Theorem \ref{ThmY}.}
First note that, since $\Phi_0\in C(\RR_+)$ and $B\in C(\RR_+)$, the process $\Phi_0-\beta \eta+\sqrt{2}B$
is an element of $C(\RR_+)$ as well.
Fix $\tau>0$ and define the operator $\mathcal T_y: C([0,\tau])\ra C([0,\tau])$ for $y\in C(\RR_+)$ via
\begin{align}
    \label{EqmtcT}
    \mathcal T_y(x)(t):=y(t)-\theta\gamma\int^t_0x(s)^+ ds+\int^t_0x(s)^-ds-\int^t_0x(s)^+\phi(t-s)ds.
\end{align}
We prove that a unique solution $X$ to \eqref{EqY} exists on $[0,\tau]$
by proving that $T_y$ has a unique fixed point.

For $\kappa:=1+\phi(0)+\theta\gamma$ let
\begin{equation*}
    \|x\|_{\kappa,\tau}:=\sup_{s\in[0,\tau]}|x(s)|e^{-\kappa s}.
\end{equation*}
Then $C([0,\tau])$ equipped with the norm $\|\cdot\|_{\kappa, \tau}$ is a Banach space.
Notice that,
\begin{equation}
\label{Eqpm}
|a^\pm-b^\pm|\le |a-b|\qforallq a,b\in\RR.
\end{equation}
Now, for all $x_1, x_2\in C([0,\tau])$ and $t\in[0,\tau]$,
\begin{align*}
    e^{-\kappa t}|\mathcal T_{y}(x_1)(t)-\mathcal T_y(x_2)(t)| &\le e^{-\kappa t}\int^t_0 |x_1(u)-x_2(u)|(\theta\gamma+1+|\psi(t-u)|)du \\
    &\le \kappa e^{-\kappa t}\int^t_0 |x_1(u)-x_2(u)|du \\
    &\le \kappa e^{-\kappa t}\int^t_0\|x_1-x_2\|_{\kappa,\tau}e^{\kappa u} du\\
    &=(1-e^{-\kappa t})\|x_1-x_2\|_{\kappa,\tau},
\end{align*}
where the first inequality follows from \eqref{Eqpm} and the second inequality follows because $0\le\psi(s)\le \phi(0)$ for all $s\in\RR_+$ by Lemma \ref{Lemphi}(i).
Taking supremum over $[0,\tau]$ gives
\begin{equation*}
    \|\mathcal T_{y}(x_1)-\mathcal T_y(x_2)\|_{\kappa,\tau} \le \|x_1-x_2\|_{\kappa,\tau}(1-e^{-\kappa \tau}),\qforallq x_1, x_2\in C([0,\tau]).
\end{equation*}
Thus, $\mathcal T_y$ is a contraction, and thus possesses a unique fixed point $x \in C([0,\tau])$ by virtue of Banach's fixed point theorem.
\hfill$\square$

\subsection{The Diffusion Special Cases}\label{SecSC}

When $\phi = 0 \eta$ and the initial condition is time-independent, namely, $\Phi_0 = X(0) + 0\eta$, for some real-valued random variable $X(0)$, the integral equation for $X$ becomes that of the Garnett diffusion as in \eqref{EqDiffusionA}, but with $\theta \gamma$ replacing $\theta$. In particular, the limit process $X$ in this special case is the same as the diffusion limit for a sequence of Erlang-A systems that satisfies \eqref{EqSquareroot} with  abandonment rate $\theta \gamma$. (When $\gamma = 0$, the limit is the Halfin-Whitt diffusion, which can be viewed as a special case of the Garnett diffusion.) We denote this diffusion limit by $X_\gamma$. Then the limit process is the unique strong solution to the stochastic integral equation
\begin{equation} \label{Xgamma}
    X_\gamma(t)=X_\gamma(0)-\beta t-\theta \gamma \int^t_0 X_\gamma(s)^+ds+\int^t_0X_\gamma(s)^-ds+\sqrt{2}B(t).
\end{equation}
Note that by Lemma \ref{Lemphi}(iii), $\phi = 0 \eta$ when $\gamma \in \{0,1\}$.
To see that it is possible to have $\phi=0\eta$ for $\gamma \in (0,1)$, let $S$ be a unit rate exponential random variable and take $T$ such that
\begin{equation*}
    P(T>w|S=s)=e^{-\theta w}/2+1\{s>\theta w\}/2.
\end{equation*}
Clearly, Assumption \ref{assPDS} is satisfied, and
\begin{equation*}
    P(T>w)=\int^\infty_0e^{-s}P(T>w|S=s)ds=e^{-\theta w},
\end{equation*}
so that $T$ has marginal exponential distribution with rate $\theta$.
Assumption \ref{assDensity} is also satisfied with $f(s,w)=\theta e^{-s-\theta w}/2$ on $\Gamma=\{(s,w)\in\RR^2_+: s<\theta w\}$.
By Proposition \ref{PropGamma} and \eqref{phi}, $\gamma=1/2$ and $\phi=0\eta$.

When the initial condition $\Phi_0$ is a time-dependent process as in \eqref{EqY}, $X_\gamma$ is no longer the Garnett diffusion, but when $X$ is ergodic (see Theorems \ref{ThmCrErgo} and \ref{ThmRErgo}), the impact of the initial condition on $X$ is diminishing with time and is irrelevant for its stationary distribution. For simplicity we thus assume that the initial condition is such that all the customers in service at time $0$ have entered service immediately upon their arrival, so that their residual service times are independent and exponentially distributed with mean $1$. Let $\mathcal R := \{R^n_i : 1 \le i \le n \wedge X^n(0)\}$, where $R_i$ denote the residual service time of the $i$th customer in service in system $n$.
Recall that $X_A$ denotes the Garnett diffusion solving \eqref{EqDiffusionA} and that $X_C$ is the Halfin-Whitt diffusion in \eqref{EqDiffusionC} (which are also the solutions to \eqref{Xgamma} with $\gamma = 1$ and $\gamma = 0$, respectively).
\begin{corollary}\label{CorHW}
    Assume that $\phi = 0 \eta$ and that the residual service times in $\mathcal R$ are independent and exponentially distributed with mean $1$. If $\wh X^n(0)\Ra X_\gamma(0)$ in $\RR$ as $n\tinf$, then $X^n \Ra X_{\gamma}$ in $D$ as $n\tinf$. In particular, if $\gamma = 1$, then $X^n \Ra X_A$, and if $\gamma = 0$, then $X^n \Ra X_C$ in $D$ as $n\tinf$.
\end{corollary}

{\em Proof.}
The weak convergence in $D$ to $X_\gamma$ follows immediately from the FCLT stated in Theorem \ref{ThmFCLTG}, by noting that $\Phi_0 = X_\gamma(0) + 0 \eta$ under the conditions of the corollary. The stated results for $\gamma \in \{0,1\}$ follow from the fact that $\phi = 0 \eta$ in these two cases by Lemma \ref{Lemphi}(iii). \hfill $\square$

Corollary \ref{CorHW} is remarkable in that, despite the fact that the processes $X^n$, $n \ge 1$, are non-Markov due to the dependence, the corresponding weak limit when $\phi = 0\eta$ is a simple diffusion, and in particular, a one-dimensional Markov process. Even more remarkable is the interplay between the dependence and the abandonment in the two extremes, namely, when $\gamma \in \{0,1\}$: When $\gamma = 0$, abandonment plays no role in the limit, which is the Halfin-Whitt stochastic-process limit for the $M/M/n$ system. In particular, despite the fact that $X^n$ is ergodic for any value of $\beta^n$ in \eqref{EqSquareroot} and for all $n \ge 1$, the diffusion limit in this special case is null recurrent when $\beta = 0$, and transient when $\beta < 0$. In other words, the diffusion limit of an $M/M_P/n+M_P$ when $\gamma =0$ is ergodic if and only if $\beta > 0$, so that the number of agents in the service pool must be strictly larger than $\lambda^n$ for all $n$ large enough in order to achieve QED performance. In the other extreme, when $\gamma = 1$, it is the dependence that plays no role in the limit, and $\wh X^n$ is asymptotically equivalent to the diffusion-scaled queue of the independent $M/M/n + M$ system with abandonment rate $\theta$.

However, $\phi = 0\eta$ is not the standard state of affairs for bivariates satisfying Assumptions \ref{assPDS} and \ref{assDensity}, and hence, the limit process $X$ is in general not a diffusion. For example, consider the bivariate $(S, T)$ corresponding to the Clayton copula, which has the joint density
\begin{equation*}
    f(s,t)=\frac{2\theta e^{s+\theta t}}{(e^s+e^{\theta t}-1)^3}, \quad (s,t)\in\RR^2_+.
\end{equation*}
One can check that the marginal distributions of $S$ and $T$ are exponential with rates $1$ and $\theta$, respectively. Further,
\begin{equation*}
    P(T\ge t|S=s)=\frac{e^{2s}}{(e^s+e^{\theta t}-1)^2}=\Big(\frac{e^{s}}{e^s+e^{\theta t}-1}\Big)^2, \quad (s,t)\in\RR^2_+,
\end{equation*}
so that both Assumptions \ref{assPDS} and \ref{assDensity} are satisfied.
Now, $f(s,0)=2\theta e^{-2s}$, so that $\gamma=1/2$ and $\phi(s)=\theta e^{-2s}/2$.

Nevertheless, even when $\phi$ is not identically $0$, the diffusion process $X_\gamma$ provides guidance regarding how the dependence, as measured by the dependence scalar $\gamma$, impacts the system's dynamics. Indeed, since $\phi$ is decreasing exponentially fast to $0$ by Lemma \ref{Lemphi}, the impact of the history-dependent drift in the third integral of $X$ in \eqref{EqY} is quickly diminishing with time. Thus, $\gamma$ can be viewed as a measure of the impact of the dependence on the queueing dynamics, because the negative drift $-\theta \gamma$ in the second integral in \eqref{EqY} is eventually dominating the dynamics of $X$ in the positive quadrant $\{(t,x) : t,x \ge 0\}$. 

\subsection{An Infinite-Delay SFDE Representation} \label{secSFDErep}

We now establish a connection between the integral equation \eqref{EqY} and an infinite-delay SFDE as in \eqref{SFDEgen}. To this end, we take the phase space for the segment process to be $C_r$ in \eqref{Cr} with
\begin{equation} \label{r_value}
     r = \frac{\theta\gamma}{2(\theta\gamma+K)}\in[0,\min\{\theta\gamma,1\}/2),
\end{equation}
and consider the family of functionals $\{\mathcal L_t : 0 \le t < \infty\}$, where $\mathcal L_t : C_r \rightarrow \RR_+$ is defined as follows.
\begin{equation}
\label{EqL}
    \mathcal{L}_t(\psi):=-\int^0_{-t}\psi(s)^+\phi'(-s)ds, \quad \psi \in C(\RR_-).
\end{equation}
Let
    \begin{equation}
        \label{EqSFDENH}
        d\mathcal X(t)=d\Phi_0(t)+\big(-\beta-(\theta\gamma+\phi(0))\mathcal X(t)^++\mathcal X(t)^-+\mathcal{L}_t(\bm x_t)\big)dt+\sqrt{2}dB(t),\quad t\ge0,
    \end{equation}
where $\Phi_0\in C(\RR_+)$ is a nondecreasing process, $\bm x_t:=\{\mathcal X(t+s) : -\infty < s \le 0\}$, and $B := \{B(t) : t \ge 0\}$ is a standard Brownian motion that is independent of $(\Phi_0, \bm x_0)$. Observe that \eqref{EqSFDENH} is a nonautonomous infinite-delay SFDE because the evolution of $\mathcal X$ at each time $t$ depends on the unbounded history through the time-dependent functional $\mathcal L_t$.
The following theorem proves that there exists a unique strong solution to \eqref{EqSFDENH} and connects that solution to the unique strong solution $X$ of \eqref{EqY}.
\begin{theorem}   \label{ThmSFDE}
    The infinite-delay SFDE \eqref{EqSFDENH} has a unique strong solution for any initial data $\bm x_0\in C_r$.
    If, in addition, the initial data $\bm x_0$ is a constant function satisfying $\bm x_0(s)=\Phi_0(0)$ w.p.1 for all $s\le0$, then the unique solution $\mathcal X$ has the form
        \begin{equation} \label{extension}
    \mathcal X(t) := X(0) 1_{\{t < 0\}} + X(t) 1_{\{t \ge 0\}},
\end{equation} where $X\in C(\RR_+)$ is the unique strong solution to \eqref{EqY}.
\end{theorem}






{\em Proof of Theorem \ref{ThmSFDE}.}
We first characterize a strong solution to \eqref{EqSFDENH}.
Fix $\Phi_0$ and an arbitrary initial data $\bm x_0\in C_r$, and consider the nondecreasing process $\Psi_0:=\Phi_0+\bm x_0(0)-\Phi_0(0)$.
Let $X_\Psi$ be the unique strong solution to \eqref{EqY} with $\Phi_0$ replaced by $\Psi_0$.

Take $\mathcal X_\Psi(t):= \bm x_0(t)1\{t<0\}+ X_\Psi(t)1\{t\ge0\}$, we now prove that $\mathcal X_\Psi$ is a strong solution to \eqref{EqSFDENH}.
Since $X_\Psi\in C(\RR_+)$, $\bm x_0\in C_r\subseteq C(\RR_-)$, and $X_\Psi(0)=\Psi_0(0)=\bm x_0(0)$, it holds that $\mathcal X_\Psi\in C(\RR)$.
Let $\{\bm x_{\Psi,t}\}$ denote the segment process of $\mathcal X_\Psi$.
Differentiating both sides of \eqref{EqY} gives, for $t\ge0$,
\begin{align}
\label{EqXPsi}
d\mathcal X_\Psi(t) = d\Phi_0(t) - (\beta + \theta\gamma \mathcal X_\Psi(t)^+ - \mathcal X_\Psi(t)^-)dt - d\Big(\int_0^t \mathcal X_\Psi(s)^+\phi(t-s)ds\Big) + \sqrt{2}dB(t).
\end{align}
To simplify the second last term on the right-hand side, employing the change of variables $s=u+t$,
\begin{align*}
\mathcal L_t(\bm x_{\Psi,t})=-\int_{-t}^0 \mathcal X_\Psi(t+u)^+\phi'(-u)du=-\int_0^t \mathcal X_\Psi(s)^+\phi'(t-s)ds.
\end{align*}
Hence, by applying Fubini's Theorem,
$$
\int^t_0 \mathcal L_s(\bm x_{\Psi,s})ds=-\int_0^t \int_0^s \mathcal X_\Psi(u)^+\phi'(s-u)du \, ds = \int_0^t \mathcal X_\Psi(u)^+\left[\phi(0)-\phi(t-u)\right]du,
$$
for $t\ge0$, and, in turn,
\begin{equation*}
\frac{d}{dt}\int_0^t \mathcal X_\Psi(s)^+\phi(t-s)ds = \mathcal X_\Psi(t)^+\phi(0) + \mathcal L_t(\bm x_{\Psi,t}).
\end{equation*}
Together with \eqref{EqXPsi}, $\mathcal X=\mathcal X_\Psi$ satisfies \eqref{EqSFDENH}, implying that $\mathcal X_\Psi$ solves the equation \eqref{EqSFDENH}.

To show that the strong solution to \eqref{EqSFDENH} is unique, fix $\bm x_0\in C_r$ and a solution $\mathcal X$ to \eqref{EqSFDENH}.
Similarly, rearranging terms gives
\begin{align*}
d\mathcal X(t) = d\Phi_0(t) - (\beta + \theta\gamma \mathcal X(t)^+ - \mathcal X(t)^-)dt - d\Big(\int_0^t \mathcal X(s)^+\phi(t-s)ds\Big) + \sqrt{2}dB(t).
\end{align*}
Integrating both sides on $[0, t]$ for $t\ge0$ and using $\Psi_0=\Phi_0-\Phi_0(0)+\mathcal X(0)$ give
\begin{align*}
\mathcal X(t) = \Psi_0(t) - \beta t - \theta\gamma \int^t_0\mathcal X(s)^+ds + \int^t_0\mathcal X(s)^-ds - \int_0^t \mathcal X(s)^+\phi(t-s)ds + \sqrt{2}B(t).
\end{align*}
Now consider the restriction $X$ to $C(\RR_+)$, i.e., $X(t)=\mathcal X(t)$ for $t\ge0$, $X$ satisfies \eqref{EqY}, again with $\Phi_0$ replaced by $\Psi_0$ in that equation.
Using Theorem \ref{ThmY}, $X$ is unique, so that $\mathcal X$ must be the unique extension of $X$ by $\mathcal X(t)=\bm x_0(t)1\{t<0\}+ X(t)1\{t\ge0\}$.

Finally, if the initial data $\bm x_0$ satisfies $\bm x_0(s)=\Phi_0(0)$ w.p.1 for all $s\le0$, then $\Psi_0=\Phi_0$, so that \eqref{extension} characterizes the unique solution $\mathcal X$ to \eqref{EqSFDENH}. \hfill$\square$

\subsection{Ergodicity of the Limit Process} \label{secErgodicX}

We next characterize a sufficient condition for the limit process $X$ to possess a unique stationary distribution which is also its weak limit as $t \tinf$. The extension of $X$ to $\mathcal X$ facilitates this analysis: although a solution to an infinite-delay SFDE is non-Markovian, its segment process $\{\bm x_t\}$ is a $C_r$-valued Markov process (and in fact, strong Markov; see Theorem \ref{ThmWu}), allowing tools from Markov-process ergodic theory to be applied.
In our setting, however, the segment process is nonhomogeneous, so ergodicity cannot be established directly. We therefore introduce an auxiliary autonomous infinite-delay SFDE, whose ergodic properties are easier to analyze, and use it to derive the above sufficient condition for ergodicity of $\mathcal X$ and $X$.
In particular, we consider the following autonomous infinite-delay SFDE.
\begin{equation}
        \label{EqSFDEH}
        d\mathcal X(t)=\big(-\beta-(\theta\gamma+\phi(0))\mathcal X(t)^++\mathcal X(t)^-+\mathcal{L}_\infty(\bm x_t)\big)dt+\sqrt{2}dB(t),
    \end{equation}
where $B := \{B(t) : t \ge 0\}$ is a standard Brownian motion that is independent of the initial data $\bm x_0$, and
\begin{equation}
\label{EqLinfty}
    \mathcal{L}_\infty(\psi):=-\int^0_{-\infty} \psi(s)^+\phi'(-s)ds \qforq \psi\in C(\RR_-),
\end{equation}
Note that if $\mathcal X$ is a solution to either \eqref{EqSFDENH} or \eqref{EqSFDEH} with initial data $\bm x_0\in C_r$, then $\bm x_t\in C_r$ for any $t\ge0$.
The following result connects the two equations; its proof appears in \S \ref{secErgoA}.
\begin{lemma}
\label{LemSFDEH}
    The autonomous infinite-delay SFDE \eqref{EqSFDEH} has a unique strong solution for any $\bm x_0\in C_r$. The solutions to \eqref{EqSFDEH} and \eqref{EqSFDENH} coincide when $\Phi_0$ is a constant process and $\bm x_0$ is nonpositive, i.e., when $\Phi_0(t)=\Phi_0(0)$ and $\bm x_0(-t)\le 0$ w.p.1 for all $t\ge0$.
\end{lemma}

Formally, we say that an infinite-delay SFDE is ergodic if there exists $\bm x_\infty \in C_r$ such that, if $\bm x_0 \deq \bm x_\infty$, then $\bm x_t \deq \bm x_\infty$ for all $t$, and in addition, $\bm x_t\Ra \bm x_\infty$ in $C_r$ as $t\tinf$ for any initial data $\bm x_0$.
Since $\mathcal X(t)$ has the marginal distribution of $\bm x_t$, ergodicity of the SFDE implies that of $\mathcal X$, and in turn, of the restriction $X$ of $\mathcal X$. 
If the SFDE is degenerate and reduces to an SDE, as in \S \ref{SecSC}, then we say that the SFDE is ergodic if the unique solution to the corresponding SDE possesses a unique stationary distribution which is also its weak time limit for all possible initial conditions.
The following theorem characterizes a necessary and sufficient condition for \eqref{EqSFDEH} to be ergodic; its proof is given in \S \ref{secErgo}.

\begin{theorem}[ergodicity of the autonomous SFDE]
    \label{ThmCrErgo}
     The SFDE \eqref{EqSFDEH} is ergodic if and only if $\gamma > 0$ or $\beta > 0$.
\end{theorem}

The next result proves that if the initial data process has a diminishing effect on the evolution of the system, then the nonautonomous system \eqref{EqSFDENH} converges to the same stationary distribution as the autonomous system as $t\tinf$.
\begin{theorem}[ergodicity of the nonautonomous SFDE]
\label{ThmRErgo}
    Assume that $\Phi_0(t+1)-\Phi_0(t)\ra 0$ w.p.1 in $\RR$ as $t\tinf$. Then 
    the SFDE \eqref{EqSFDENH}, and thus the limit process $X$, is ergodic if and only if $\gamma>0$ or $\beta>0$.
\end{theorem}

The condition in Theorem \ref{ThmRErgo} requiring that the increments of $\Phi_0$ converge to $0$ w.p.1 may appear strong, but it is in fact not restrictive in our setting. Indeed, the process $\Phi_0$ arises as the weak limit of a sequence $\{\Phi^n_0 : n \ge 1\}$, where $\Phi^n_0$ characterizes the cumulative effect of the initial condition in system $n$ over the time interval $[0, t]$; see \eqref{EqZ1}.
Because the initial content in each of the stochastic systems in the prelimit exits the system in finite time w.p.1, its direct influence on the system's dynamics vanishes in finite time as well. Consequently, there exists a sequence $\{t^n_0 : n \ge 1\}$, with $P(t^n_0 < \infty) = 1$, such that $d\Phi^n_0(t) = 0$ w.p.1 for all $n \ge 1$ and for all $t \ge t^n_0$; see Remark \ref{remConvWP1} in \S \ref{secInitialCond}.
Importantly, this condition will be shown to hold when the infinite-delay SFDE is stationary, and it is therefore not restrictive for our ergodicity analysis.

\section{The FCLT and Limits for the Stationary Distributions} \label{secConverge}

To characterize the sequence of initial conditions for the sequence of queueing systems, we begin by proving that the service time of a customer is the convolution of two random variables---a unit rate exponential random variable and an independent random variable whose distribution depends on the delay in queue. 
Let $[S | T > w]$ denote a real-valued random variable that has the distribution of the service time of a customer that has waited in queue for $w$ time units.
\begin{lemma}
  \label{LemDecompose}
  For any $w\ge0$,
  \begin{equation*}
    [S|T > w]\deq S_w+S_b,
  \end{equation*}
  where $S_b$ is a unit-rate exponential random variable that is independent of $S_w$, which has cdf
  \begin{equation}
    \label{Eqpw}
   p(s;w):= P(S_w\le s)=1-e^{\theta w-s}(P(T>w|S>s)-P(T>w|S=s)).
  \end{equation}
\end{lemma}
It follows that the service time of a customer that waited for $w$ time units in queue can be decomposed into two independent phases: phase $1$, which begin when the customer enters service, lasts for $S_w$ time units and is followed by phase $2$, which lasts for $S_b$ time units.
Note that $p(s,0) = 1$ for all $s \ge 0$, so that $S_w = 0$ w.p.1 for $w = 0$ and therefore the service times of customers that enter service immediately upon arrival are independent unit-rate exponential radnom variables.

{\em Proof of Lemma \ref{LemDecompose}.}
We start by showing that the RHS of \eqref{Eqpw} is a valid cdf.
Since $p(s;w)$ is right-continuous with limits everywhere, because the two conditional probabilities in \eqref{Eqpw} are, and since it clearly holds that $p(s;w) \ra 1$ as $s \ra \infty$, we need only to show that $p(s;w)$ is nonnegative and nondecreasing in $s$. To this end, note that
\begin{equation*}
  e^{\theta w-s}P(T>w|S>s)=P(S>s|T>w)\le 1,
\end{equation*}
so that $p(s;w)\ge0$ for all $s\ge0$.
Next,
\begin{align}
  \label{EqSwDensity}
  \frac{d p(s;w)}{ds}&=\frac{\partial (P(T>w|S=s)e^{\theta w-s})}{\partial s}-\frac{\partial(e^{\theta w-s}P(T>w|S>s))}{\partial s}\nonumber\\
  &=e^{\theta w-s}\frac{\partial P(T>w|S=s)}{\partial s}-e^{\theta w-s}P(T>w|S=s)-e^{\theta w}\frac{\partial P(T>w,S>s)}{\partial s}\nonumber\\
  &= e^{\theta w-s}\frac{\partial P(T>w|S=s)}{\partial s}, \qforallq s\ge0\qandq w\ge0,
\end{align}
where the third equality follows from \eqref{EqTailsw}.
Since $s\mapsto P(T>w|S=s)$ is nondecreasing, the RHS of \eqref{EqSwDensity} is nonnegative, implying that $p(s;w)$ is nondecreasing in $s\in\RR_+$. Thus, $p(s;w)$ is a bona-fide cdf.

Next, let $S_b$ be a unit rate exponential random variable that is independent of $S_w$ in \eqref{Eqpw}. Then
\begin{align*}
  P(S_w+S_b>s)&=P(S_b>s)+\int^s_0e^{-t}P(S_w> s-t)dt\\
  &=e^{-s}+e^{-s}\int^s_0 P(S_w>t)e^tdt\\
  &=e^{-s}+e^{-s}\int^s_0e^{\theta w}(P(T>w|S>t)-P(T>w|S=t))dt, \quad s,w \ge 0.
\end{align*}
Noting that
\begin{align*}
  \frac{\partial P(T>w|S>t)}{\partial t}&=\frac{\partial (e^{t}P(T>w, S>t))}{\partial t} \\
  &=e^{t}P(T>w, S>t)-P(T>w|S=t)\\
  &=P(T>w|S>t)-P(T>w|S=t),
\end{align*}
we have that, for all $s \ge 0$ and $w \ge 0$,
\begin{align*}
  P(S_w+S_b>s)&=e^{-s}\Big(1+e^{\theta w}\int^s_0\frac{\partial P(T>w|S>t)}{\partial t}dt\Big)\\
  &=e^{-s}(1+e^{\theta w}(P(T>w|S>s)-P(T>w)))\\
  &=e^{\theta w-s}P(T>w|S>s) \\
  &=P(S>s|T>w),
\end{align*}
so that $[S|T>w]\deq S_w+S_b$ as stated.\hfill$\square$


\subsection{The FCLT} \label{secInitialCond}

We next characterize the sequence of initial conditions for the FCLT. To this end, we extend the Poisson arrival process from $[0,\infty)$ to $\RR$ in the usual way, by assuming that arrivals to system $n$ prior to time $0$ follow a rate-$\lambda^n$ Poisson process that is independent of the Poisson arrival process starting at time $0$; see \S \ref{secTransient}. We denote by $w^n(0)$ the waiting time of the head-of-line customer at time $0$, with $w^n(0)=0$ if the queue is initially empty.
Let $Z^n(0)$ be the number of customers in service (the number of busy servers) at time $0$ in system $n$. We assume that the non-idling rule holds initially, so that
\begin{equation*}
  w^n(0)(n-Z^n(0))=0.
\end{equation*}

On the event $\{Z^n(0) > 0\}$, we label the $Z^n(0)$ customers in service by $i \in \{1, 2,\cdots, Z^n(0)\}$. Let $r^n_i$ denote the elapsed service time of customer $i$, with $w^n_i$ denoting the delay that this customer experienced in queue prior to entering service.
Let $\xi^n_i$, $i=1,2,\cdots, Z^n(0)$, be independent random variables whose distribution is defined via the following conditional probabilities:
\begin{align*}
  P(\xi^n_i> t|r^n_i, w^n_i):=\frac{1-p(r^n_i+t;w^n_i)}{\overline F_{S|T}(r^n_i, w^n_i)},
\end{align*}
where, for a generic bivariate $(S,T)$ and for $(s,t)\in\RR^2_+$, $\overline F_{S|T}(s, t):= P(S>s|T>t)$.
It follows from Lemma \ref{LemDecompose} that
\begin{align*}
  P(\xi^n_i> t|r^n_i, w^n_i)=\frac{P(S_{w^n_i}> r^n_i+t|r^n_i, w^n_i)}{P(S_{w^n_i}+S_b> r^n_i| r^n_i, w^n_i)}=P(S_{w^n_i}> r^n_i+t|S_{w^n_i}+S_b> r^n_i, r^n_i, w^n_i).
\end{align*}
As a result, $\xi^n_i$ is distributed as the remaining phase-$1$ service time for customer $i$, conditional on that customer being in service for $r^n_i$ time units after waiting for $w^n_i$ time units in queue prior to entering service.
In particular, $P(\xi^n_i = 0)$ is the probability mass that customer $i$ is in his phase-$2$ service at time $0$, and his remaining service time is therefore exponentially distributed.
Let
\begin{equation}
  \label{EqZ1}
  \Phi_0^n(t):=Q^n(0)+Z^n(0)+\sum^{n}_{i=1} \min\{t,\xi^n_i\}\qandq \wh\Phi^n_0(t):=n^{-1/2} (\Phi^n_0(t)-n),
\end{equation}
and observe that $\Phi_0^n$ is a nondecreasing process in $C(\RR_+)$.

\begin{remark} \label{remConvWP1}
    {\em Note that $\Phi^n$ is increasing until it achieves the value $Q^n(0) + Z^n(0) + \sum_{i=1}^n \xi^n_i$, at which point it becomes a constant function. Thus, as was already mentioned in the paragraph below Theorem \ref{ThmRErgo}, for each $n \ge 1$, there exists a (random) time $t^n_0 \ge 0$, which is finite w.p.1, such that $d\Phi_0^n(t) = 0$ for all $t \ge t^n_0$.}
\end{remark}

Given the characterization of the initial condition, we can now state the FCLT.
Recall that $\wh X^n$ in \eqref{EqXhat} denotes the diffusion-scaled number-in-system process $X^n=Q^n+Z^n$ and that $X$ denotes the unique strong solution to \eqref{EqY}.

\begin{theorem}[FCLT]  \label{ThmFCLTG}
  If $\wh \Phi^n_0\Ra \Phi_0$ in $C(\RR_+)$ and $\Phi_0$ is nondecreasing w.p.1,
  then $\wh X^n\Ra X$ in $D$ as $n\tinf$.
\end{theorem}

Two important special cases for which the weak convergence of the initial condition in Theorem \ref{ThmFCLTG} hold are: (i) the systems are initialized with an empty queue, and (ii) the customers in service at time $0$ are all in phase-$2$ of their service. In both these cases, $\Phi^n_0=X^n(0)+0\eta$ for $n \ge 1$, and therefore, if $\wh X^n(0)\Ra X(0)$ in $\RR$, then  $\wh \Phi^n_0\Ra \Phi_0:= X(0)+0\eta$ in $C(\RR_+)$ as $n\tinf$.

\subsection{Limits for the Stationary Distributions}

For $n \ge 1$, let $X^n(\infty)$ denote a random variable having the stationary distribution of the process $X^n$ (which is shown to exist in the following lemma).

\begin{lemma} \label{lemErgodic-Xn}
    $X^n$ is ergodic and its unique stationary distribution satisfies $E[X^n(\infty)] < \infty$ for each $n \ge 1$.
\end{lemma}

{\em Proof. }
Observe that $X^n$ is a (possibly delayed) regenerative process, which regenerates each time it hits state $0$. Therefore, the statement of the lemma will follow from \cite[Equation (2.4) and Theorem 2.1(b)]{sigman1993review} if we show that $X^n$ is positive recurrent, which is what we do next.

To this end, we bound the cycle length of $X^n$ by coupling the system under consideration, which we denote by $\mathcal{P}^n$, with a positive recurrent $M/G/\infty$ system, which we denote by $\mathcal{S}^n$. To couple the two systems, we give both the same arrival process and let the service time of each arrival to $\mathcal{S}^n$ be equal to the service plus the patience times of the corresponding customer in system $\mathcal{P}^n$. In particular, arrivals to both systems occur at the same time points $E^n_i$; each arrival is endowed with the same bivariate $(S^n_i, T^n_i)$, where $S^n_i$ is the service requirement and $T^n_i$ is the patience time of customer $i$. In system $\mathcal S^n$, which has no abandonment, the service requirement of customer $i$ is $S^n_i+T^n_i$. Without loss of generality we assume that the first customer arrives at time $0$ to empty systems.

Under the above construction, system $\mathcal{S}^n$ is a stable $M/G/\infty$ system, and the number-in-system process $X^n_S$ is a positive-recurrent regenerative process, that regenerates whenever an arrival finds an empty system. In particular, the expected cycle length of $\mathcal S^n$ is finite.
Because each customer stays in system $\mathcal{S}^n$ at least as long as in system $\mathcal{P}^n$, the number of customers in system $\mathcal{P}^n$ is no smaller than that in system $\mathcal{S}^n$ at any time $t \ge 0$. As a result, for each $k\in\ZZ_+$, the $k$th cycle in system $\mathcal{P}^n$ begins no later than the corresponding cycle in system $\mathcal{S}^n$, so that the cycle length of $\mathcal P^n$ is stochastically dominated from above by the cycle length of system $\mathcal{S}^n$, and thus has a finite mean. This, in turn, implies that $X^n$ is positive recurrent.
\hfill$\square$

By Theorem \ref{ThmRErgo}, the limit process $X$ is ergodic if and only if $\gamma>0$ and $\beta>0$. On the other hand, the elements of the prelimit sequence $\{X^n : n \ge 1\}$ are all ergodic by Lemma \ref{lemErgodic-Xn}, regardless of the values of $\beta$ and $\gamma$.
The next theorem relates the sequences of diffusion-scaled stationary distributions to the long-run time behavior of the limit process.
To state it, let $Q^n(\infty):=(X^n(\infty)-n)^+$ denote a random variable having the stationary distribution of the queue process $Q^n$, and consider the diffusion-scaled sequences
\begin{equation*}
        \wh X^n(\infty):=\frac{X^n(\infty)-n}{\sqrt{n}} \qandq \wh Q^n(\infty):= \frac{Q^n(\infty)}{\sqrt{n}}.
\end{equation*}
Note that by Lemma \ref{lemErgodic-Xn}, $E[\wh X^n(\infty)]< \infty$ and $E[\wh Q^n(\infty)] < \infty$ for all $n\ge 1$.
When $X$ is ergodic, let $X(\infty)$ denote a random variable having its stationary distribution, and let $Q(\infty) := X^+(\infty)$.

\begin{theorem} \label{ThmFCLTS}
The following hold for the sequences $\{\wh X^n(\infty) : n \ge 1\}$ and $\{\wh Q^n(\infty) : n \ge 1\}$.
\begin{enumerate}
    \item[(i)] If $\gamma>0$ or $\beta>0$, then $\wh X^n(\infty)\Ra X(\infty)$ and $\wh
    Q^n(\infty) \Ra Q(\infty)$ in $\RR$ as $n\tinf$.
    \item [(ii)] If $\gamma = 0$ and $\beta \le 0$, then $E[\wh X^n(\infty)] \ra \infty$ and $E[\wh Q^n(\infty)] \ra \infty$ as $n\tinf$.
\end{enumerate}
\end{theorem}

\section{Proofs of Theorems \ref{ThmCrErgo}, \ref{ThmRErgo}, and Lemma \ref{LemSFDEH}} \label{secErgo}

A sufficient condition for ergodicity in $C_r$ for autonomous infinite-delay SFDEs was proved in \cite{SFDE}, using a Lyapunov argument based on the quadratic functional $V(x)=\|x\|^2_{C_r}$. This result was later extended in \cite{wang2022stochastic} to more general Lyapunov functions satisfying a specific drift condition.
However, verifying the drift condition in \cite{SFDE} requires that the rate at which the solution “forgets’’ its history admits a uniform lower bound independent of the past---a property that does not hold for \eqref{EqSFDEH}. (For more details, see the discussion in the first paragraph of \S \ref{secProofThmCrErgo} below.)
Consequently, a different argument is required to show that $V$ remains a valid Lyapunov functional in our setting.
To address this difficulty, we extend a comparison principle for functional delay differential equations (FDEs) to the setting of nonautonomous infinite-delay FDEs, and apply this principle by coupling \eqref{EqSFDEH} with auxiliary infinite-delay SFDEs for which the drift condition can be verified. The comparison principle is then used once again to prove that the nonautonomous equation \eqref{EqSFDENH} admits the same stationary distribution as the autonomous equation \eqref{EqSFDEH}.

\subsection{A Comparison Principle for Infinite-Delay FDEs}

To prove the comparison principle for nonautonomous infinite-delay FDEs, consider the infinite-delay functional integral equations
\begin{equation} \label{EqFDE}
\begin{split}
    \tilde x^1(t) & = \tilde x^1(0)+\int^t_0\mathcal{A}^1(s, {x}^1_s)ds+ \varphi^1(t);  \\
    \tilde x^2(t) & = \tilde x^2(0)+\int^t_0\mathcal{A}^2(s, {x}^2_s)ds+ \varphi^2(t),
    \end{split}
\end{equation}
with ${x}^i_t:=\{\tilde x^i(t+s):s\in(-\infty,0]\}\in C(\RR_-)$, $\mathcal{A}^i: \RR_+\times C_r\ra\RR$, and $\varphi^i\in C(\RR_+)$, $i=1,2$.
We assume that either equation possesses a unique solution for any initial data $x^i_0 \in C_r$, $i = 1,2$.
\begin{lemma}[comparison principle]    \label{LemComparison}
Consider the equations in \eqref{EqFDE}. Assume that the initial data processes satisfy $\tilde x^2_0(t)\ge \tilde x^1_0(t)$ for all $t\le0$ and, in addition, that the following conditions hold.
    \begin{enumerate}
        \item[(i)] $\mathcal{A}^2(t, \psi^2)\ge \mathcal{A}^1(t, \psi^1)$ for all $t \ge 0$ and for all $\psi^1$, $\psi^2\in C_r$ satisfying $\psi^2\ge\psi^1$ and $\psi^2(0)=\psi^1(0)$;
        \item[(ii)] $|\mathcal{A}^1(t,\psi^1)-\mathcal{A}^1(t,\psi^2)|\le C_1(t)\|\psi^1-\psi^2\|_{C_r}$ for some nondecreasing $C_1:\RR_+\ra\RR_+$ and for all $\psi^1,\psi^2\in C_r$;
        \item[(iii)] $\varphi^2-\varphi^1$ is nondecreasing,
    \end{enumerate}
    Then $\tilde x^2(t) \ge \tilde x^1(t)$ and $\tilde x^2_t\ge\tilde x^1_t$ for all $t\ge0$.
\end{lemma}

{\em Proof.}
We prove the statement of the lemma by contradiction:
Assume, for the sake of contradiction, that there exists $t >0$ such that $\tilde x^2(t) < \tilde x^1(t)$. Then, due to the continuity of the solutions, there exist $s_0$ and $t_0$ satisfying $0\le s_0 < t_0 \le \infty$, such that
\begin{equation*}
\tilde x^2(s)\le \tilde x^1(s),\quad s\in(-\infty, s_0]\qandq \tilde x^2(s)<\tilde x^1(s),\quad s\in(s_0, t_0).
\end{equation*}
For $t\in[s_0, t_0)$, it holds that
\begin{align*}
\tilde x^i(t)=\tilde x^i(s_0)+\varphi^i(t)-\varphi^i(s_0)+\int^t_{s_0}\mathcal A^i(s, x^i_s)ds, \quad i=1,2.
\end{align*}
It follows from Condition (iii) of the lemma that $\varphi^1(t)-\varphi^1(s_0)\le \varphi^2(t)-\varphi^2(s_0)$. Therefore,
\begin{align*}
    \tilde x^1(t)-\tilde x^2(t)&\le \tilde x^1(s_0)-\tilde x^2(s_0)+ \int^t_{s_0}\Big(\mathcal A^1(s, x^1_s)-\mathcal A^2(s, x^2_s)\Big)ds\\
    &=\int^t_{s_0}\Big(\mathcal A^1(s, x^1_s)-\mathcal A^2(s, x^2_s)\Big)ds.
\end{align*}
For $\tilde x'\in C(\RR)$ defined via
$$\tilde x'(s):=1\{s\le s_0\}\tilde x^1(s)+1\{s>s_0\}\tilde x^2(s),$$
it holds that $\tilde x'(s)\le \tilde x^2(s)$ for all $s\le s_0$ and $\tilde x'(s)=\tilde x^2(s)$ for $s\ge s_0$. Then by Condition (i) in the statement of the lemma,
\begin{equation*}
    \mathcal A^2(s, x^2_s)\ge \mathcal A^1(s, x'_s), \qforallq s\ge s_0.
\end{equation*}
Therefore,
\begin{equation*}
    \tilde x^1(s)-\tilde x^2(s)\le \int^s_{s_0}\big(\mathcal A^1(u, x^1_u)-\mathcal A^1(u, x'_u)\Big)du\le C_1(t_0)\int^s_{s_0} \|x^1_u-x'_u\|_{C_r}du, \quad s\in[s_0,t_0),
\end{equation*}
where the second inequality follows from Condition (ii) in the statement.
Let
\begin{equation*}
g(s):=\sup_{u\in[s_0,s]}\tilde x^1(u)-\tilde x^2(u) \qforq s\in[s_0, t_0).
\end{equation*}
Because $\tilde x^1(s)=\tilde x'(s)$ for $s\le s_0$ and $\tilde x^1(s)>\tilde x^2(s)=\tilde x'(s)$ for $s\in[s_0, t_0)$, it must hold that
\begin{equation*}
\|\tilde x^1_s-\tilde x'_s\|_{C_r}=\sup_{u\in[s_0, s]}e^{r(u-s)}\big(\tilde x^1(u)-\tilde x^2(u)\big)\le g(s) \qforq s\in[s_0, t_0),
\end{equation*}
so that
\begin{equation*}
    \tilde x^1(s)-\tilde x^2(s)\le C_1(t_0)\int^s_{s_0}g(u)du,\qforallq s\in[s_0, t_0).
\end{equation*}
Note that $g(s)\ge0$ for $s\in[s_0, t_0)$ and that the RHS of the inequality above is nondecreasing. Hence,
\begin{equation*}
    g(s)\le \sup_{u\in[s_0,s]}C_1(t_0)\int^u_{s_0}g(v)dv=C_1(t_0)\int^s_{s_0}g(u)du,\qforq s\in[s_0,t_0).
\end{equation*}
Finally, by Gronwall's inequality, $g(t_0)\le g(s_0)e^{C_1(t_0)}=0$, in contradiction to the fact that $g(t_0)\ge\tilde x^1(t_0)-\tilde x^2(t_0)>0$.
It follows that there exists no $t_0$ as in the assumption by contradiction that we took, indicating that $\tilde x^2\ge \tilde x^1$, and, in turn, $x^2_t\ge x^1_t$, for all $t\ge0$.
\hfill$\square$

\subsection{Ergodicity of the Autonomous SFDE}
\label{secErgoA}
For $\mathcal A : C_r \ra \RR$, let
\begin{equation}
\label{EqSFDEA0}
    d\mathcal X(t)=\mathcal A(\bm x_t)dt+\sqrt{2} dB(t).
\end{equation}

\begin{theorem}
\label{ThmWu}
Consider the autonomous SFDE in \eqref{EqSFDEA0}.
\begin{enumerate}
    \item[(i)] If there exist constants $C_1\ge0$, $\kappa_1$, $\kappa_2\in\RR$ and a probability measure $\nu$ on $\RR_-$ satisfying
\begin{equation*}
    \int^0_{-\infty} e^{-2rs}\nu(s)ds<\infty,
\end{equation*}
    such that for all $\psi^1, \psi^2\in C_r$,
\begin{equation}  \label{EqLipA}
    |\mathcal A(\psi^1)-\mathcal A(\psi^2)| \le C_1\|\psi^1-\psi^2\|_{C_r}
\end{equation}
    and
\begin{align}    \label{EqWuCondition}
        (\psi^1(0)-\psi^2(0))\big(\mathcal A(\psi^1)-\mathcal A(\psi^2)\big) \le&\; -\kappa_1 (\psi^1(0)-\psi^2(0))^2\nonumber\\
        &+\kappa_2\int^0_{-\infty}(\psi^1(s)-\psi^2(s))^2\nu(ds),
\end{align}
then there exists a unique strong solution $\mathcal X$ to \eqref{EqSFDEA0} for any initial data $\bm x_0\in C_r$, and its segment process $\{\bm x_t\}$ is strong Markov.

\item[(ii)] If, in addition to the conditions in (i), there exist two constants $C_2, \alpha>0$ such that, for any $\psi\in C_r$, the unique solution $\mathcal X$ to \eqref{EqSFDEA0} with $\bm x_0=\psi$ satisfies
    \begin{align}
    \label{Eqhistorybound1}
    E[\|\bm x_t\|^2_{C_r}]\le C_2(1+e^{-\alpha t}\|\psi\|^2_{C_r}),\quad\text{for all $t \ge 0$}
    \end{align}
    then \eqref{EqSFDEA0} is ergodic.
\end{enumerate}
\end{theorem}

{\em Proof.}
Assertion (i) follows from Theorems 3.2 and 4.2 in \cite{SFDE}. In particular, since the diffusion coefficient in \eqref{EqSFDEA0} is constant, \eqref{EqLipA} and \eqref{EqWuCondition} are conditions (H1) and (H2) in \cite{SFDE}, respectively. Then, by Theorems 3.2 in \cite{SFDE}, \eqref{EqSFDEA0} has a unique strong solution, and by Theorem 4.2 in this latter reference, the segment process is strong Markov.

To prove Assertion (ii), we apply Theorem 3.1 in \cite{wang2022stochastic}.
To this end, we show that Assumptions 3.1 and 3.2 and Equation (3.2) in this reference hold for \eqref{EqSFDEA0}. Note that Assumption 3.2 in \cite{wang2022stochastic} follows immediately, due to the fact that the SFDE in \eqref{EqSFDEA0} has a constant diffusion coefficient.
To show that Assumption 3.1 in this reference holds, note that $|\psi(0)|\le \|\psi\|_{C_r}$ for all $\psi\in C_r$ and that
\begin{equation*}
    \int^0_{-\infty}|\psi(s)|^2\nu(ds)\le \|\psi\|_{C_r}\int^0_{-\infty} e^{-2rs}\nu(ds)
\end{equation*}
Therefore, \eqref{EqWuCondition} implies that, for some $C > 0$,
\begin{equation*}
     (\psi^1(0)-\psi^2(0))\big(\mathcal A(\psi^1)-\mathcal A(\psi^2)\big) \le C\|\psi^1-\psi^2\|^2_{C_r}, \qforallq \psi^1, \psi^2\in C_r.
\end{equation*}
Taking $\psi^2$ to be the zeroth function on $\RR_-$, the latter inequality implies the growth condition in Assumption 3.1 in \cite{wang2022stochastic}, and Assumption 3.1 in \cite{wang2022stochastic} holds by taking $\delta=1$, $K=C$, and for arbitrary $u$ and $\beta$.

To apply Theorem 3.1 in \cite{wang2022stochastic}, we take $V(\xi) :=\|\xi\|^2_{C_r}$ for $\xi\in C_r$, which satisfies $V(\xi)\ra\infty$ whenever $\|\xi\|_{C_r}\ra\infty$, as required. Further, for the Markov semigroup operator $P_t$ of the segment process $\{\bm x_t\}$ of \eqref{EqSFDEA0} it holds that $P_tV(\psi)=E[\|\bm x_t\|^2_{C_r}|\bm x_0=\psi]$ for $\psi\in C_r$, so that Equation (3.2) in \cite{wang2022stochastic} holds by virtue of \eqref{Eqhistorybound1}. Thus, the conditions of Theorem 3.1 in \cite{wang2022stochastic} are satisfied, so that \eqref{EqSFDEA0} is ergodic. \hfill$\square$

To apply Theorem \ref{ThmWu}(ii) we must show that the segment process of the solution to \eqref{EqSFDEA0} satisfies \eqref{Eqhistorybound1}. The next lemma provides a sufficient condition for \eqref{Eqhistorybound1} to hold.
\begin{lemma}
    \label{LemWu}
 Consider the infinite-delay SFDE \eqref{EqSFDEA0}. If, in addition to \eqref{EqLipA} and \eqref{EqWuCondition}, it holds that
    \begin{equation}
    \label{Eqwuhidden}
        \kappa_2\int^0_{-\infty}e^{-2rs}\nu(ds)<\kappa_1,
    \end{equation}
    then \eqref{Eqhistorybound1} holds for some constants $C_2$ and $\alpha$; in particular, the infinite-delay SFDE \eqref{EqSFDEA0} is ergodic.
\end{lemma}

{\em Proof.}
We apply Theorem 4.3 in \cite{SFDE}.
For $\lambda_i$, $1 \le i \le 3$, and the probability measures $\mu_1$ and $\mu_2$ in that theorem, we take $\lambda_1=\kappa_1$, $\lambda_2=\kappa_2$, $\lambda_3=0$, and $\mu_1 = \mu_2 = \nu$. Then the inequality in \eqref{Eqwuhidden} implies that $2\lambda_1> 2\lambda_2\mu_1^{(2r)}+\lambda_3\mu_2^{(2r)}$ (see also Equation (2.1) in \cite{SFDE}). It follows from \eqref{EqLipA} and \eqref{EqWuCondition} that Conditions (H1) and (H2) in \cite[Theorem 4.3]{SFDE} are satisfied.
Further, for
$$\kappa_2':=\kappa_2\int^0_{-\infty}e^{-2rs}\nu(ds),$$
which is $\lambda_2\mu_1^{(2r)}$ in the notation of \cite{SFDE},
Theorem 4.3 in the reference implies that there exist constants $\kappa\in(0, \min\{2r, 2\kappa_1-2\kappa'_2\})$ such that Equations (4.9) and (4.10) in this Theorem 4.3 hold.

Take $\{\bm x_t\}$ to be the segment process of the solution $\mathcal X$ to \eqref{EqSFDEA0} with deterministic initial data $\bm x_0=\psi\in C_r$ and take $\{\bm y_t\}$ to be the segment process of the solution $\mathcal Y$ to \eqref{EqSFDEA0} with initial data $\bm y_0=0$.
Couple $\mathcal X$ and $\mathcal Y$ together by giving both processes the same Brownian motion.
Taking $\varepsilon$ and $\lambda_e$ in \cite[Equation (4.10)]{SFDE} to be $\varepsilon=\lambda_e=\kappa/2$ gives
\begin{equation*}
    E[\|\bm x_t-\bm y_t\|^2_{C_r}]\le C_6\|\psi\|^2_{C_r} e^{-\alpha t}, \quad t\ge0,
\end{equation*}
for
\begin{equation*}
   \alpha=\kappa/2 \qandq C_6=2+\frac{2\kappa'_2}{2r-\kappa}+\frac{2}{\kappa e}\left(1+\frac{2\kappa'_2}{2r-\kappa}\right).
\end{equation*}
Next, applying \cite[ Equation (4.9)]{SFDE} to the segment process $\{\bm y_t\}$, gives
\begin{equation*}
    E[\|\bm y_t\|^2_{C_r}]\le C_4 e^{-\kappa t}+C_5\le C_4+C_5, \qforallq t\ge0,
\end{equation*}
where $C_4$ and $C_5$ are constants that do not depend on $t$.
Since $\|\bm x_t\|_{C_r}\le \|\bm y_t\|_{C_r}+\|\bm x_t-\bm y_t\|_{C_r}$, it holds that
\begin{equation*}
    E[\|\bm x_t\|^2_{C_r}\le 2E[\|\bm y_t\|^2_{C_r}]+2 E[\|\bm x_t-\bm y_t\|^2_{C_r}], \qforallq t\ge0
\end{equation*}
giving \eqref{Eqhistorybound1} for $C_2=2\max\{C_5, C_6\}$.
\hfill$\square$

\subsubsection{Proofs of Theorem \ref{ThmCrErgo} and Lemma \ref{LemSFDEH}.} \label{secProofThmCrErgo}

Since the functional $\mathcal L_\infty$ defined in \eqref{EqLinfty} depends only on the positive excursions of the segment process, the rate at which the memory of past positive excursions is damped differs from the rate at which past negative excursions are forgotten. Consequently, it is not possible to choose $\kappa_1$, $\kappa_2$, and $\nu$ for which both \eqref{EqWuCondition} and \eqref{Eqwuhidden} hold, and therefore Lemma \ref{LemWu} cannot be applied directly to \eqref{EqSFDEH} in the proof of Theorem \ref{ThmCrErgo}.
To prove the theorem, we instead couple the solution to \eqref{EqSFDEH} with solutions to two auxiliary infinite-delay SFDEs for which \eqref{EqWuCondition} and \eqref{Eqwuhidden} can be verified, implying that \eqref{Eqhistorybound1} holds for these two auxiliary systems.
We then apply the comparison principle in Lemma \ref{LemComparison} to show that the sample paths of the solutions to the two auxiliary systems provide upper and lower bounds to \eqref{EqSFDEH}, implying in turn, that \eqref{Eqhistorybound1} holds for \eqref{EqSFDEH}. To this end, notice that \eqref{EqSFDEH} can be written in the form \eqref{EqSFDEA0} by taking $\mathcal A = \mathcal H$ for
\begin{equation}
\label{mtcH}
    \mathcal H(\psi):=-\beta-(\theta\gamma+\phi(0))\psi(0)^++\psi(0)^-+\mathcal L_\infty(\psi),\quad\psi\in C_r.
\end{equation}



For the coupling argument, let
\begin{align*}
    \mathcal A^u(\psi):=\phi(0)\psi(0)^-+\mathcal H(\psi)\qandq \mathcal A^\ell(\psi):= \mathcal H(\psi)-\mathcal L_\infty(\psi), \quad \psi\in C_r.
\end{align*}

\begin{proposition} \label{Proplmu}
If $\gamma>0$, then there exist strictly positive constants $C^\ell_2$ and $\alpha^\ell$, and $C^u_2$ and $\alpha^u$, such that \eqref{EqSFDEA0} with $\mathcal A=\mathcal A^\ell$ and with $\mathcal A=\mathcal A^u$ each has a unique strong solution for any initial data $\bm x_0$ that satisfies \eqref{Eqhistorybound1} with $C^\ell_2$ and $\alpha^\ell$ and, respectively, $C^u_2$ and $\alpha^u$. Thus, in both cases, the infinite-delay SFDE is ergodic.
\end{proposition}

The proof of Proposition \ref{Proplmu} utilizes the next lemma, which will also be used in the proof of Theorem \ref{ThmRErgo}.

\begin{lemma}
\label{LemL}
The following hold.
\begin{itemize}
    \item[(i)] $\int^0_{-\infty}e^{-2rs}\phi'(-s)ds\ge -\phi(0)-\min\{1,\theta\gamma\}$; 
    \item [(ii)] For all $\psi^1$, $\psi^2\in C_r$ and for $K$ in \eqref{K},
    \begin{equation}
        \label{EqL2}
        |\mathcal L_t(\psi^1)-\mathcal L_t(\psi^2)|\le K\|\psi^1-\psi^2\|_{C_r}, \quad 0 \le t \le \infty. 
    \end{equation}
    \item [(iii)] For all $\psi^1$, $\psi^2\in C_r$,
    \begin{align}
        \label{EqL3}
    &(\psi^2(0)-\psi^1(0))(\mathcal L_\infty(\psi^2)-\mathcal L_\infty(\psi^1)\nonumber\\
    \le&\;\frac{\phi(0)}{2}(\psi^1(0)-\psi^2(0))^2
    -\frac{1}{2}\int^0_{-\infty}(\psi^1(s)-\psi^2(s))^2\phi'(-s)ds.
    \end{align}
\end{itemize}
\end{lemma}
Observe that $t$ in \eqref{EqL2} has values in $\RR_+ \cup \{\infty\}$, so that the elements of the family of functionals $\{\mathcal L_t : t \in [0, \infty)\}$, as well as $\mathcal L_\infty$, are all Lipschitz continuous functionals under the $C_r$-norm with the same Lipschitz constant $K$.

{\em Proof of Lemma \ref{LemL}.}
To prove assertion (i), recall that $\phi(u) \leq K e^{-u}$ by Lemma \ref{Lemphi}(i).
This, together with the fact that $r<1/2$, gives
\begin{equation*}
    \int_0^\infty \phi(u) e^{2ru} \, du \leq \frac{K}{1 - 2r}\qandq\lim_{t\tinf} e^{2rt}\phi(t)=0.
\end{equation*}
Integrating by parts gives
    $$
    \int_{-\infty}^0 e^{-2rs} \phi'(-s) \, ds = \int_0^\infty e^{2ru} \phi'(u) \, du =
    -\phi(0) - 2r \int_0^\infty \phi(u) e^{2ru} \, du\ge -\phi(0)-\frac{2rK}{1-2r},
    $$
    and Assertion (i) then follows by plugging the value of $r$ in \eqref{r_value}.

To prove assertion (ii), note that by \eqref{Eqpm},
\begin{equation*}
|\psi^1(s)^+ - \psi^2(s)^+| \leq \|\psi^1 - \psi^2\|_{C_r} e^{rs} \qforq \psi^1, \psi^2\in C_r \qandq s\le 0.
\end{equation*}
Therefore,
    $$
    |\mathcal{L}_t(\psi^1) - \mathcal{L}_t(\psi^2)| \leq \|\psi^1 - \psi^2\|_{C_r} \int_0^\infty e^{ru} |\phi'(u)| \, du.
    $$
    Since $|\phi'(u)| \leq K e^{-u}$ for all $u\ge0$ by Lemma \ref{Lemphi}(ii), it holds that
    $$
    \int_0^\infty e^{ru} |\phi'(u)| \, du \leq K \int_0^\infty e^{(1-r)u} \, du\le 2K,
    $$
    from which \eqref{EqL2} follows.

To prove assertion (iii), the inequality $2ab\le a^2+b^2$ for $a$, $b\in \RR$ gives
\begin{align*}
    &(\psi^1(0)-\psi^2(0))\big(\mathcal L_\infty(\psi^1)-\mathcal L_\infty(\psi^2)\big)\nonumber\\
    & \le \frac{\phi(0)}{2}(\psi^1(0)-\psi^2(0))^2+ \frac{1}{2\phi(0)}\big(\mathcal L_\infty(\psi^1)-\mathcal L_\infty(\psi^2)\big)^2.
\end{align*}
Expanding the expression of $\mathcal L_\infty$,
\begin{align*}
    \big(\mathcal L_\infty(\psi^1)-\mathcal L_\infty(\psi^2)\big)^2 &= \Big(\int^0_{-\infty}(\psi^1(s)^+-\psi^2(s)^+)(-\phi'(-s))ds\Big)^2\\
    & \le \Big(\int^0_{-\infty}|\psi^1(s)-\psi^2(s)|(-\phi'(-s))ds\Big)^2\\
    & \le \int^0_{-\infty}|\psi^1(s)-\psi^2(s)|^2(-\phi'(-s))ds\int^0_{-\infty} (-\phi'(-s)ds)\\
    & = -\phi(0)\int^0_{-\infty}(\psi^1(s)-\psi^2(s))^2\phi'(-s)ds,
\end{align*}
implying \eqref{EqL3}.
Here, the first inequality follows from the inequality $|a^+-b^+|\le |a-b|$ for all $a$, $b\in\RR$ and the second inequality follows from Cauchy-Schwarz inequality and the fact that $\phi'(t)\le0$ for all $t\ge0$.
    \hfill $\square$


{\em Proof of Proposition \ref{Proplmu}.}
We first prove the result for $\mathcal A=\mathcal A^\ell$ by applying Theorem \ref{ThmWu}(i) and Lemma \ref{LemWu}. To this end, we demonstrate that \eqref{EqLipA}, \eqref{EqWuCondition} and \eqref{Eqwuhidden} hold for some probability measure $\nu$ with parameters
\begin{equation} \label{constants1}
    C_1 = 1+\phi(0)+\theta\gamma, \quad \kappa_1 = \min\{1,\theta\gamma+\phi(0)\}, \quad \kappa_2 = 0.
\end{equation}
Since \eqref{Eqwuhidden} holds trivially for our choice of $\kappa_2$, we need only to show that the other two inequalities are satisfied. To show that \eqref{EqLipA} holds, notice that
\begin{equation*}
    \mathcal A^\ell(\psi)=-(\theta\gamma+\phi(0)) \psi(0)^++ \psi(0)^-.
\end{equation*}
Then \eqref{EqLipA} follows immediately from the fact that
$|\psi^1(0)^\pm-\psi^2(0)^\pm|\le \|\psi^1-\psi^2\|_{C_r}$.

To show \eqref{EqWuCondition}, we will use the facts that, for all $a_1$, $a_2\in\RR$,
\begin{equation*}
    (a_1-a_2)(a_1^+-a_2^+)\ge 0,\quad (a_1-a_2)(a_2^--a_1^-)\ge0\qandq a_1-a_2=a_1^+-a_2^+-a_1^-+a_2^-,
\end{equation*}
so that
\begin{align}
\label{EqAl12}
        (\theta\gamma+\phi(0))(a_1-a_2)(a_1^+-a_2^+)+(a_1-a_2)(a_2^--a_1^-)\ge \min\{\theta\gamma+\phi(0),1\}(a_1-a_2)^2.
\end{align}
Noting that
\begin{equation*}
    \mathcal A^\ell(\psi^1)-\mathcal A^\ell(\psi^2)=-(\theta\gamma+\phi(0)) (\psi^1(0)^+-\psi^2(0)^+)+ (\psi^1(0)^--\psi^2(0)^-)
\end{equation*}
and taking $a_i=\psi^i(0)$ in \eqref{EqAl12} gives
\begin{align}
\label{EqWuell}
    (\psi^1(0)-\psi^2(0))\big(\mathcal A^\ell(\psi^1)-\mathcal A^\ell(\psi^2)\big)\le -\min\{\theta\gamma+\phi(0),1\}( \psi^1(0)-\psi^2(0))^2,
\end{align}
which is \eqref{EqWuCondition} for the parameters in \eqref{constants1}. Thus, by Theorem \ref{ThmWu}(i) the SFDE in \eqref{EqSFDEA0} with $\mathcal A=\mathcal A^\ell$ has a unique strong solution whose segment process is strong Markov, and by Lemma \ref{LemWu}, \eqref{Eqhistorybound1} holds for this SFDE with some constant $C^\ell_2$ and $\alpha^\ell$, implying that it is ergodic.

For the SFDE \eqref{EqSFDEA0} with $\mathcal A=\mathcal A^u$, we take, for $K$ in \eqref{K},
\begin{equation} \label{constants2}
   C_1=K+1+\theta\gamma+\phi(0), \quad \kappa_1=\min\{1,\theta\gamma\}+\phi(0)/2, \quad \kappa_2=\phi(0)/2,
\end{equation}
and 
\begin{equation} \label{nu}
    \nu((a,b]) := {1 \over \phi(0)} \int^b_a\phi'(-s)ds, \qforq (a,b] \subseteq \RR_-.
\end{equation}
It follows from Lemma \ref{Lemphi} that $\phi'(s)/\phi(0)$ is a probability density function with $\RR_+$ as it support. Hence, $\nu$ in \eqref{nu} is a probability measure on $\RR_-$.

Now, \eqref{EqLipA} follows similarly to the case $\mathcal A=\mathcal A^\ell$ by employing Lemma \ref{LemL}(ii) and noting that
\begin{equation*}
    \mathcal A^u(\psi)=-\beta-\theta\gamma\psi(0)^++\psi(0)^-+\phi(0)\psi(0)+\mathcal L_\infty(\psi).
\end{equation*}
Next, to prove \eqref{EqWuCondition}, we expand the left-hand side of \eqref{EqWuCondition} as follows.
\begin{align}
\label{EqAu12}
    &(\psi^1(0)-\psi^2(0))\Big(\mathcal A^u(\psi^1)-\mathcal A^u(\psi^2)\Big)\nonumber\\
    & = (\psi^1(0)-\psi^2(0))\Big(-\theta\gamma(\psi^1(0)^+-\psi^2(0)^+)+(\psi^1(0)^--\psi^2(0)^-)\Big)\nonumber\\
    & \quad -\phi(0)(\psi^1(0)-\psi^2(0))^2+(\psi^1(0)-\psi^2(0))(\mathcal L_\infty(\psi^1)-\mathcal L_\infty(\psi^2)).
\end{align}
For the first term on the RHS of \eqref{EqAu12}, similar arguments to \eqref{EqAl12} give that
\begin{align*}
    &(\psi^1(0)-\psi^2(0))\Big(-\theta\gamma (\psi^1(0)^+-\psi^2(0)^+)+(\psi^1(0)^--\psi^2(0)^-)\Big)\\
    & \le  -\min\{\theta\gamma,1\} (\psi^1(0)-\psi^2(0))^2.
\end{align*}
It then follows from Lemma \ref{LemL}(iii) and the choice of $\nu$ in \eqref{nu} that
\begin{align*}
    &(\psi^1(0)-\psi^2(0))\Big(\mathcal A^u(\psi^1)-\mathcal A^u(\psi^2)\Big)\\
    & \le  -\big(\min\{\theta\gamma,1\}+\phi(0)/2\big)(\psi^1(0)-\psi^2(0))^2
    +\frac{\phi(0)}{2}\int^0_{-\infty}(\psi^1(s)-\psi^2(s))^2\nu(ds),
\end{align*}
which is \eqref{EqWuCondition} for the parameters in \eqref{constants2}.

Finally, to show that \eqref{Eqwuhidden} holds, note that
\begin{align*}
    \kappa_2\int^0_{-\infty}e^{-2rs}\nu(ds)=\frac{1}{2}\int^0_{-\infty}e^{-2rs}\phi'(-s)ds\le \frac{\min\{\theta\gamma,1\}+\phi(0)}{2}<\kappa_1.
\end{align*}
where the inequality follows from Lemma \ref{LemL}(i) and the fact that $\gamma>0$.
Therefore, by Theorem \ref{ThmWu}(i), the SFDE in \eqref{EqSFDEA0} with $\mathcal A=\mathcal A^u$ has a unique strong solution, and by Lemma \ref{LemWu}, \eqref{Eqhistorybound1} holds for some constant $C^u_2$ and $\alpha^u$, implying that this SFDE is ergodic.
\hfill$\square$


{\em Proof of Lemma \ref{LemSFDEH}.}
Due to Theorem \ref{ThmWu}, it is sufficient to verify that \eqref{EqLipA} and \eqref{EqWuCondition} hold for the SFDE in \eqref{EqSFDEA0} with $\mathcal A=\mathcal H$, for $\mathcal H$ in \eqref{mtcH}, which is simply the SFDE in \eqref{EqSFDEH}.
First, it follows from similar arguments to those in the proof of Proposition \ref{Proplmu}, that \eqref{EqLipA} holds with $C_1 = K + 1+\theta\gamma+\phi(0)$.
It also follows from \eqref{EqWuell} and Lemma \ref{LemL}(iii) that, for $\nu$ in \eqref{nu},
\begin{align*}
    (\psi^1(0)-\psi^2(0)) \Big(\mathcal H(\psi^1)-\mathcal H(\psi^2)\Big) & \le (-\min\{1,\theta\gamma\}+\phi(0)/2)(\psi^2(0)-\psi^1(0))^2\\
    & \quad + (\phi(0)/2)\int^0_{-\infty}(\psi^1(s)-\psi^2(s))^2\nu(ds).
\end{align*}
Therefore, \eqref{EqWuCondition} holds with $\kappa_1=\min\{1, \theta\gamma\}-\phi(0)/2$, $\kappa_2=\phi(0)/2$, and $\nu$ in \eqref{nu}.
By Theorem \ref{ThmWu}, the equation \eqref{EqSFDEH} has a unique strong solution for any $\bm x_0\in C_r$.

Second, the initial data $\bm x_0$ satisfying $\bm x_0(s)\le0$ w.p.1 for $s\le 0$, implies that $\mathcal L_t(\bm x_t)=\mathcal L_\infty(\bm x_t)$ for any $t\ge0$. In addition, $\Phi_0$ being a constant process, with $\Phi_0(t)=\Phi_0(0)$ for any $t\ge0$, implies that the solution $\mathcal X$ to \eqref{EqSFDEH} is also the solution to \eqref{EqSFDENH}, as stated. \hfill$\square$

{\em Proof of Theorem \ref{ThmCrErgo}.} We begin by proving the statement of the theorem for the case $\gamma > 0$. We have shown in the proof of Lemma \ref{LemSFDEH} above that \eqref{EqLipA} and \eqref{EqWuCondition} hold for the SFDE \eqref{EqSFDEH}. 
By virtue of Theorem \ref{ThmWu}(ii), it remains to show that \eqref{Eqhistorybound1} holds.
To this end, we couple the unique strong solution $\mathcal X$ to \eqref{EqSFDEH} with the unique strong solutions $\mathcal X^\ell$ and $\mathcal X^u$ to \eqref{EqSFDEA0} with $\mathcal A=\mathcal A^\ell$ and $\mathcal A=\mathcal A^u$, respectively, by giving all three processes the same (deterministic) initial data $\psi \in C_r$ and the same Brownian motion $B := \{B(t) : t \ge 0\}$. We denote the corresponding segment processes by $\{\bm x^\ell_t\}$, $\{\bm x^u_t\}$ and $\{\bm x_t\}$.

We claim that $\mathcal X^\ell\le \mathcal X\le \mathcal X^u$ w.p.1. To prove this claim, recall that the infinite-delay SFDE \eqref{EqSFDEH} is the infinite-delay SFDE \eqref{EqSFDEA0} with $\mathcal A=\mathcal H$, for $\mathcal H$ defined in \eqref{mtcH}. we fix a sample path of the Brownian motion $B$, and take $\mathcal A_1(t,\scdot)=\mathcal A^\ell(\scdot)$, $\mathcal A_2(t,\scdot)=\mathcal H(\scdot)$ and $\varphi_1=\varphi_2=\sqrt{2}B$ in Lemma \ref{LemComparison}, so that the differential form of the two equations in \eqref{EqFDE} are the SFDE \eqref{EqSFDEA0} with $\mathcal A=\mathcal A_1$ and $\mathcal A=\mathcal A_2$, respectively. 
We next take $x^1_0=x^2_0=\bm x_0$, so that $\tilde x^1=\mathcal X^\ell$ and $\tilde x^2=\mathcal X$ in \eqref{EqFDE}.
The choice of $\mathcal L_\infty$ in \eqref{EqL} implies that $\mathcal L_\infty(\psi^2)\ge \mathcal L_\infty(\psi^1)$ for $\psi^2\ge\psi^1$.
Therefore, $\mathcal H(\psi^2)\ge \mathcal H(\psi^1)\ge \mathcal A^\ell (\psi^1)$ for all $\psi^1$, $\psi^2\in C_r$ with $\psi^2\ge\psi^1$ and $\psi^2(0)=\psi^1(0)$.
In the proof of Proposition \ref{Proplmu}, we have shown that the functional $\mathcal A_1(t, \scdot)=\mathcal A^\ell (\scdot)$ is Lipschitz continuous under the $C_r$ norm.
As a result, the conditions of Lemma \ref{LemComparison} are satisfied, implying that $\mathcal X\ge \mathcal X^\ell$ w.p.1.
Next, we take $\mathcal A_1(t,\scdot)=\mathcal H(\scdot)$, $\mathcal A_2(t,\scdot)=\mathcal A^u(\scdot)$, $x^1_0=x^2_0=\bm x_0$, and $\varphi_1=\varphi_2=\sqrt{2}B$, so that $\tilde x^1=\mathcal X$ and $\tilde x^2=\mathcal X^u$.
It again follows from \eqref{EqL} that $\mathcal A^u(\psi^2)\ge \mathcal A^u(\psi^1)\ge \mathcal H(\psi^1)$ for all $\psi^1$, $\psi^2\in C_r$, with $\psi^2\ge\psi^1$ and $\psi^2(0)=\psi^1(0)$,
and that the conditions of Lemma \ref{LemComparison} are satisfied. Thus, $\mathcal X^u\ge \mathcal X$ w.p.1.

To summarize, we have shown that $\mathcal X^u\ge \mathcal X\ge \mathcal X^\ell$ w.p.1.
Hence, $|\mathcal X(t)|\le |\mathcal X^\ell(t)|+|\mathcal X^u(t)|$ for all $t\ge0$ implying that $\|\bm x_t\|^2_{C_r}\le \|\bm x^\ell_t\|^2_{C_r}+\|\bm x^u_t\|^2_{C_r}$.
It follows from Proposition \ref{Proplmu} that \eqref{Eqhistorybound1} holds for the infinite-delay SFDE \eqref{EqSFDEH} with $C_2=C_2^\ell+C_2^u$ and $\alpha=\min\{\alpha^\ell, \alpha^u\}$.
Since we have shown that \eqref{EqLipA}--\eqref{Eqhistorybound1} hold for \eqref{EqSFDEH}, this infinite-delay SFDE is ergodic by Theorem \ref{ThmWu}(ii).

We next prove the statement of the theorem for the case $\beta > 0$. In this case, we need only consider the case $\gamma = 0$, in which case $\phi=0$ by Lemma \ref{Lemphi}(iii). Hence, the SFDE \eqref{EqSFDEH} degenerates to the SDE
\begin{equation*}
    d\mathcal X(t)=-\beta+\mathcal X(t)^-dt+\sqrt{2}dB(t),
\end{equation*}
which is the SDE of the Halfin-Whitt diffusion \eqref{EqDiffusionC}, and is well-known to be ergodic when $\beta > 0$; see \cite{halfin1981heavy}.
\hfill$\square$

\subsection{Ergodicity of the Nonautonomous SFDE}

To prove Theorem \ref{ThmRErgo}, define the following process $\wt\Phi \in C(\RR)$
\begin{equation} \label{EqwtPhi0}
    \wt{\Phi}(t):=
    \begin{cases}
    \Phi_0(0)^+ & t < 0, \\
    \Phi_0(0)^-e^{-rt}+\Phi_0(t)-re^{-rt}\int^t_0 \Phi_0(s)e^{rs}ds & t \ge 0.
    \end{cases}
\end{equation}

\begin{lemma}
    \label{LemwtPhi}
    If $\gamma>0$ and the nondecreasing process $\Phi$ satisfies the conditions in Theorem \ref{ThmRErgo}, then
    \[
        0\le \wt\Phi(t)=\Phi_0(t)+\Phi_0(0)^--r\int^t_0\wt\Phi(s)ds  \qforallq t\ge0,
        \]
        and $\|\bm \varphi_t\|_{C_r} \ra 0$ w.p.1 as $t\tinf$,
    where $\{\bm\varphi_t\}$ is the segment process of $\wt\Phi$.
\end{lemma}

{\em Proof of Lemma \ref{LemwtPhi}.}
It is straightforward to check that the expression for $\wt \Phi$ in the statement of the lemma holds. That it is nonnegative follows from Gronwall's inequality and the fact that $t\mapsto\Phi_0(t)+\Phi_0(0)^-$ is a nonnegative and nondecreasing process.
To prove the stated convergence of $\|\varphi_t\|_{C_r}$, we first observe that
\begin{equation}
\label{Eqbmvarphi}
\|\bm \varphi_t\|_{C_r}=\max\{ e^{-rt}\Phi_0(0)^+,\sup_{s\in[0,t]}e^{r(s-t)}\wt\Phi(s)\}.
\end{equation}
Since the first term on the RHS of \eqref{Eqbmvarphi} trivially converges to $0$ w.p.1 as $t\tinf$, we need only consider the second term.
To this end, notice that
\begin{equation*}
    \int^s_0\Phi_0(u+1)e^{ru}du=e^{-r}\int^{s+1}_0\Phi_0(u)e^{r u}du-e^{-r}\int^1_0 \Phi_0(u)e^{ru}du,\quad s \ge 0,
\end{equation*}
which can be rewritten as follows
\begin{align*}
    \int^s_0\big(\Phi_0(u+1)-\Phi_0(u)\big)e^{r u}du=&\;e^{-r}\int^1_0\Phi_0(u)e^{ru}du\\
    &\;-e^{-r}\int^{s+1}_s\Phi_0(u)e^{ru}du-(1-e^{-r})\int^s_0 \Phi_0(u)e^{ru}du.
\end{align*}
Together with \eqref{EqwtPhi0}, straightforward computation yields that, for $0\le s\le t$,
\begin{align} \label{EqPhiwt}
    e^{r(s-t)}\wt\Phi(s)&=\Phi_0(0)^-e^{-rt}+e^{r(s-t)}\Phi_0(s)-re^{-rt}\int^s_0 \Phi_0(u)e^{ru}du \nonumber\\
    &=\Phi_0(0)^-e^{-rt}
    - \frac{r e^{-r t}}{e^{r}-1}\int^{s+1}_s\Big(\Phi_0(u)-\Phi_0(s)\Big)e^{ru}du  \nonumber\\
    & \quad +\frac{r e^{-r t}}{1-e^{-r}}\Big(\int^1_0 \Phi_0(u)e^{r(u-1)}du + \int^s_0\big(\Phi_0(u+1)-\Phi_0(u))e^{r u}du\Big).
\end{align}
Clearly, the first two terms on the RHS of the second equality of \eqref{EqPhiwt} converge to $0$ w.p.1 as $t\tinf$. For the third term, the fact that $\Phi_0$ is a nondecreasing process implies that
\begin{equation*}
    0\le \frac{r e^{-r t}}{e^{r}-1}\int^{s+1}_s\Big(\Phi_0(u)-\Phi_0(s)\Big)e^{ru}du\le \frac{e^{r(s-t)}}{e^{r}-1}\Big(\Phi_0(s+1)-\Phi_0(s)\Big).
\end{equation*}
Because $\sup_{s\in[0,t]}e^{r(s-t)}|x(s)|\ra0$ as $t\tinf$ for any $x\in C(\RR_+)$ such that $|x(t)|\ra0$ as $t\tinf$, the fact that $\Phi_0(t+1)-\Phi_0(t)$ converges w.p.1 to $0$ as $t\tinf$ implies that
\begin{equation*}
    \sup_{s\in[0,t]}\frac{r e^{-r t}}{e^{r}-1}\int^{s+1}_s\Big|\Phi_0(u)-\Phi_0(s)\Big|e^{ru}du\ra 0,\quad w.p.1 \qasq t\tinf.
\end{equation*}
Finally, for the fourth term on the RHS of \eqref{EqPhiwt} we again use the fact that $e^{-rt}\int^t_0 x(s)e^{rs}ds\ra0$ as $t\tinf$ for any $x\in C(\RR_+)$ with $x(t)\ra0$.
Therefore, since $\Phi_0$ is nonincreasing and $\Phi_0(t+1)-\Phi_0(t)\ra0$ w.p.1, it holds that
\begin{equation*}
    \sup_{s\in[0,t]}\frac{r e^{-r t}}{1-e^{-r}}\int^s_0\Big(\Phi_0(u+1)-\Phi_0(u)\Big)e^{r u}du\le \frac{r e^{-r t}}{1-e^{-r}}\int^t_0\Big(\Phi_0(u+1)-\Phi_0(u)\Big)e^{r u}du,
\end{equation*}
which converges to $0$ w.p.1 as $t\tinf$.

To summarize, we have shown that all four terms on the RHS of the second equality of \eqref{EqPhiwt} converge to $0$ w.p.1, implying that, as $t\tinf$, $\sup_{s\in[0,t]}e^{r(s-t)}\wt\Phi(s) \ra 0$ w.p.1, and hence $\|\bm \varphi_t\|_{C_r} \ra 0$ w.p.1, as stated.
\hfill$\square$

{\em Proof of Theorem \ref{ThmRErgo}.}
We consider the case $\gamma>0$ and $\beta > 0$ separately, starting with $\gamma > 0$.

{\bf Case 1: $\mathbf{\gamma > 0}$.} Consider the SFDE in \eqref{EqSFDENH} with initial data $\bm y_0\in C_r$, where $\bm y_0(s)=-\Phi_0(0)^-$ for all $s\le 0$, and let $\mathcal Y$ be the unique strong solution to this SFDE. We couple $\mathcal Y$ with the unique strong solution $\mathcal X$ in the statement of the theorem by giving both solutions the same Brownian motion in \eqref{EqSFDENH}.
We first show that, for $\wt\Phi$ in \eqref{EqwtPhi0},
$$\mathcal Y\le \mathcal X\le \mathcal Y+\wt\Phi \quad w.p.1.$$
To this end, in Lemma \ref{LemComparison} we take
\begin{equation*}
    \mathcal A_1(\psi)=\mathcal A_2(\psi):=-\beta-(\theta\gamma+\phi(0))\psi(0)^++\psi(0)^-+\mathcal L_t(\psi),\quad\psi\in C_r,
\end{equation*}
$\varphi_1=0\eta+\sqrt{2}B$ and $\varphi_2(t)=\Phi_0(t)-\Phi_0(0)+\sqrt{2}B(t)$.
With these $\varphi_1$ and $\varphi_2$, the two FDEs in \eqref{EqFDE} become the SFDE in \eqref{EqSFDENH}, 
and taking $x^2_0 := \bm x_0$ and $x^1_0 := \bm y_0$, gives that $ \mathcal X$ and $\mathcal Y$ are, respectively, the unique strong solutions to these two SFDEs.
Since $\varphi_2(t)-\varphi_1(t)$ is nondecreasing w.p.1 and $\bm x_0\ge \bm y_0$, it follows from Lemma \ref{LemL}(ii) that condition (ii) of Lemma \ref{LemComparison} holds as well.
Therefore, all the conditions of Lemma \ref{LemComparison} are satisfied, implying that $\mathcal X\ge \mathcal Y$ w.p.1.

We next show that $\mathcal X \le \mathcal Y + \wt\Phi$.
Since $\mathcal X$ solves \eqref{EqSFDENH} with initial data $\bm x_0$, it follows from Theorem \ref{ThmSFDE} that the restriction of $\mathcal X$ to $C(\RR_+)$ solves the integral equation \eqref{EqY}. Similarly, the restriction of $\mathcal Y$ to $C(\RR_+)$ solves the integral equation \eqref{EqY} when $\Phi_0$ is replaced with the constant process $\bm y_0(0)=-\Phi_0(0)^-$.
Then
\begin{align*}
    \mathcal X(t)-\mathcal Y(t)=&\Phi_0(t)-\bm y_0(0)-\theta\gamma\int^t_0(\mathcal X(s)^+-\mathcal Y(s)^+)ds+\int^t_0(\mathcal X(s)^--\mathcal Y(s)^-)ds\\
    &-\int^t_0(\mathcal X(s)^+-\mathcal Y(s)^+)\phi(t-s)ds, \quad t \ge 0.
\end{align*}
Now, the inequality $\mathcal X\ge \mathcal Y$ w.p.1 proved above implies that $\mathcal X(s)^+\ge \mathcal Y(s)^+$ w.p.1, and together with the fact that $\phi\ge0$, we have that
\begin{align*}
    \mathcal X(t)-\mathcal Y(t) &\le \Phi_0(t)+\Phi_0(0)^--\theta \gamma\int^t_0(\mathcal X(s)^+-\mathcal Y(s)^+)ds+\int^t_0(\mathcal X(s)^--\mathcal Y(s)^-)ds\\
    &\le \Phi_0(t)+\Phi_0(0)^--r\int^t_0(\mathcal X(s)^+-\mathcal Y(s)^+)ds+r\int^t_0(\mathcal X(s)^--\mathcal Y(s)^-)ds\\
    &=\Phi_0(t)+\Phi_0(0)^--r\int^t_0(\mathcal X(s)-\mathcal Y(s))ds,
\end{align*}
where the second inequality utilizes the inequalities $\mathcal X^+\ge \mathcal Y^+$, $\mathcal X^-\le \mathcal Y^-$ and $r\le \min\{1,\theta\gamma\}$.

It then follows from the fact that $\Phi_0$ is a nondecreasing process and Gronwall's inequality that
\begin{align*}
    \mathcal X(t)-\mathcal Y(t)&\le \Phi_0(t)+\Phi_0(0)^--re^{-rt}\int^t_0 (\Phi_0(s)+\Phi_0(0)^-)e^{rs}ds\\
    &=\Phi_0(0)^-e^{-rt}+\Phi_0(t)-re^{-rt}\int^t_0 \Phi_0(s)e^{rs}ds \\
    &=\wt\Phi(t), \quad t\ge0.
\end{align*}
Therefore, $\mathcal Y\le \mathcal X\le \mathcal Y+\wt\Phi$. Applying Lemma \ref{LemwtPhi} then gives that $\|\bm x_t-\bm y_t\|_{C_r} \ra 0$ w.p.1 as $t\tinf$, so that $\bm x_t - \bm y_t \ra 0\eta'$ w.p.1 in $C_r$ as $t\tinf$, where $\eta'$ is the identity element of $C_r\subseteq C(\RR_-)$, namely, $\eta'(s) = s$ for all $s\le 0$.
Since $\mathcal Y$ is the unique strong solution to the autonomous SFDE \eqref{EqSFDEH} by Theorem \ref{ThmSFDE}, and since $\gamma > 0$, it follows from Theorem \ref{ThmCrErgo} that $\bm y_t\Ra \bm x_\infty$ as $t\tinf$, so that $(\bm y_t, \bm x_t-\bm y_t)\Ra (\bm x_\infty,\eta')$ in $C_r\times C_r$ as $t\tinf$.
Finally, it follows from the fact that addition is continuous in $C_r$ that $\bm x_t \Ra \bm x_\infty$, and therefore $\mathcal X(t) \Ra X(\infty)=\bm x_\infty(0)$ in $\RR$ as $t\tinf$.

{\bf Case 2: $\mathbf{\beta>0}$.} We need only consider the case $\gamma = 0$.
Then the restriction $X$ of $\mathcal X$ to $C(\RR_+)$ is the unique strong solution to \eqref{EqY} in Theorem \ref{ThmY} which, because $\phi = 0 \eta$ when $\gamma = 0$ by Lemma \ref{Lemphi}(iii), takes the simplified form
\begin{equation} \label{eqSDE55}
  dX(t)=d\Phi_0(t) + (-\beta+X(t)^-)dt+\sqrt{2}dB(t).
\end{equation}

For $\varepsilon\in(0, \beta)$, let
\begin{equation*}
    t_\varepsilon:=
    \begin{cases}
    \sup\{t>0: \Phi_0(t+1)-\Phi_0(t)>\varepsilon\} &\qifq \Phi_0(1)-\Phi_0(0)>\varepsilon,\\
    0 &\qifq \Phi_0(1)-\Phi_0(0)\le\varepsilon,
    \end{cases}
\end{equation*}
and observe that $t_\varepsilon<\infty$ w.p.1, because $\Phi_0(t+1)-\Phi_0(t)\ra 0$ w.p.1 as $t\tinf$ by assumption.

For
\begin{equation*}
    \wh\Phi_\varepsilon(t):=\Phi_0(\min\{t, t_\varepsilon\})+\varepsilon(t-t_\varepsilon)^+, \quad t\in\RR,
\end{equation*}
let $Y$ be the unique strong solutions to the SDE
\begin{align*}
    dY(t)=d\wh \Phi_\varepsilon(t) + (-\beta +Y(t)^-)dt+\sqrt{2}dB(t), \quad Y(0) = X(0),
\end{align*}
and let $X_C$ be the Halfin-Whitt diffusion in \eqref{EqDiffusionC},  namely, the unique strong solution to the SDE
\begin{equation*}
    dX_C(t)=(-\beta+X_C(t)^-)dt+\sqrt{2}dB(t), \quad X_C(0) = X(0).
\end{equation*}
We couple $X$, $X_C$ and $Y$ together by giving all three processes the same Brownian motion $B$ (in addition to the same value $X(0)$ at time $0$).

Clearly, $\wh\Phi_\varepsilon(t)=\Phi_0(t)$ on $t\le t_\varepsilon$ and $\wh\Phi_\varepsilon(t)-\Phi_0(t)$ is a nondecreasing process.
Using similar arguments to those in the proof of Case 1 above, we can show that $X_C\le X\le Y$ w.p.1, so that for all $a \in \RR$,
\begin{equation*}
    \liminf_{t\tinf}P(X_C(t)> a)\le \liminf_{t\tinf}P(X(t)> a)\le \limsup_{t\tinf}P(X(t)> a)\le \limsup_{t\tinf}P(Y(t)> a).
\end{equation*}
Now, $X_C(t)\Ra X_C(\infty)$ in $\RR$ as $t\tinf$, where, by \cite[Theorem 1]{halfin1981heavy} and with $F_N$ denoting the cdf of the standard normal random variable,
\begin{align}
\label{EqHWStationary}
  &P(X_C(\infty)>0)=(1+\sqrt{2\pi}\beta e^{\beta^2/2}F_N(\beta))^{-1}, \quad P(X_C(\infty)>a|X_C(\infty)>0)=e^{-\beta a}, \qandq\nonumber\\
  &P( X_C(\infty)\le a|X_C(\infty)\le 0)=F_N(\beta+a)/F_N(\beta), \qforallq a \in \RR.
\end{align}
Observe that $d\wh\Phi_\varepsilon = \varepsilon$ for all $t > t_\varepsilon$, so that $\{Y(t) : t \ge t_\varepsilon$\} is the unique strong solution to the Halfin-Whitt SDE (which characterizes $X_C$), initialized at $Y(t_\varepsilon)$, with drift coefficient $\beta - \varepsilon$. Thus, the stationary distribution of $Y$ is the same as in \eqref{EqHWStationary}, but with $\beta$ replaced by $\beta-\varepsilon$.
The continuity in $\beta$ of the expressions in \eqref{EqHWStationary} implies that, upon taking the limit $\varepsilon \ra 0$,
\begin{equation*}
    \lim_{t\tinf}P(X(t)> a)=P(X_C(\infty)>a) \qforallq a\in\RR,
\end{equation*}
so that $X(t) \Ra X_C(\infty)$ in $\RR$ as $t\tinf$.
Thus, $X$, and therefore also $\mathcal X$, are ergodic, with a stationary distribution characterized via \eqref{EqHWStationary}.
\hfill$\square$

\section{Proof of the FCLT}
\label{secProof}

We now prove the FCLT in Theorem \ref{ThmFCLTG}, starting with a sample path representation of $X^n$, $n \ge 1$, building on the decomposition of the service-time distribution in Lemma \ref{LemDecompose}.

\subsection{Sample-Path Representation} \label{secTransient}

Let $A$ be a unit-rate Poisson process on $\RR$, defined via
\begin{equation*}
    A(t)=\begin{cases}
        A_1(t), & \qforq t\ge0,\\
        -A_2(-t), &\qforq t<0,
    \end{cases}
\end{equation*}
where $A_1$ and $A_2$ are two independent unit-rate Poisson processes on $\RR_+$. Note that  $A(0) = 0$ and $A(t) \le 0$ w.p.1 for $t < 0$.
Let $A^n(t):=A(\lambda^n t)$ for $t\in\RR$. Then $\{A^n(t):t\ge0\}$ is the Poisson process of customers that arrive after time $0$.
Recall that $w^n(0)$ is the waiting time of the head-of-line customer at time $0$, implying that $-w^n(0)$ is the arrival time of that customer, with $w^n(0)=0$ if there is no queue at time $0$. Consequently, $\{A^n(t): t \in [-w^n(0), 0)\}$ is the arrival process over the time interval $(-w^n(0), 0]$ on the event $\{w^n(0) > 0\}$. Finally, let $S$ and $R$ be two independent unit-rate Poisson processes on $\RR_+$ that are independent of $A$.

Recall that the service time of each customer is decomposed into two phases. Let $Z^n_i(t)$, $i=1$, $2$, be the number of customers in phase-$i$ of their service at time $t$, and let $Z^n(t)=Z^n_1(t)+Z^n_2(t)$. Then, with $D^n(t)$ and $R^n(t)$ denoting, respectively, the number of departures due to service completions, and the number of abandonment from the queue over $[0, t)$ in system $n$, it holds that
\begin{equation}
    \label{EqASR}
D^n(t) = S \left(\int^t_0Z_2^n(s)ds \right) \qandq R^n(t) = R \left(\theta\int^t_0Q^n(s)ds \right), \quad t\ge 0,
\end{equation}
so that
\begin{equation}
  \label{Eq:s}
  X^n(t)=X^n(0)+A^n(t)-S\left(\int^t_0 Z^n_2(s)ds\right)-R\left(\theta\int^t_0 Q^n(s)ds\right), \quad t \ge 0.
\end{equation}
Further,
\begin{equation}
  \label{Eq:ssss}
  Q^n=\max\{X^n-n,0\} \qandq Z^n=\min\{X^n, n\}.
\end{equation}

To characterize $Z^n_2$, recall the random variables $\xi^n_i$, $i=1,3,\cdots, Z^n(0)$, defined in Section \ref{secInitialCond}, denoting the remaining phase-$1$ service time of the customers in service at time $0$, and let
\begin{equation}
\label{EqZn0}
    Z^n_0(t):=\sum^n_{i=1}1\{\xi^n_i> t\}, \quad t\ge0.
\end{equation}
Then $Z^n_0(t)$ denotes the number of customers who were in service at time $0$ and are still in their phase-$1$ service at time $t$. Recall that customers that enter service immediately upon arrival have only phase-$2$ service times (which are i.i.d.\ exponentially distributed with rate $1$). However, $Z^n_2(t)$ also includes all the customers in service at time $t$ that were delayed in queue and have finished the first phase of their service. Thus, to characterize $Z^n_2$, we must characterize $Z^n_1$. To this end, we introduce a piecewise constant process $U^n:=\{U^n(t):t\ge0\}$ defined as follows: For $j \ge 1$, let $s_j$ denote the $j$th departure epoch from service (so that $D^n(s_j) = D^n(s_j-)+1$). If $Q^n(s_j-) > 0$, then $U^n(s_j) = S_w(j)$, where $S_w(j)$ is the phase-$1$ service time of the customer that enters service at time $s_j$, and has the distribution in \eqref{Eqpw}. If $Q^n(s_j-) = 0$, then $U^n(s_j) = 0$. Hence, for $w^n(t)$ denoting be the waiting time of the head-of-line customer at time $t$, with $w^n(t):=0$ if there are no customers waiting in queue at time $t$, and for $p(x; w)$ in \eqref{Eqpw},
\begin{equation} \label{Un}
P(U^n(s_j)\le x|w^n(s_j-))= p(x;w^n(s_j-)), \qforq x \ge 0 \text{ and } j \ge 1.
\end{equation}
(Recall that $p(x,0) = 1$ for all $x\ge0$; see Lemma \ref{LemDecompose}.)
In between departures from service, $U^n$ is constant: $U^n(t) = U^n(s_j)$ for $t \in [s_j, s_{j+1})$ and $j \ge 1$. Now, if $s$ is a departure epoch from service and a queued customer enters service at this time $s$, then that newly served customer is still in phase-$1$ of service at time $t>s$ if and only if $U^n(s) > t-s$. Therefore,
\begin{equation}
  \label{Eq:ss}
  Z^n_1(t) = Z^n_0(t) + \int^t_01\{U^n(s)+s>t\}dD^n(s), \quad t\ge0.
\end{equation}

To characterize the process $w^n := \{w^n(t) : t \ge 0\}$, let $E^n_k$ be the arrival time of the $k$th customer to system $n$, i.e.,
\begin{equation*}
E^n_k := \inf\{t\ge -w^n(0) : A^n(t)=k\}.
\end{equation*}
Let $T^n_k$ denote the patience time of the $k$th arrival to system $n$, so that $\{T_k^n : k \ge A^n(-w^n(0))\}$ is a sequence of independent exponential random variables with mean $1/\theta$ for each $n \ge 1$.
Due the FCFS policy, the arrival time of any customer that is in queue at time $t$ is larger than $t-w^n(t)$, which is the arrival time of the head-of-line customer at time $t$. Hence, if the $k$th customer arrives during the time interval $[t-w^n(t), t]$, then that customer is still waiting in the queue at time $t$ if and only if $E^n_k+T^n_k>t$. Thus
\begin{equation}
  \label{Eq:sss}
  Q^n(t)=\int^t_{t-w^n(t)}1\{E^n_{A^n(s)}+T^n_{A^n(s)}> t\}dA^n(s),\quad t\ge0,
\end{equation}
We take the integral on the RHS of \eqref{Eq:sss} to be the Lesbegue-Stieltjes integral over the closed interval $[t-w^n(t), t]$, so that the customer in the head of the line at time $t$ and an arrival at time $t$, if $t$ is an arrival time, are both counted.

Finally, consider the filtration $\mathcal F^n=\{\mathcal F^n_t:t\ge0\}$, where
\begin{align}
\label{EqFiltration}
\mathcal F^n_0:=&\sigma\Big(A^n(s), T^n_k,\; Z^n(0),\; w^n(0),\; \xi^n_i: s\in[-w^n(0),0],\; k\le 0 \text{ and } 0\le i\le Z^n(0)\Big), \nonumber\\
    \mathcal F^n_t:=&\sigma\Big(\mathcal F^n_0,\;A^n(s),\;D^n(s),\; T^n_k,\; U^n(s),\; w^n(s): s\in[0,t],\text{ and } k\le A^n(s)\}\Big),\quad t>0.
\end{align}
Then
\begin{equation}
\label{EqU}
P(U^n(t)\le x|\mathcal F^n_{t-},\; D^n(t)>D^n(t-))=p(x;w^n(t-)), \qforallq x\ge0\qandq t\ge0.
\end{equation}
Note that the processes in \eqref{Eq:s}--\eqref{EqU} have sample paths in $D$, are adapted to $\mathcal F^n$, and characterize the dynamics of system $n$.

\subsection{A Martingale Representation} \label{secMartRep}

Consider the processes
\begin{equation} \label{EqMASR}
\begin{split}
M^n_A(t) & := A^n(t)-\lambda^n t, \qquad 
M^n_S(t) := D^n(t)-\int^{t}_0 Z_2^n(s)ds,  \\
M^n_R(t) & := R^n(t)-\theta\int^{t}_0 Q^n(s)ds ,\qquad t \ge 0.
\end{split}
\end{equation}

Integrating \eqref{Eq:ss},
\begin{align*}
  \int^t_0Z^n_1(s)ds =& \int^t_0Z^n_0(s)ds + \int^t_0\int^s_01\{U^n(u)+u>s\}dD^n(u)ds\nonumber\\
  =& \int^t_0Z^n_0(s)ds + \int^t_0\Big(\int^t_u1\{U^n(u)+u>s\}ds\Big)dD^n(u)\nonumber\\
  =&\int^t_0Z^n_0(s)ds + \int^t_0U^n(u)\wedge(t-u)dD^n(u),
\end{align*}
where the second equality follows from Fubini's theorem and for the last equality we used the fact that
\begin{equation*}
\int_a^b 1\{c > s\} ds = (b-a) \wedge (c - a) , \qforq a \le b\qandq a\le c.
\end{equation*}

Let
\begin{equation}
\label{EqPhi}
  \Phi(t,w):=E[S_w\wedge t]=\int^\infty_0P\Big( (S_w\wedge t)>s\Big)ds=\int^t_0P(S_w>s)ds=\int^t_0(1-p(s;w))ds,
\end{equation}
for $S_w$ in Lemma \ref{LemDecompose} and $p$ in \eqref{Eqpw}, and define
\begin{equation}
  \label{Eq:E1}
  \mathcal{E}^n_1(t):= \int^t_0U^n(u)\wedge(t-u)dD^n(u) -\int^t_0\Phi(w^n(u-),t-u)Z^n_2(u)du, \quad t\ge 0.
\end{equation}
Then
\begin{equation}
  \label{Eq:ssc}
  \int^t_0Z^n_1(s)ds= \int^t_0Z^n_0(s)ds+ \mathcal{E}^n_1(t)+\int^t_0\Phi(t-s,w^n(s-))Z^n_2(s)ds,\quad t\ge0,
\end{equation}

Plugging \eqref{Eq:ssc} in \eqref{Eq:s} and using the equality $Z^n=Z^n_1+Z^n_2$, give
\begin{align*}
  X^n(t) &= X^n(0)+\lambda^n t-\int^t_0Z^n(s)ds-\theta\gamma\int^t_0Q^n(s)ds-\int^t_0Q^n(s)\phi(t-s)ds\nonumber\\
& \quad +\int^t_0Z^n_0(s)ds+\mathcal{E}^n_1(t)+\mathcal{E}^n_2(t) +M^n_A(t)-M^n_S(t)-M^n_R(t), \quad t \ge 0,
\end{align*}
where
\begin{equation}
  \label{Eq:V}
  \mathcal{E}^n_2(t):=\int^t_0\Phi(t-s,w^n(s-))Z^n_2(s)ds+\int^t_0Q^n(s)\phi(t-s)ds-\theta(1-\gamma)\int^t_0Q^n(s)ds.
\end{equation}
Thus, recalling that $\wh X^n(t):=n^{-1/2}(X^n(t)-n)$,
\begin{align}
  \label{EqwhXn}
  \wh X^n(t) &= \wh X^n(0)-\beta^n t-\int^t_0\wh Z^n(s)ds-\theta\gamma\int^t_0\wh Q^n(s)ds-\int^t_0\wh Q^n(s)\phi(t-s)ds\nonumber\\
& \quad +\int^t_0\wh Z^n_0(s)ds+\wh{\mathcal{E}}^n_1(t)+\wh {\mathcal{E}}^n_2(t) +\wh M^n_A(t)-\wh M^n_S(t)-\wh M^n_R(t), \quad t \ge 0,
\end{align}
where, for $i=A$, $S$, and $R$,
\begin{align*}
    \wh Q^n(t):=n^{-1/2}Q^n(t), \quad \wh Z^n_0(t):= n^{-1/2}Z^n_0(t),\quad \wh Z^n(t):=n^{-1/2}(Z^n(t)-n), \\
    \wh{\mathcal{E}}^n_1(t):= n^{-1/2}\mathcal{E}^n_1(t), \quad \wh{\mathcal{E}}^n_2(t):= n^{-1/2}\mathcal{E}^n_2(t), \qandq \wh M^n_i(t):= n^{-1/2} M^n_i(t).
\end{align*}

\subsection{Proof of Theorem \ref{ThmFCLTG}}

In the proof of Theorem \ref{ThmFCLTG} we employ the following supporting lemma, whose proof appears in the appendix.

\begin{lemma}
    \label{Lemw}
    The following hold.
    \begin{itemize}
        \item [(i)] $\{\wh X^n : n\ge1\}$ and $\{\int^\eta_0\wh Z^n_2(s)ds : n\ge1\}$ are stochastically bounded in $D$.
        \item [(ii)] $(\wh M^n_A, \wh M^n_S, \wh M^n_R)\Ra(B_1, B_2, 0\eta)$ in $D^3$ as $n\tinf$, where $B_1$ and $B_2$ are two independent standard Brownian motions.
        \item[(iii)] $\{\wh w^n:n\ge1\}$ is stochastically bounded in $D$ and $\wh w^n-\wh Q^n\Ra 0\eta$ in $D$ as $n\tinf$.
        \item [(iv)] $\wh{\mathcal{E}}^n_1\Ra 0\eta$ in $D$ as $n\tinf$.
        \item [(v)] $\wh{\mathcal{E}}^n_2\Ra 0\eta$ in $D$ as $n\tinf$.
    \end{itemize}
\end{lemma}

{\em Proof of Theorem \ref{ThmFCLTG}.}
We first show that $\wh X^n$ is $C$-tight in $D$.
To this end, we consider the modulus of continuity, defined for $x \in D$ and $\tau, \delta > 0$ via
\begin{equation}
\label{EqMOC}
    v_\tau(x,\delta):=\sup\{|x(s)-x(t)|: 0\le s\le t\le \tau,\;\;t-s\le\delta\},
\end{equation}
and show that
\begin{equation}
\label{Eqosc}
\lim_{\delta\ra0}\limsup_{n\tinf} P(v_\tau(\wh X^n,\delta)\ge \varepsilon)=0, \qforallq \varepsilon>0\qandq \tau>0.
\end{equation}
so that Theorem 15.5 in \cite{billingsley2013convergence} and the assumed convergence of the sequence of initial conditions $\{\wh X^n(0) : n \ge 1\}$, imply the $C$-tightness of $\wh X^n$ in $D$.

Let
\begin{align*}
    &\wh \zeta^n_1(t):=-\beta^n t-\int^t_0\wh Z^n(s)ds-\theta\gamma\int^t_0\wh Q^n(s)ds-\int^t_0\wh Q^n(s)\phi(t-s)ds\qandq\nonumber\\
    &\wh \zeta^n_2(t):=\wh X^n(0)+\int^t_0\wh Z^n_0(s)ds+\wh{\mathcal{E}}^n_1(t)+\wh {\mathcal{E}}^n_2(t) +\wh M^n_A(t)-\wh M^n_S(t)-\wh M^n_R(t), \quad t \ge 0,
\end{align*}
and observe that $\wh X^n=\zeta^n_1+\zeta^n_2$.
It follows from Assertions (i) and (ii) of Lemma \ref{Lemphi} that, for $0 \le s \le t$,
\begin{equation*}
    0 \le \phi(s)-\phi(t)\le \sup_{u\in[s,t]}|\phi'(u)|(t-s)\le Ke^{-s}(t-s)\qandq 0\le \phi(t)\le K.
\end{equation*}
Therefore, for $0\le t_1\le t_2\le t$,
\begin{align*}
    &\Big|\int^{t_2}_0\wh Q^n(s)\phi(t_2-s)ds-\int^{t_1}_0\wh Q^n(s)\phi(t_1-s)ds\Big|\\
    & \le \|\wh Q^n\|_t\Big(\int^{t_1}_0\big|\phi(t_2-s)-\phi(t_1-s)\big|ds+\int^{t_2}_{t_1}\phi(s)ds\Big) \\
    & \le 2K(t_2-t_1)\|\wh Q^n\|_t,
\end{align*}
so that
\begin{equation*}
    |\wh\zeta^n_1(t_2)- \wh\zeta^n_1(t_1)|\le (t_2-t_1)\big(\beta^n+\|\wh Z^n\|_t+(\theta\gamma+2K)\|\wh Q^n\|_t\big).
\end{equation*}
Then for any $t>0$ and $\delta>0$,
\begin{equation*}
    v_t(\wh\zeta^n_1,\delta)\le \delta\big(\beta^n+\|\wh Z^n\|_t+(\theta\gamma+2K)\|\wh Q^n\|_t\big).
\end{equation*}
Because $\{\wt X^n\}$ is stochastically bounded in $D$ by Lemma \ref{Lemw}, $\{\wt Q^n\}=\{(\wt X^n)^+\}$ and $\{\wh Z^n\}=\{-(\wt X^n)^-\}$ are stochastically bounded in $D$. Together with \eqref{EqSquareroot}, we obtain

\begin{equation} \label{zeta1}
\lim_{\delta\ra0}\limsup_{n\tinf} P(v_t(\wh\zeta^n_1,\delta)\ge \varepsilon)=0 \qforallq \varepsilon>0 \qandq t>0.
\end{equation}

Next, it follows from Assertions (iii)--(v) of Lemma \ref{Lemw} that
\begin{equation*}
    \wh{\mathcal{E}}^n_1(t)+\wh {\mathcal{E}}^n_2(t) +\wh M^n_A(t)-\wh M^n_S(t)-\wh M^n_R(t)\Ra \sqrt{2}B \qinq D \qasq n\tinf.
\end{equation*}
Then $\Phi^n_0=X^n(0)+\int^\eta_0\wh Z^n_0(s)ds$ and the assumed convergence $\wh \Phi^n_0\Ra\Phi_0$ in $C$, gives that $\wh \zeta^n_2\Ra \Phi_0+\sqrt{2}B$ in $D$ as $n\tinf$.
As the limit $\Phi_0+\sqrt{2}B$ is continuous w.p.1, the weak convergence of $\wh\zeta^n_2$ implies that it is $C$-tight in $D$, and thus
\begin{equation} \label{zeta2}
\lim_{\delta\ra0}\limsup_{n\tinf} P(v_t(\wh\zeta^n_2,\delta)\ge \varepsilon)=0, \qforallq \varepsilon>0\qandq t>0.
\end{equation}
Then \eqref{zeta1} and \eqref{zeta2}, together with the fact that $\wh X^n = \wh \zeta^n_1 + \wh \zeta^n_2$, imply that \eqref{Eqosc} holds, so that $\wh X^n$ is $C$-tight in $D$.

By Prohorov's theorem (e.g., Theorem 5.1 in \cite{billingsley2013convergence}), any subsequence of $\{\wh X^n\}$ has a converging sub-subsequence in $D$ whose limit is in $C$ because we have shown that the sequence is $C$-tighet in $D$. Using the fact that $\wh\zeta^n_2\Ra\Phi_0+\sqrt{2}B$ and the identities$ (\wh Z^n, \wh Q^n)=(-(\wh X^n)^-, (\wh X^n)^+)$ gives that any limit of a converging sub-subsequence solves \eqref{EqY}, which, by virtue of Theorem \ref{ThmY}, has a unique strong solution. We conclude that the sequence $\{\wh X^n\}$ converges weakly to the solution $X$ to \eqref{EqY}, namely $\wh X^n \Ra X$ in $D$ as $n\tinf$.
\hfill$\square$

\section{Proof of Theorem \ref{ThmFCLTS}}
\label{SecStatConv}
Let
$$Z^n(\infty):=X^n(\infty)-Q^n(\infty) \qandq \wh Z^n(\infty):=n^{-1/2}(Z^n(\infty)-n).$$
In particular, $Z^n(\infty)$ and $\wh Z^n(\infty)$ have the stationary distribution of $Z^n$ and $\wh Z^n$, respectively.
The following lemma is employed in the proof of Theorem \ref{ThmFCLTS}; its proof appears in \S \ref{secProofTight}.
\begin{lemma} \label{lemTight} The following hold.
\begin{itemize}
    \item [(i)] If $\gamma\ge0$ and $\beta\in\RR$, then $\limsup\limits_{n\tinf}E[|\wh Z^n(\infty)|] < \infty$.
    \item [(ii)] If $\gamma > 0$ or $\beta >0$, then $\limsup\limits_{n\tinf}E[\wh Q^n(\infty)] < \infty$.
\end{itemize}
\end{lemma}

{\em Proof of Theorem \ref{ThmFCLTS}.}
In the proof of Lemma \ref{lemErgodic-Xn}, we show that $X^n$ is a regenerative process with finite cycle length, where each regeneration cycle starts when the system empties.
At the time when $X^n$ regenerates, the processes $Z^n_i$, $i=1,2$, also regenerate, and similar arguments to those in the proof of Lemma \ref{lemErgodic-Xn} imply that $Z^n_{i}$ is ergodic.

For $n \ge 1$, take $Z^n_1(\infty)$ and $Z^n_2(\infty)$ such that $(X^n(\infty), Z^n_1(\infty), Z^n_2(\infty))$ has the joint stationary distribution of $(X^n, Z^n_1, Z^n_2)$.
Let
$$ \wh Z^n_1(\infty):=n^{-1/2} Z^n_1(\infty) \qandq
\wh Z^n_2(\infty):=n^{-1/2}(Z^n_2(\infty)-n).$$
Notice that $\wh Z^n(\infty)\le0$ and $\wh Z^n_2(\infty)\le0$ w.p.1, and that
\begin{equation}
\label{StationaryEqs}
    E[\wh X^n(\infty)]= E[\wh Q^n(\infty) + \wh Z^n(\infty)]\qandq E[\wh Z^n_1(\infty)] = E[\wh Z^n(\infty) - \wh Z^n_2(\infty)].
\end{equation}

We consider system $n$ with $\wh X^n(0) = \wh X^n(\infty)$, so that $\wh X^n$ is a stationary process satisfying $\wh X^n(t) \deq \wh X^n(\infty)$ for all $t \ge 0$; in particular,
\begin{equation*}
    \wh Z^n_i(0)\deq\wh Z^n_i(\infty) \qforq i=1,2,\quad \wh Z^n_0(0)\deq \wh Z^n_0(\infty) \qandq \wh Q^n(0)\deq Q^n(\infty).
\end{equation*}
We divide the proof of the theorem to six steps---the first five establish assertion (i) and the last step proves assertion (ii).

{\em Step 1.} We first show that $\{\wh X^n(\infty)\}$ and $\{\wh Z^n_1(\infty)\}$ are tight in $\RR$. To this end, observe that, when $\gamma>0$ or $\beta>0$ as assumed here, Assertions (i) and (ii) of Lemma \ref{lemTight} and the first equality in \eqref{StationaryEqs} imply that $E[|\wh X^n(\infty)|]=O(1)$, so that $\{|\wh X^n(\infty)|\}$ is tight.
Next, because $E[Z^n_2(\infty)]$ is the rate at which customers depart from service in steady state, and is thus equal to rate at which customers enter service in steady state $\lambda^n-\theta E[Q^n(\infty)]$, it holds $\beta^n$ in \eqref{EqSquareroot}, that $E[\wh Z^n_2(\infty)]=-\beta^n-\theta E[\wh Q^n(\infty)]=O(1)$.
Therefore, the second equality in \eqref{StationaryEqs} and Lemma \ref{lemTight}(ii) gives $E[\wh Z^n_1(\infty)]=O(1)$ and, since $Z^n_1(\infty)$ is nonnegative, $\{\wh Z^n_1(\infty): n\ge1\}$ is tight in $\RR$.

{\em Step 2.} We next show that
\begin{equation}
    \label{EqPhiTail}
    \limsup_{t\tinf}\limsup_{n\tinf}P(\wh Z^n_0(t)> \varepsilon)=0 \quad \text{for any } \varepsilon > 0.
\end{equation}
To this end, let $Z^n_{1,t}(\infty)$ denote the steady-state number of customers in system $n$ that are in phase-$1$ of their service and have been in phase-$1$ service for at least $t$ time units. For any $t\ge0$,  $Z^n_0(t)$ is the number of customers at time $t$ whose phase-$1$ service began prior to time $0$ and did not terminate by time $t$. Since the system is stationary, $Z^n_0(t) \deq Z^n_{1,t}(\infty)$. This, together with Markov's inequality, implies that
\begin{equation} \label{eqZ01}
    P(\wh Z^n_0(t)>\varepsilon)\le \varepsilon^{-1}n^{-1/2}E[Z^n_{1,t}(\infty)].
\end{equation}

To compute $E[Z^n_{1,t}(\infty)]$, consider a generic customer arriving to system $n$ in steady state. Denote by $v^n$ the offered waiting time of that customer, namely, the time that this customer needs to wait in order to enter service.
Denote by $T$ the patience time, which is independent of $v^n$, and by $U^n_A$ the phase-$1$ service time of this customer, and note that he will enter service only if $T>v^n$.
Exploiting the system's ergodicity, so that long-run averages are equal to the corresponding steady-state means, we apply Little's law to obtain that
\begin{equation} \label{eqZ02}
    E[Z^n_{1,t}(\infty)]=\lambda^nE[1\{T>v^n, U^n_A>t\}(U^n_A-t)],
\end{equation}
where $(U^n_A-t)$ is the stationary excess life of the phase-$1$ service for customers in $Z^n_{1,t}$.
To evaluate the RHS of the latter equality, we condition on $v^n$ and $T$, and use the fact that
\begin{equation*}
P(U^n_A\le s|v^n, T>v^n)= p(s;v^n), \qforallq s\ge0,
\end{equation*}
so that
\begin{align*}
    E[1\{T>v^n, U^n_A>t\}(U^n_A-t)|v^n, T]=1\{T>v^n\}\int^\infty_{t}(1-p(s;v^n))ds,
\end{align*}
It follows from \eqref{Eqpw} and \eqref{EqExpTail2} that
\begin{equation}
\label{EqSwTail}
    \int^\infty_t(1-p(s;w))ds\le \int^\infty_te^{\theta w-s}P(T\le w|S=s)ds\le \frac{e^{\theta w}-1}{1-e^{-t}}\int^\infty_te^{-s}ds=\frac{e^{\theta w}-1}{e^t-1}.
\end{equation}
Together with the fact that $E[1\{T>v^n\}|v^n]=e^{-\theta v^n}$, we have that
\begin{equation} \label{eqZ03}
    E[1\{T>v^n, U^n_A>t\}(U^n_A-t)]\le E\Big[1\{T>v^n\}\frac{e^{\theta v^n}-1}{e^t-1}\Big]= E\Big[\frac{1-e^{-\theta v^n}}{e^t-1}\Big].
\end{equation}
To estimate $E[1-e^{-\theta v^n}]$, notice that
\begin{equation} \label{eqZ04}
    E[v^n\wedge T]=E[T-(T-v^n)^+]=\theta^{-1}-P(T>v^n)E[T-v^n|T>v^n]=\theta^{-1}E[1-e^{-\theta v^n}],
\end{equation}
where the last equality utilizes the memoryless property of $T$ and the independence of $T$ and $v^n$.
It then follows from Equations \eqref{eqZ01}--\eqref{eqZ04} together with the equality $E[Q^n(\infty)]=\lambda^n E[v^n\wedge T]$, which holds by virtue of Little's law, that
\begin{equation*}
    P(\wh Z^n_0(t)\ge \varepsilon)\le  \varepsilon^{-1}n^{-1/2}\lambda^nE[1\{T>v^n, U^n_A>t\}(U^n_A-t)]\le \frac{\theta}{\varepsilon\sqrt{n}(e^t-1)}E[ Q^n(\infty)].
\end{equation*}
It then follows from Lemma \ref{lemTight} and the inequality $E[Q^n(\infty)]\le \sqrt{n} E[|\wh X^n(\infty)|]$, that $E[Q^n(\infty)]=O(\sqrt{n})$ whenever $\beta>0$ or $\gamma>0$.
Taking $n\tinf$ first and then $t\tinf$ gives \eqref{EqPhiTail}.

{\em Step 3.} We next show that $\{\wh\Phi^n_0\}$ is tight in $C$.
To this end, consider the modulus of continuity in \eqref{EqMOC}. As $\wh Z^n_0$ has sample paths that are nonincreasing w.p.1 for each $n$, it holds that
\begin{equation*}
|\wh\Phi^n_0(t)-\wh \Phi^n_0(s)|\le (t-s)\wh Z^n_0(0), \qforq s,t\ge0,
\end{equation*}
which further implies that
\begin{equation*}
    v_\tau(\wh\Phi^n_0, \delta)\le \delta \wh Z^n_0(0), \qforallq \delta>0\qandq \tau>0.
\end{equation*}
Because $\wh Z^n_0(0)\deq \wh Z^n_1(\infty)$ for all $n$, the tightness of $\{\wh Z^n_1(\infty)\}$ in $\RR$ implies that of $\{\wh Z^n_0(0)\}$.
Therefore,
\begin{equation*}
    \lim_{\delta\ra0} \limsup_{n\tinf} P(v_\tau(\wh\Phi^n_0, \delta)\ge\varepsilon)=0, \qforallq \varepsilon>0 \qandq \tau>0.
\end{equation*}
Since $\wh\Phi^n(0)\deq \wh X^n(\infty)$, and $\{\wh X^n(\infty)\}$ is tight in $\RR$, Theorem 15.5 in \cite{billingsley2013convergence} implies that $\{\wh\Phi^n_0\}$ is $C$-tight, so that
any subsequence of $\{\wh \Phi^n_0\}$ has a weakly converging sub-subsequence with a continuous limit.

{\em Step 4}. Let $\Phi_0$ denote a sub-sequential limit of $\{\wh \Phi^n_0\}$.
We now show that
\begin{equation}
\label{EqPhi0t}
    \Phi_0(t+1)-\Phi_0(t)\ra 0 ~~w.p.1 \qasq t\tinf.
\end{equation}

Fix $\varepsilon>0$. It follows from \eqref{EqPhiTail} that there exists $t_\varepsilon > 0$ such that
\begin{equation}
    \label{EqPhiTail2}
    \limsup_{n\tinf}P(\wh Z^n_0(t_\varepsilon)> \varepsilon)\le \varepsilon.
\end{equation}
Since
\begin{equation*}
    \wh\Phi^n_0(t+1)-\wh\Phi^n_0(t)=\int^{t+1}_t \wh Z^n_0(s)ds,
\end{equation*}
and $\wh Z^n_0$ is nonincreasing w.p.1,
\begin{equation*}
    \limsup_{n\tinf}P(\Phi^n_0(t_\varepsilon+1)-\Phi^n_0(t_\varepsilon)>\varepsilon)\le\varepsilon,
\end{equation*}
and thus
\begin{equation*}
    P(\Phi_0(t_\varepsilon+1)-\Phi_0(t_\varepsilon)>\varepsilon)\le \varepsilon.
\end{equation*}
Now $\wh\Phi^n_0(t)=\int^t_0 \wh Z^n_0(s)ds$ is concave w.p.1, because $\wh Z^n_0$ is nonicreasing, and therefore $\Phi_0$ is concave w.p.1 as well, implying that
\begin{equation*}
    P\big(\limsup_{t\tinf}(\Phi_0(t+1)-\Phi_0(t))>\varepsilon\big)\le \varepsilon,
\end{equation*}
and \eqref{EqPhi0t} follows because the choice of $\varepsilon$ is arbitrary.

{\em Step 5.}  Let $\{\wh \Phi^{n_k}_0\}$ be a converging subsequence of $\{\Phi^n_0\}$ with limit $\Phi_0$. By Theorem \ref{ThmFCLTG}, $\wh X^{n_k}\Ra X$ in $D$ as $k\tinf$, where $X$ is the unique strong solution to \eqref{EqY}; in particular, $\wh X^{n_k}(0)\Ra X(0)$ in $\RR$.
It follows from \eqref{EqPhi0t} and Theorem \ref{ThmRErgo} that $X(t)\Ra X(\infty)$ as $t\tinf$, where $X(\infty)$ is the unique stationary distribution of the autonomous SFDE \eqref{EqSFDEH}. In particular, $X(\infty)$ does not depend on the law of $\Phi_0$. On the other hand, $\{\wh X^{n}\}$ being a stationary process for each $n$ implies that the weak limit $X$ is also a stationary process.
Therefore, $\wh X^{n_k}(\infty)\deq \wh X^{n_k}(0)$ for each $k$ and $X(\infty)\deq X(0)$, implying that
$\wh X^{n_k}(\infty)\Ra X(\infty)$ in $\RR$ as $k\tinf$.
Since the converging subsequence is arbitrary, and since $\{\wh X^n(\infty)\}$ is tight in $\RR$ by Step 1 of the proof, we conclude that $\wh X^n(\infty)\Ra X(\infty)$ as $n\tinf$, proving Assertion (i) of the statement.

{\em Step 6.} We now complete the proof of the theorem by proving Assertion (ii).
Using Lemma \ref{lemTight}(i) and the first equality in \eqref{StationaryEqs}, it is sufficient to show that $E[\wh Q^n(\infty)]\ra \infty$ as $n\tinf$ when $\gamma=0$ and $\beta\le0$, which we prove by contradiction; in particular, we take the assumption that $E[\wh Q^n(\infty)]=O(1)$ and arrive at a contradiction.

Observe that under this contradictory assumption, the conclusion of Lemma \ref{lemTight}(ii) extends to all $\gamma\ge0$ and $\beta\in\RR$. We can then repeat Steps 1--5 of the proof (now with the extended form of Lemma \ref{lemTight}(ii)) to conclude that, if each system along the sequence is initialized according to its stationary distribution, then any subsequence of $\{\wh X^n\}$ has a weakly converging sub-subsequence in $D$, with its limit being a stationary process. However, it follows from Corollary \ref{CorHW} that the autonomous SDE in \eqref{EqSFDEH} reduces to the Halfin-Whitt SDE when $\gamma = 0$,
which is well-known to be transient when $\beta<0$ and null-recurrent when $\beta=0$.
As a result, there exists no strong solution to \eqref{EqSFDEH} that is a stationary process, giving us the desired contradiction.
\hfill$\square$

\section{Summary}\label{secConclusion}

We established many-server heavy-traffic limits for queueing systems staffed according to the square-root rule, under positive dependence between customer service and patience times. In particular, we proved an FCLT for the number-in-system process and characterized the limit process $X$ as the unique strong solution to a stochastic integral equation. To study the ergodicity properties of the limit, we extended $X$ to a process $\mathcal X$ on $\RR$, which is the unique strong solution to a nonautonomous infinite-delay SFDE. We then proved a comparison principle for such infinite-delay equations and, together with a coupling argument, established ergodicity criteria for $\mathcal X$ by exploiting the Markov property of its segment process. Finally, combining the FCLT with these ergodicity results, we derived heavy-traffic limits for the sequence of stationary distributions, showing that they converge weakly to the stationary distribution of $X$ when the limit is ergodic. In the case where $X$ is null recurrent or transient, we showed that the sequence of expected values of the stationary distributions diverges.


\vspace{0.5cm}
\noindent{\Large\bf Appendix}

\appendix
\section{Remaining Proofs and Supporting Lemmas}
In the appendix we provide the remaining proofs from the main paper of Lemmas \ref{Lemw} and \ref{lemTight} in \S\S \ref{secProofLemw} and \ref{secProofTight} respectively. However, we first state and prove three supporting results in \S \ref{secSupport}.

\subsection{Supporting Lemmas} \label{secSupport}
\begin{lemma}
    \label{Lemxabc}
    For $x\ge0$, $c\ge0$ and $0\le a\le b$, it holds that
    \begin{equation}
    \label{Eqxabc}
     (x\wedge b)-(x\wedge a)\le (x\wedge c)1\{c\ge a\}+(b-a)1\{x\ge c\}.
    \end{equation}
\end{lemma}

{\em Proof.}
Notice that, for $x \ge 0$ and $a \le b$,
\begin{equation*}
    (x\wedge b)-(x\wedge a)\le (b-a)1\{x\ge a\}.
\end{equation*}
It follows that, for $c\le a$,
\begin{equation*}
    (x\wedge b)-(x\wedge a)\le (b-a)1\{x\ge a\}\le (b-a)1\{x\ge c\},
\end{equation*}
so that \eqref{Eqxabc} holds for $c \le a$.
Next, for $c> a$,
\begin{equation*}
    (x\wedge b)-(x\wedge c)\le (b-c)1\{x\ge c\}\le (b-a)1\{x\ge c\} \le (b-a)1\{x\ge c\}+(x\wedge a),
\end{equation*}
from which \eqref{Eqxabc} follows. \hfill$\square$

We next prove a coupling result between the system under consideration (for a fixed $n \ge 1$), which we denote by $\mathcal{P}^n$, and a queueing system $\mathcal{U}^n$. The two systems are initialized as follows.
Each customer in service at time $0$ has the same service time in both systems;
each customer in queue at time $0$ also has the same service time in both systems.
Customers that are initially waiting in system $\mathcal U^n$ have infinite patience time, while those waiting in system $\mathcal P^n$ have finite patience times that dependend on their service times.
System $\mathcal U^n$ has the same arrival process as system $\mathcal P^n$, and each arrival has the same service time in the two systems.
Note that System $\mathcal U^n$ is ``almost'' an $M/M/n$ system, except that customers that are initially in service and those that are initially waiting in queue, do not necessarily have exponentially distributed service times.
Denote by $X^n_U(t)$ the number of customers at time $t$ in system $\mathcal{U}^n$.
\begin{lemma}
    \label{LemCoupling}
    $X^n \le_{st.} X^n_U$.
\end{lemma}
{\em Proof.}
We consider a sample path of $\mathcal P^n$ and demonstrate that we can construct a sample path of $\mathcal U^n$ in such a way that the above order between the two sample paths is maintained throughout. We first show via induction that the sojourn time of each arrival to system $\mathcal U^n$ is at least as long as that in $\mathcal{P}^n$.

Take the induction hypothesis that the first $j$ customers have equal or shorter sojourn times in $\mathcal{P}^n$ than in $\mathcal U^n$.
For $k \ge 1$, let $s(k)$ denote the service time of customer $k$ (to both systems), and let $d(k)$ and $d_U(k)$ denote, respectively, the time when the $k$th customer leaves system $\mathcal P^n$ and the time at which he leaves system $\mathcal{U}^n$. 
By the induction hypothesis, we have $d(k) \le d_U(k)$ for $k \le j$.

Let $e_{U}(j+1)$ be the time at which customer $j+1$ enters service in system $\mathcal{U}^n$. Due to the FCFS policy, the first $j$ customers are not in queue at this time, i.e., each one of those $j$ customers is either in service or has departed system $\mathcal{U}^n$.
In particular, if customer $k \le j$ is still in $\mathcal{U}^n$, this customer must be in service. Since both systems have $n$ agents, it holds that
\begin{equation*}
  \sum^{j+1}_{i=1}1\{d_U(i) > e_{U}(j+1)\} \le n \qandq d_{U}(j+1) = e_{U}(j+1)+s(j+1)> e_{U}(j+1)
\end{equation*}
so that
\begin{equation*}
  \sum^{j}_{i=1}1\{d_{U}(i)> e_{U}(j+1)\}\le n-1.
\end{equation*}
Using the inequality $d(k) \le d_U(k)$ for $k=1,2,\cdots,j$, we have
\begin{equation*}
  \sum^{j}_{i=1}1\{d(i)> e_{U}(j+1)\} \le \sum^{j}_{i=1}1\{d_{U}(i)> e_{U}(j+1)\} \le n-1,
\end{equation*}
so that there are no more than $n-1$ of the first $j$ customers in system $\mathcal P^n$ at time $e_{U}(j+1)$.
Because system $\mathcal P^n$ has $n$ servers and operates under FCFS, the system has capacity for customer $j+1$ at time $e_{U}(j+1)$.
Therefore, customer $j+1$ either has abandoned system $\mathcal P^n$ or has entered service by time $e_{U}(j+1)$, and thus has equal or shorter sojourn time in system $\mathcal P^n$ than in system $\mathcal{U}^n$.
It follows that $X^n_U(t) \ge X^n(t)$ w.p.1.\ under the coupling, from which the statement of the lemma follows.
\hfill$\square$

\begin{lemma}
  \label{LemPhi}
  The function $\Phi(t,w)$ in \eqref{EqPhi} is nondecreasing in $t$. In addition,

  (i) for all $w\ge0$, $c\ge0$, and $0\le s\le t$,
  \begin{align*}
    \Phi(t,w)\le \theta w\qandq\Phi(t,w)-\Phi(s,w)&\le \theta w\Big(\frac{t-s}{c}+1\{s\le c\}\Big);
  \end{align*}

  (ii) for all $\varepsilon>0$, there exists $w_0>0$ such that
  \begin{equation}
  \label{EqPhigamma}
      \sup_{t\in[\varepsilon,\infty)}|\Phi(t, w)+w\phi(t)-\theta w(1-\gamma)|\le \varepsilon w, \qforallq w\in[0, w_0].
  \end{equation}
\end{lemma}

{\em Proof.}
That $\Phi(t, w)$ in \eqref{EqPhi} is nondecreasing in $t$ is immediate.
To prove the inequalities in Assertion (i) of the statement, note that, by Lemma \ref{LemDecompose},
\begin{equation} \label{PhiIneq}
    \Phi(t, w)\le E[S|T>w]-1 \qforallq t,w \ge 0.
\end{equation}
Since $P(S>\theta w)=e^{-\theta w}=P(T>w)$ for all $w\ge0$,
\begin{equation*}
    P(S\le \theta w, T>w)=e^{-\theta w}-P(S>\theta w, T>w)=P(S>\theta w, T\le w).
\end{equation*}
As a result,
\begin{align*}
  E[1\{T>w, S\le \theta w\}S]&\le \theta w P(T>w, S\le \theta w)
  =\theta w P(T\le w, S> \theta w)\\
  &\le E[1\{T\le w, S>\theta w\}S],
\end{align*}
and thus,
\begin{equation} \label{E[S|T]}
\begin{split}
E[S|T>w]-1 &= e^{\theta w}E[S1\{T>w\}]-1\\
  & = e^{\theta w}(E[1\{T> w, S> \theta w\}S]+E[1\{T> w, S\le \theta w\}S])-1\\
  & \le e^{\theta w}(E[1\{T> w, S> \theta w\}S]+ E[1\{T\le w, S> \theta w\}S])-1\\
  & = e^{\theta w}E[1\{S> \theta w\}S]-1 \\
  & = \theta w.
\end{split}
\end{equation}
It follows from \eqref{PhiIneq} and \eqref{E[S|T]} that $\phi(\cdot, w) \le \theta w$, as stated.

Next, recalling that $\Phi(t,w)=E[S_w\wedge t]$ and taking $a=s$, $b=t$ and $x=S_w$ in Lemma \ref{Lemxabc}, gives
\begin{align*}
    \Phi(t, w)-\Phi(s,w) & = E[(S_w\wedge t)-(S_w\wedge s)]\\
    & \le E[(t-s)1\{S_w>c\}+(S_w\wedge c)1\{s\le c\}]\\
    & \le (t-s)E[S_w]/c+1\{s\le c\}E[S_w] \\
    & \le \theta w( (t-s)/c+1\{s\le c\}), \qforallq t \ge s \ge 0 \qandq c \ge 0,
\end{align*}
where the first inequality utilizes Lemma \ref{Lemxabc}, the second inequality utilizes Markov's inequality, and the last inequality follows from \eqref{E[S|T]} because $E[S_w]=E[S|T>w]-1$. This proves the second inequality in Assertion (i).

To prove Assertion (ii) in the statement, we first compute that
\begin{align*}
    \Phi(t,w)&=E[S_w]-E[(S_w-t)^+] \\
    &=E[S|T>w]-1-\int^\infty_tP(S_w>s)ds\\
    &=E[S|T>w]-1-\int^\infty_t(1-p(s;w))ds.
\end{align*}
Using \eqref{gamma} with $\mu=1$,
\begin{align*}
E[S|T> w]-1 & = e^{\theta w}E[S1\{T>w\}]-1 \\
& = e^{\theta w}(1-E[S1\{T\le w\}])-1\\
& = e^{\theta w}(1-\theta\gamma w+o(w))-1 \\
& = \theta(1-\gamma)w+o(w).
\end{align*}
Rearranging terms in the left-hand side of \eqref{EqPhigamma}, it is sufficient to prove that, for all $\varepsilon>0$,
\begin{equation}
  \label{EqPhiwt2}
  \sup_{t\in[\varepsilon, \infty)}\Big|\int^\infty_t(1-p(s;w))ds-w\phi(t)\Big|=o(w).
\end{equation}
To prove \eqref{EqPhiwt2}, we fix an arbitrary $\delta\in(0,1)$ and consider
\begin{equation*}
    \phi_\delta(t):=\int^{\delta^{-1}}_tf(s,0)-\int^{\delta^{-1}}_t\int^{\delta^{-1}}_sf(u,0)duds.
\end{equation*}
By Lemma \ref{Lemphi}, $\phi$ is nonnegative and nonincreasing, and therefore
\begin{align}
\label{EqPwsphi0}
    & \sup_{t\in[\varepsilon, \infty)}\Big|\int^\infty_t (1-p(s;w))ds-w\phi(t)\Big|\nonumber\\
    & \le \sup_{t\in[\varepsilon, \delta^{-1}]}\Big|\int^{\delta^{-1}}_t(1-p(s;w))ds-w\phi(t)\Big|+\sup_{t\ge \delta^{-1}}\Big|\int^\infty_{t}(1-p(s;w))ds+w\phi(t)\Big|\nonumber\\
    & \le \sup_{t\in[\varepsilon, \delta^{-1}]}\Big|\int^{\delta^{-1}}_t(1-p(s;w))ds-w\phi_\delta(t)\Big|+ w\sup_{t\in[\varepsilon, \delta^{-1}]}|\phi(t)-\phi_\delta(t)|\nonumber\\
    & \quad +\int^\infty_{\delta^{-1}}(1-p(s;w))ds+w\phi(\delta^{-1}).
\end{align}
To estimate the first term in the RHS of \eqref{EqPwsphi0}, we consider the function $f$ in Assumption \ref{assDensity}. Since $f$ is continuous on $\Gamma$, there exists $w_0>0$, such that
\begin{equation}
\label{Eqdelta3}
    |f(s,w)-f(s,0)|\le \delta^3, \qforallq (s,w)\in[\varepsilon, \delta^{-1}]\times [0, w_0].
\end{equation}
It then follows from \eqref{Eqpw} that, for $w\le w_0$ and $s\in[\varepsilon, \delta^{-1}]$,
\begin{align*}
    1-p(s;w) & = e^{\theta w-s}P(T<w|S=s)-e^{\theta w}P(T<w|S>s)\\
    & = e^{\theta w}\Big(\int^w_0f(s, t)dt-P(T<w, S\in[s,\delta^{-1}])-P(T<w, S>\delta^{-1})\Big)\\
    & = e^{\theta w}\int^w_0f(s, t)dt-e^{\theta w}\int^w_0\int^{\delta^{-1}}_sf(s_1, t)ds_1dt-e^{\theta w}P(T\le w, S>\delta^{-1})\\
    & = we^{\theta w}\Big(f(s,0)-\int^{\delta^{-1}}_sf(u,0)du\Big)+e^{\theta w}\int^w_0\Big(f(s, t)-f(s,0)\Big)dt\\
    & \quad - e^{\theta w}\int^w_0\int^{\delta^{-1}}_s\Big(f(u, t)-f(u,0)du\Big)dt-e^{\theta w}P(T\le w, S>\delta^{-1}),
\end{align*}
Employing \eqref{EqExpTail} and \eqref{EqExpTail2},
\begin{align*}
    e^{\theta w}P(T\le w, S>\delta^{-1}) & \le e^{\theta w}E[S1\{T\le w, S>\delta^{-1}\}] \\
    & \le \frac{(1-\delta)e^{\theta w-\delta^{-1}}P(T\le w)}{1-e^{-\delta^{-1}}} \\
    & = \frac{(1-\delta)(e^{\theta w}-1)}{e^{\delta^{-1}}-1} \\
    & \le 2\delta^2\theta w e^{\theta w}, \qforallq \delta \in (0,1) \qandq w \ge 0,
\end{align*}
where the last inequality follows utilizes the fact that $x^2/2 \le e^x-1\le xe^x$ for $x\ge0$.

Together with \eqref{Eqdelta3},
\begin{equation*}
    \Big|1-p(s;w)-we^{\theta w}f(s,0)-we^{\theta w}\int^{\delta^{-1}}_sf(u,0)du\Big|\le we^{\theta w}(\delta^3+\delta^2+2\theta \delta^2),
\end{equation*}
for $(s,w)\in [\varepsilon, \delta^{-1}]\times [0, w_0]$, and since $\delta<1$,
\begin{equation*}
    \Big|\int^{\delta^{-1}}_t(1-p(s;w))ds-we^{\theta w}\phi_\delta(t)\Big|\le 2(1+\theta)\delta we^{\theta w}, \qforq (t,w)\in[\varepsilon, \delta^{-1}]\times[0, w_0].
\end{equation*}
As a result, for all $w\in[0, w_0]$,
\begin{equation}
\label{EqPSw1}
    \sup_{t\in[\varepsilon, \delta^{-1}]}\Big|\int^{\delta^{-1}}_t(1-p(s;w))ds-we^{\theta w}\phi_\delta(t)\Big|\le 2(1+\theta)\delta we^{\theta w}.
\end{equation}

For the second term on the RHS of \eqref{EqPwsphi0}, we utilize the bound $f(s,0)\le Ke^{-s}$ established in Lemma \ref{LemMonotonef} to compute
\begin{align}
\label{Eqphidelta}
    w|\phi_\delta(t)-\phi(t)| & =  w\int^\infty_{\delta^{-1}}f(s,0)ds+w\int^\infty_{\delta^{-1}}\int^\infty_sf(u,0)duds+w\int^{\delta^{-1}}_t\int^\infty_{\delta^{-1}}f(u,0)duds\nonumber\\
    & \le w\int^\infty_{\delta^{-1}}Ke^{-s}ds+w\int^\infty_{\delta^{-1}}\int^\infty_sKe^{-u}duds+w\int^{\delta^{-1}}_t\int^\infty_{\delta^{-1}}Ke^{-u}duds\nonumber\\
    & = Kw(\delta^{-1}+2)e^{-\delta^{-1}} \nonumber \\
    & \le 6K\delta w e^{\theta w},
\end{align}
with the last inequality holding because $e^x\ge x^2$ for $x\ge0$ and $\delta\in(0,1)$.

To bound the third and fourth term on the RHS of \eqref{EqPwsphi0}, we observe that, by \eqref{EqSwTail} and Lemma \ref{Lemphi}(i),
\begin{equation*}
    \int^\infty_{\delta^{-1}}(1-p(s;w))ds+w\phi(\delta^{-1})\le \frac{e^{\theta w}-1}{e^{\delta^{-1}}-1}+Ke^{-\delta^{-1}}w\le (\theta+K)\delta we^{\theta w}.
\end{equation*}
To summarize, we have shown that, for $w_0 >0$, $\varepsilon >0$ and $\delta \in (0,1)$,
\begin{align*}
    \sup_{t\in[\varepsilon, \infty)}\Big|\int^\infty_t(1-p(s;w))ds-w\phi(t)\Big|\le (2+3\theta +7K)\delta w e^{\theta w} \qforq w\in[0,w_0],
\end{align*}
from which \eqref{EqPhiwt2}, and in turn \eqref{EqPhigamma}, both follow.
\hfill$\square$

\subsection{Proof of Lemma \ref{Lemw}} \label{secProofLemw}
The proof of Lemma \ref{Lemw} utilizes the sequence of Systems $\{\mathcal U^n : n \ge 1\}$, which was employed in Lemma \ref{LemCoupling}, and the corresponding sequence of number-in-system processes $\{X^n_U : n \ge 1\}$. Let
\begin{equation*}
    \wh X^n_U(t) := n^{-1/2}(X^n_U(t)-n), \quad t \ge 0.
\end{equation*}

{\em Proof of Lemma \ref{Lemw}.}

{\bf Proof of Assertion (i) and (ii)}.
We split the proof to several steps.

{\em Step 1}. We first show that $\{\wh Q^n: n\ge1\}$ is stochastically bounded in $D$.
Because
$$0\le Q^n=(X^n-n)^+\le_{st} (X^n_U-n)^+,$$
with the latter sample-path stochastic order holding by virtue of Lemma \ref{LemCoupling}, it is sufficient to prove that $\{\wh X^n_U: n\ge1\}$ is stochastically bounded in $D$.

For $t \ge 0$, let $Z^n_{U0}(t)$ denote the number of customers in system $\mathcal U^n$ that were in service at time $0$ and are at their phase-$1$ service at time $t$.
Let $Z^n_{U1}(t)$, $i=1,2$, denote the number of customers in system $\mathcal U^n$ who were waiting in queue at time $0$ and are at their phase-$1$ service at time $t$. Finally, let $Z^n_{U2}(t)$ be the number of customers in system $\mathcal U^n$ that are in their phase-$2$ at time $t$.
Then for all $t \ge 0$,
\begin{align}
\label{EqU01}
    0\le \int^t_0Z^n_{U0}(s)ds &= \Phi^n_0(t)-\Phi^n_0(0)\qandq 0\le Z^n_{U1}(t)\le Q^n(0),\\
\label{EqU012}
    X^n_U(t) \wedge n &= Z^n_{U0}(t)+Z^n_{U1}(t)+Z^n_{U2}(t), \\
\label{EqXU}
    X^n_U(t) &= X^n(0)+A^n(t)-S_U\Big(\int^t_0 Z^n_{U2}(s)ds\Big),
\end{align}
where $A^n$ is the arrival process and $S_U$ is a unit rate Poisson process that is independent of everything else.

Recall that $\lambda^n=n-n^{1/2}\beta^n$, $n\ge1$, for $\beta^n$ in \eqref{EqSquareroot}.
Since $Z^n_{U2}\le n$, it follows from \eqref{EqXU} that for $t \ge 0$,
\begin{equation*}
    \wh X^n_U(t)\ge \wh X^n(0)-\beta^n t+ n^{-1/2}(A^n(t)-\lambda^n t)-n^{-1/2}(S_U(nt)-nt),
\end{equation*}
and therefore
\begin{equation*}
    (\wh X^n_U(t))^-\le |\wh X^n(0)|+|\beta^n|t+n^{-1/2}|A^n(t)-\lambda^n t|+n^{-1/2}|S_U(nt)-nt|.
\end{equation*}
Since $A^n$ and $S_U$ are Poisson processes with rate $\lambda^n$ and $1$, respectively, it follows from Poisson functional central limit theorem, e.g., \cite[Theorem 4.2]{pang2007martingale}, that as $n \tinf$,
\begin{equation*}
    n^{-1/2}(A^n - \lambda^n\eta)\Ra B_1 \qandq n^{-1/2}(S_U(n \eta) - n\eta) \Ra B_2 \qinq D
\end{equation*}
with $B_1$ and $B_2$ denoting two standard Brownian motions, so that the two sequences of diffusion-scaled Poisson processes are stochastically bounded in $D$.
It follows from $\wh X^n(0)=\wh\Phi^n_0(0)$ and the assumed convergence in $D$ of $\{\wh\Phi^n_0\}$ that $\wh X^n(0)=O_P(1)$, and since $\beta^n=O(1)$, $\{(\wh X^n_U)^-\}$ is stochastically bounded in $D$.

To show that $\{(\wh X^n_U)^+\}$ is stochastically bounded in $D$, we again employ \eqref{EqXU}, from which it follows that, for $t\ge0$,
\begin{align*}
    \wh X^n_U(t)\le&\; \wh X^n(0)+n^{-1/2}\Big(\lambda^nt-\int^t_0 Z^n_{U2}(s)ds\Big)+ n^{-1/2}(A^n(t)-\lambda^n t)\\
    &\;+n^{-1/2}\sup_{s\in[0,t]}|S_U(ns)-ns|
\end{align*}
 By the FCLT for the Poisson process, the last two terms on the RHS have weak limits in $D$ as $n\tinf$, implying that the corresponding sequences are stochastically bounded in $D$. 
It follows from \eqref{EqSquareroot} and \eqref{EqU012} that
\begin{align*}
    n^{-1/2}\Big(\lambda^nt-\int^t_0 Z^n_{U2}(s)ds\Big) &\le |\beta^n| t-n^{-1/2}\int^t_0 (X^n_U(s) \wedge n-n) ds\\
    & \quad +n^{-1/2}\int^t_0\Big(Z^n_{U1}(s)+Z^n_{U2}(s)\Big)ds\\
    & \le |\beta^n| t+\int^t_0 (\wh X^n_U(s))^-ds+ t|\wh Q^n(0)|+\wh\Phi^n_0(t)-\wh\Phi^n_0(0),
\end{align*}
where the second inequality uses \eqref{EqU01}.
We have shown that the three sequences $\{(\wh X^n_U)^-\}$, $i = A,S,R$, are each stochastically bounded in $D$. It is assumed that $\{\wh\Phi^n_0\}$ converges weakly in $D$, and is therefore stochastically bounded in $D$. We also have $\beta^n=O(1)$ and $\wh Q^n(0)=O_P(1)$, implying that the left-hand side of the last inequality is stochastically bounded in $D$, which further implies that $\{(\wh X^n_U)^+\}$ is stochastically bounded in $D$.
Because the positive and negative parts of $\wh X^n_U$ are stochastically bounded, $\{\wh X^n_U\}$ is stochastically bounded in $D$, and therefore, so is $\{\wh Q^n\}$.

{\em Step 2.} We next show that $\{\wh M^n_i\}$, $i=A,S,R$, defined in \eqref{EqMASR}, are each stochastically bounded in $D$. Since $A, S$ and $R$ are independent unit-rate Poisson processes, as $n\tinf$,
\begin{equation}
\label{EqJointASR}
    \Big(n^{-1/2}(A(n\eta)-n\eta), n^{-1/2} (S(n\eta)-n\eta), n^{-1/2}R(n\eta)-n\eta\Big)\Ra \big(B_1, B_2, B_3\big) \qinq D^3.
\end{equation}
In particular, $\wh M^n_A\Ra B_1$ in $\RR$ as $n\tinf$, and is therefore stochastically bounded in $D$.
As $\{\wh Q^n\}$ is stochastically bounded,
\begin{equation*}
    n^{-1}\int^t_0Q^n(s)ds\Ra 0\qinq \RR, \qforallq t \ge 0,
\end{equation*}
implying that $\wh M^n_R\Ra 0\eta$ in $D$ as $n\tinf$.

Finally, since $0\le Z^n_2\le n$,
\begin{equation*}
    |\wh M^n_S(t)|\le \sup_{s\in[0,t]}n^{-1/2}|S(ns)-ns|.
\end{equation*}
As the RHS has a weak limit in $D$, $\{\wh M^n_S\}$ is stochastically bounded in $D$.

{\em Step 3}. We now prove Assertion (i) of the Lemma.
Using \eqref{EqSquareroot} and \eqref{EqMASR}, the diffusion-scaled version of $X^n$ in \eqref{Eq:s} can be expressed as follows.
\begin{equation}
    \label{EqMart2}
      \wh X^n(t)=\wh X^n(0)-\beta^nt-\int^t_0\wh Z^n_2(s)ds-\theta\int^t_0\wh Q^n(s)ds+\wh M^n_A(t)-\wh M^n_S(t)-\wh M^n_R(t).
\end{equation}
Because $\wh Z^n_2\le0$, the inequality $a^-\le (a+b)^-\le |a+b|$ for all $a\in\RR$ and $b\le0$ implies that
\begin{equation*}
    (\wh X^n(t))^-\le |\wh X^n(0)|+|\beta^n|t+\theta\int^t_0\wh Q^n(s)ds+|\wh M^n_A(t)|+|\wh M^n_S(t)|+|\wh M^n_R(t)|.
\end{equation*}
Notice that $\wh X^n(0)=\wh \Phi^n_0(0)$, where $\{\wh \Phi^n_0(0)\}$ is stochastically bounded in $\RR$.
Together with $\beta^n=O(1)$ and the proved stochastic boundedness of $\{\wh Q^n\}$ and $\{\wh M^n_i\}$, $i=A$, $S$, $R$ in $D$, $\{(\wh X^n)^-\}$ is thus stochastically bounded in $D$.
Next, since $(\wh X^n)^+ = \wh Q^n$, the stochastic boundedness of $\{\wh Q^n\}$ implies that $\{(\wh X^n)^+\}$, and in turn $\{\wh X^n\}$, are stochastically bounded in $D$.
Finally, it follows from \eqref{EqMart2} that $\{\int^\eta_0 \wh Z^n_2(s)ds\}$ is stochastically bounded in $D$, finishing the proof of Assertion (i).

{\em Step 4}. The stochastic boundedness in Assertion (i) implies that $n^{-1}\int^\eta_0 Z^n_2(s)ds\Ra \eta$ in $D$ as $n\tinf$.
Together with \eqref{EqJointASR} and the convergence $\wh M^n_R\Ra 0\eta$ in $D$, we obtain
\begin{equation*}
    \left(\wh M^n_A, n^{-1/2}(S(n\eta)-n\eta), n^{-1}\int^\eta_0 Z^n_2(s)ds, \wh M^n_R\right) \Ra (B_1, B_2, \eta, 0\eta)\qinq D^4\qasq n\tinf.
\end{equation*}
Because $\wh M^n_S$ is the composition of $n^{-1/2}(S(n\eta)-n\eta)$ and $n^{-1}\int^\eta_0 Z^n_2(s)ds$, the joint convergence in Assertion (ii) follows from the continuous mapping theorem applied to the composition map, e.g., \cite[Theorem 13.2.2]{whitt2002stochastic}.


{\bf Proof of Assertion (iii)}. We start by showing that $\{\wh w^n\}$ is stochastically bounded in $D$.
To this end, observe that $Q^n(t)$ is the number of customers that arrived during $[t-w^n(t), t]$ and have not abandoned the queue by time $t$, and recall that $R^n(t)$ is the cumulative number of customers that abandoned the queue on $(0, t]$. Hence,
\begin{equation*}
    Q^n(t)\ge A^n(t)-A^n(t-w^n(t))-R^n(t)\ge \lambda^n w^n(t)-R^n(t)-2\sup_{s\in[0,t]}|M^n_A(s)| \quad w.p.1.
\end{equation*}
Now, $\{\wh Q^n\}$, $\{\wh M^n_A\}$ and $\{\wh M^n_R\}$ are stochastically bounded in $D$, $\{n^{-1/2}R^n\}$ is stochastically bounded in $D$ by virtue of \eqref{EqMASR}, and $\lambda^n=O(n)$. Therefore, $\{\wh w^n\}$ is bounded from above by a stochastically bounded sequence. Because $\wh w^n$ is nonnegative, $\{\wh w^n\}$ is stochastically bounded in $D$.

Next, employing the representation in \eqref{Eq:sss}, gives
\begin{align*}
    &\wh Q^n(t)-\wh w^n (t)\\
     =&\; n^{-1/2}\big(A^n(t)-A^n(t-w^n(t))\big)-n^{1/2}w^n(t)\\
    &-n^{-1/2}\int^t_{t-w^n(t)}1\{E^n_{A^n(u)}+T^n_{A^n(u)}\le t\}dA^n(u)\\
     =&\; \wh M^n_A(t)-\wh M^n_A(t-w^n(t))-n^{-1/2}\int^t_{t-w^n(t)}1\{T^n_{A^n(u)}
     \le\; t-E^n_{A^n(u)}\}dA^n(u).
\end{align*}
Since $\wh M^n_A\Ra B_1$ in $D$ as $n\tinf$ and $B_1$ is continuous w.p.1, the stochastic boundedness in $D$ of $\{\wh w^n\}$ implies that $\|w^n\|_t=o_P(1)$ and, in turn, that
\begin{equation*}
    \sup_{s\in[0,t]}|\wh M^n_A(s)-\wh M^n_A(s-w^n(s))|=o_P(1).
\end{equation*}
It is sufficient to show that, for all $t\ge0$,
\begin{equation}
\label{EqT3}
    \sup_{s\in[0,t]}n^{-1/2}\int^s_{s-w^n(s)}1\{T^n_{A^n(u)}\le s-E^n_{A^n(u)}\}dA^n(u)=o_P(1).
\end{equation}
To this end, note that if $u\in(s-w^n(s),s]$ is an arrival epoch, so that $A^n$ has a jump at time $u$, then $E^n_{A^n(u)}=u$ and $s-E^n_{A^n(u)}\le w^n(s)$.
Therefore,
\begin{align}
\label{EqT4}
    0\le& \sup_{s\in[0,t]}n^{-1/2}\int^s_{s-w^n(s)}1\{T^n_{A^n(u)}\le t-E^n_{A^n(u)}\}dA^n(u)\\
    \le& \sup_{s\in[0,t]}n^{-1/2}\int^s_{s-w^n(s)} 1\{T^n_{A^n(u)}\le w^n(s)\}dA^n(u)\nonumber\\
    \le& \sup_{s\in[0,t]}n^{-1/2}\int^{s+n^{1/3}-w^n(s)}_{s-w^n(s)} 1\{T^n_{A^n(u)}\le n^{-1/3}\}dA^n(u)++A^n(t)1\{\|w^n\|_t\ge n^{-1/3}\}\nonumber\\
    \le& \sup_{s\in[0,t]}n^{-1/2}(F^n(s+n^{-1/3})-F^n(s))+A^n(t)1\{\|w^n\|_t\ge n^{-1/3}\}, \quad w.p.1,\nonumber
\end{align}
where
\begin{equation*}
F^n(t):=\int^{t-w^n(0)}_{-w^n(0)}1\{T^n_{A^n(u)}\le n^{-1/3}\}dA^n(u), \qforq t\ge0,
\end{equation*}
and the last inequality uses $s-w^n(s) \ge -w^n(0)$ for all $s\ge0$.
Since the sequence of patience times $\{T^n_j:j\ge1\}$ is independent of the arrival process $A^n$, the process $F^n$ is a Poisson process with rate
\begin{equation*}
m^n:=\lambda^nP(T\le n^{-1/3})=\lambda^n(1-e^{-\theta n^{-1/3}})=\theta n^{2/3}+O(n^{1/3}).
\end{equation*}
It follows from Poisson FCLT that $\wh F^n:=n^{-1/3}(F^n-m^n\eta)\Ra \sqrt{\theta}B$ in $D$ as $n\tinf$, where $B$ is a standard Brownian motion, and therefore,
\begin{equation}
\label{EqT5}
    \sup_{s\in[0,t]}n^{-1/2}(F^n(s+n^{-1/3})-F^n(s))\le 2n^{-1/6}\|\wh F^n\|_{t+1}+n^{-5/6}m^n=o_P(1).
\end{equation}
Now, $\{w^n\}$ being stochastically bounded in $D$ implies that $P(\|w^n\|_t\ge n^{-1/3})$ is asymptotically negligible as $n\tinf$ for any $t\ge0$. As a result, $A^n(t)1\{\|w^n\|_t\ge n^{-1/3}\}=o_P(1)$ for all $t \ge 0$ which, together with \eqref{EqT4} and \eqref{EqT5}, implies \eqref{EqT3}, from which Assertion (iii) follows.

{\bf Proof of Assertion (iv)}.
Fix $t\ge0$ and take $N=n^{1/12}$. Let
$$w^n_N:=w^n\wedge (Nn^{-1/2}) \qandq \wh w^n_N:=n^{-1/2} w^n_N.$$
Let $U^n_N$ be the following truncation of the process $U^n$ defined via \eqref{Un}: For $s_j$ denoting the $j$th departure epoch from service and for the filtration $\mathcal F^n$ in \eqref{EqFiltration}, take $$U^n_N(s_j)=S_w(j) \qifq Q^n(s_j-)>0 \text{ and } w^n(s_j-)<Nn^{-1/2},$$
where $S_w(j)$ denotes the phase-$1$ service time of the customer that enters service at time $s_j$;
if $Q^n(s_j-)>0$ and  $w^n(s_j-) \ge Nn^{-1/2}$, then for $x > 0$,
\begin{equation*}
P(U^n_N(s_j)\le x|\mathcal F^n_{s_j-},\; D^n(s_j)>D^n(s_j-))=p(x;Nn^{-1/2}),
\end{equation*}
and finally,
$$U^n_N(s_j) = 0 \qifq Q^n(s_j-)=0.$$
In between departures from service, $U^n_N$ is a constant.
Then,
\begin{equation}
\label{EqEUN}
  E[U^n_N(u)\wedge (t-u)|\mathcal F^n_{u-}]=\Phi(t-u, w^n_N(u-)), \qforq t, u \ge 0.
\end{equation}
Let
\begin{equation}
\label{E1nst}
  \mathcal{E}^n_{1N}(s,t):= \int^s_0U^n_N(u)\wedge(t-u)dD^n(u) -\int^s_0\Phi(t-u,w^n_N(u-))Z^n_2(u)du, \quad t\ge s\ge0,
\end{equation}
and note that $\{\mathcal E^n_{1N}(s, \tau):s\in[0,t]\}$ is an $\mathcal F^n$-martingale because $D^n-\int^\eta_0 Z^n_2(s)ds$ is an $\mathcal F^n$-martingale.

Fix $t>0$ and take $\varepsilon=n^{-1/3}t$, so that $N^4\varepsilon=t$. For $\mathcal E^n_1$ in \eqref{Eq:E1}, it holds that
\begin{equation} \label{EqDE10}
\begin{split}
      \|\mathcal{E}^n_1\|_t
  & \le \sup\{|\mathcal E^n_1(s)-\mathcal E^n_{1N}(s,s)|:s\in[0,t]\} \\
  & \quad +\sup\{ |\mathcal{E}^n_{1N}(i\varepsilon, i\varepsilon)|:0\le i\le N^4-1\} \\
  & \quad +\sup\{|\mathcal{E}^n_{1N}(s,s)-\mathcal{E}^n_{1N}(i\varepsilon,i\varepsilon)|:0\le i\le N^4-1, s\in[i\varepsilon, (i+1)\varepsilon]\}.
\end{split}
\end{equation}
We next show that the three terms in the RHS of \eqref{EqDE10} are $o_P(n^{1/2})$, starting with the first term.
To this ens, note that $\|w^n-w^n_N\|_t=0$ whenever $\|w\|_t\le n^{-1/2}N$, and therefore, recalling that $N=n^{1/12}$,
\begin{equation*}
    P(\sup_{s\in[0,t]}|\mathcal E^n_1(s)-\mathcal E^n_{N1}(s,s)|>0)\;\le\; P(\|w^n\|_t> n^{-1/2}N)\;\le\; P(\|\wh w^n\|_t> N) \ra 0,
\end{equation*}
as $n\tinf$, where the latter limit holds due to the stochastic boundedness of $\{\wh w^n\}$ in $D$.
Thus, the first term on the RHS of \eqref{EqDE10} is $o_P(n^{1/2})$.

We estimate the second term on the RHS of \eqref{EqDE10} by bounding $E[\mathcal E^n_{1N}(\tau, \tau)^2]$ from above for any $\tau\in[0,t]$.
To this end, note that the quadratic variation of the martingale $\{\mathcal E^n_{1N}(s, \tau): s\in[0,\tau]\}$, denoted by $[\mathcal E^n_{1N}(\;\cdot\;, \tau)]$, satisfies
\begin{equation*}
    \left[\mathcal E^n_{1N}(\;\cdot\;, \tau)\right](s)=\int^s_0 \Big(U^n_N(u)\wedge (\tau-u)\Big)^2dD^n(u)\le \tau \int^s_0U^n_N(u)\wedge (\tau-u)dD^n(u),
\end{equation*}
where the last inequality utilizes the inequality $U^n_N(u)\wedge (\tau-u)\le \tau$ for all $u\in[0, \tau]$.
Therefore,
\begin{align}
\label{EqEn1N2}
    E[\mathcal E^n_{1N}(\tau, \tau)^2] &= E\Big[\left[\mathcal E^n_{1N}(\;\cdot\;, \tau)\right](\tau)\Big]\\
    &\le \tau E\Big[ E\Big[\int^\tau_0 U^n_N(u)\wedge(\tau-u)|\mathcal F^n_{u-}\Big]dD^n(u)\Big]\nonumber\\
    &= \tau E\Big[\int^\tau_0 \Phi(\tau-u, w^n_N(u-)dD^n(u)\Big] \nonumber\\
    &\le \theta \tau n^{-1/2}N E[D^n(\tau)] \nonumber \\
    &\le \theta \tau^2 n^{1/2} N, \nonumber
\end{align}
where the second equality follows from \eqref{EqEUN}, and the second inequality follows from Lemma \ref{LemPhi}(i), because $w^n_N\le n^{-1/2}N$.
Taking $\tau = i\varepsilon\le t$ for $i=1,2, \cdots, N^4-1$,
\begin{equation*}
    E\Big[\Big(\sup\{ |\mathcal{E}^n_{1N}(i\varepsilon, i\varepsilon)|:0\le i\le N^4-1\}\Big)^2\Big]\le E\Big[\sum^{N^4-1}_{i=1} |\mathcal{E}^n_{1N}(i\varepsilon, i\varepsilon)|^2]\le \theta t^2 N^5n^{1/2}=o_P(n).
\end{equation*}
It thus follows from Markov's inequality that $\sup\{ |\mathcal{E}^n_{1N}(i\varepsilon, i\varepsilon)|:0\le i\le N^4-1\}=o_P(n^{1/2})$.

To estimate the asymptotic order of the third term on the RHS of \eqref{EqDE10}, note that $D^n$ is nondecreasing, $Z^n_2$ and $U^n_N$ are nonnegative, and thus
\begin{equation*}
  \int^s_0U^n_N(u)\wedge (s-u)dD^n(u)\qandq
  \int^s_0 \Phi(s-u, w^n_N(u-))Z^n_2(u)du
\end{equation*}
are nondecreasing in $s$.
Therefore, for each $i$ and $s\in[i\varepsilon, (i+1)\varepsilon]$,
\begin{equation} \label{EqDE11}
\begin{split}
  \mathcal{E}^n_{1N}(i\varepsilon, i\varepsilon)-\mathcal{E}^n_{1N}(s,s)\le& \int^s_0\Phi(s-u, w^n_N(u-))dZ^n_2(u)- \int^{i\varepsilon}_0\Phi(i\varepsilon-u, w^n_N(u-))dZ^n_2(u) \\
  \mathcal{E}^n_{1N}(s, s)-\mathcal{E}^n_{1N}(i\varepsilon, i\varepsilon)\le& \int^{s}_0U^n_N(u)\wedge (s-u)dD^n(u)
  -\int^{i\varepsilon}_0U^n_N(u)\wedge (i\varepsilon-u)dD^n(u).
  \end{split}
\end{equation}

We first estimate the RHS of the first inequality in \eqref{EqDE11}. For $s\in[i\varepsilon,(i+1)\varepsilon]$,
\begin{align*}
  &\int^s_0\Phi(s-u, w^n_N(u-))dZ^n_2(u)- \int^{i\varepsilon}_0\Phi(i\varepsilon-u, w^n_N(u-))dZ^n_2(u)\nonumber\\
& = \int^{s}_{i\varepsilon}\Phi(s-u, w^n_N(-u))Z^n_2(u)du
+\int^{i\varepsilon}_{0}\Big(\Phi(s-u, w^n_N(u-))
-\Phi(i\varepsilon-u, w^n_N(u-))\Big)Z^n_2(u)du\nonumber\\
& \le \int^{(i+1)\varepsilon}_{i\varepsilon}\theta w^n_N(u-)Z^n_2(u)du
+\int^{i\varepsilon}_{0}\theta w^n_N(u-)\Big(\frac{s-i\varepsilon}{N^2\varepsilon}+1\{i\varepsilon-u\le N^2\varepsilon\}\Big)Z^n_2(u)du\nonumber\\
& \le \theta n^{1/2}N\varepsilon +\theta n^{1/2}N \int^{i\varepsilon}_{0}\Big(N^{-2}+1\{i\varepsilon-u\le N^2\varepsilon\}\Big)du\nonumber\\
& \le \theta n^{1/2}N^{-1}t +\theta n^{1/2}N (N^{-2}t+N^2\varepsilon)\nonumber\\
& = 3\theta n^{1/2}N^{-1}t,
\end{align*}
where the first inequality above follows from Lemma \ref{LemPhi}(i) with $c=N^2\varepsilon$;
the second inequality utilizes the inequalities $Z^n_2\le n$, $w^n_N\le Nn^{-1/2}$ and $s\le (i+1)\varepsilon$; and the third inequality holds because $N\ge 1$ and $\varepsilon=t/N^4$.
As a result, for all $t \ge 0$, $0 \le i < N^4$ and $s\in[i\varepsilon,(i+1)\varepsilon]$,
\begin{equation}
\label{EqDE12}
    \mathcal{E}^n_{1N}(i\varepsilon, i\varepsilon)-\mathcal{E}^n_{1N}(s,s)\le 3\theta n^{1/2}N^{-1}t.
\end{equation}

To estimate the the second inequality in \eqref{EqDE11}, take $c=N^2\varepsilon$ in Lemma \ref{LemPhi}(i) to obtain
\begin{align} \label{EqDE13}
 &\mathcal{E}^n_{1N}(s,s)-\mathcal{E}^n_{1N}(i\varepsilon,i\varepsilon) \\
  & \le \int^{s}_{i\varepsilon}U^n_N(u)\wedge(s-u)dD^n(u) \nonumber\\
  & \quad +\int^{i\varepsilon}_{0}\Big((s-i\varepsilon)1\{U^n_N(u)\wedge t\ge N^2\varepsilon\}+(U^n_N(u)\wedge t) 1\{i\varepsilon-u\le N^2\varepsilon\}\Big)dD^n(u)\nonumber\\
  & \le  \int^{(i+1)\varepsilon}_{(i-N^2)^+\varepsilon}(U^n_N(u)\wedge t)dD^n(u)+\varepsilon\int^{t}_{0}1\{(U^n_N(u)\wedge t)\ge N^2\varepsilon\}dD^n(u),\nonumber
\end{align}
for $s\in[(i\varepsilon, (i+1)\varepsilon]$.
The first term on the RHS of \eqref{EqDE13} can be bounded as follows,
\begin{align*}
    &\int^{(i+1)\varepsilon}_{(i-N^2)^+\varepsilon}(U^n_N(u)\wedge t)dD^n(u)\\
    & = \int^{(i+1)\varepsilon}_{(i-N^2)^+\varepsilon}\Phi(t, w^n_N(u-))Z^n_2(u)du+\mathcal E^n_{1N}((i+1)\varepsilon,t)-\mathcal E^n_{1N}((i-N^2)^+\varepsilon,t)\\
    & \le \int^{(i+1)\varepsilon}_{(i-N^2)^+\varepsilon}\theta w^n_N(u-)Z^n_2(u)du+2\|\mathcal E^n_{1N}(\eta,t)\|_t\\
    & \le (N^2+1)\varepsilon \theta N n^{1/2}+2\|\mathcal E^n_{1N}(\eta,t)\|_t\\
    & \le 2\theta N^{-1}n^{1/2}t+2\|\mathcal E^n_{1N}(\eta,t)\|_t,
\end{align*}
so that, for all $t\ge0$, $0\le i<N^4$, and $s\in[i\varepsilon, (i+1)\varepsilon]$,
\begin{equation*}
    \mathcal{E}^n_{1N}(s,s)-\mathcal{E}^n_{1N}(i\varepsilon,i\varepsilon)\le 2\theta N^{-1}n^{1/2}t+2\|\mathcal E^n_{1N}(\eta,t)\|_t+\varepsilon\int^{t}_{0}1\{(U^n_N(u)\wedge t)\ge N^2\varepsilon\}dD^n(u).
\end{equation*}
Together with \eqref{EqDE12}, this implies that
\begin{equation} \label{EqDE14}
\begin{split}
  &\sup\{|\mathcal{E}^n_{1N}(s,s)-\mathcal{E}^n_{1N}(i\varepsilon,i\varepsilon)|:0\le i< N^4, s\in[i\varepsilon,(i+1)\varepsilon]\} \\
  & \le 3\theta N^{-1}n^{1/2}t+2\|\mathcal E^n_{1N}(\eta,t)\|_t+\varepsilon\int^{t}_{0}1\{(U^n_N(u)\wedge t)\ge N^2\varepsilon\}dD^n(u).
  \end{split}
\end{equation}
Using Doob's martingale inequality and then \eqref{EqEn1N2},
\begin{equation*}
    E[\|\mathcal E^n_{1N}(\eta, t)\|^2_t]\le 4E[\mathcal E^n_{1N}(t, t)^2]\le 4\theta t^2 n^{1/2}N=o(n),
\end{equation*}
and, due to Markov's inequality, $\|\mathcal E^n_{1N}(\eta,t)\|_t=o_P(n^{1/2})$.
Finally,
\begin{align*}
    &\varepsilon E\Big[\int^{t}_{0}1\{(U^n_N(u)\wedge t)\ge N^2\varepsilon\}dD^n(u)\Big]\\
    &= \varepsilon E\Big[\int^{t}_{0}P\Big((U^n_N(u)\wedge t)\ge N^2\varepsilon|\mathcal F^n_{u-}\Big)dD^n(u)\Big]\\
    &\le N^{-2}E\Big[\int^{t}_{0}E[U^n_N(u)\wedge  t|\mathcal F^n_{u-}]dD^n(u)\Big]\\
    &= N^{-2} E\Big[\int^{t}_{0}\Phi(t, w^n_N(u-))dD^n(u)\Big]\\
    &\le \theta N^{-1} n^{-1/2}E[D^n(t)]\le \theta N^{-1}n^{1/2}t,
\end{align*}
where the first inequality utilizes Markov's inequality and the second inequality follows from Lemma \ref{LemPhi}(i) together with $w^n_N\le Nn^{-1/2}$.
Therefore, applying Markov's inequality once again,
\begin{equation*}
    \varepsilon\int^{t}_{0}1\{(U^n_N(u)\wedge t)\ge N^2\varepsilon\}dD^n(u)=o_P(n^{1/2}).
\end{equation*}
Together with $\|\mathcal E^n_{1N}(\eta,t)\|_t=o_P(n^{1/2})$ and \eqref{EqDE14}, we have shown that
\begin{equation*}
    \sup\{|\mathcal{E}^n_{1N}(s,s)-\mathcal{E}^n_{1N}(i\varepsilon,i\varepsilon)|:0\le i< N^4, s\in[i\varepsilon,(i+1)\varepsilon]\}=o_P(n^{1/2}).
\end{equation*}
As a result, all three terms on the RHS of \eqref{EqDE10} are $o_P(n^{1/2})$, implying that $\|\mathcal E^n_1\|_t=o_P(n^{1/2})$, as stated.

{\bf Proof of Assertion (v).}
Fix $t\ge0$ and $\varepsilon\in[0,t]$. We write $\mathcal{E}^n_2= \mathcal{E}^n_{21}+\mathcal{E}^n_{22}$ for
\begin{align*}
    &\mathcal{E}^n_{21}(u):=\int^{u-\varepsilon}_0\Phi(u-s, w^n(s-))Z^n_2(s)ds+\int^{u-\varepsilon}_0 Q^n(s)\phi(u-s)ds-\theta(1-\gamma)\int^{u-\varepsilon}_0 Q^n(s)ds; \\
    &\mathcal{E}^n_{22}(u):=\int^u_{u-\varepsilon}\Phi(u-s,w^n(s-))Z^n_2(s)ds
    +\int^u_{u-\varepsilon}Q^n(s)\phi(u-s)ds-\theta(1-\gamma)\int^u_{u-\varepsilon}Q^n(s)ds.
\end{align*}
For all $s\ge0$ and $u\ge0$, it holds that
\begin{align*}
    &|\Phi(u, w^n(s))Z^n_2(s)-Q^n(s)\phi(u)-\theta(1-\gamma)Q^n(s)|\\
    &\le n|\Phi(u, w^n(s))-w^n(s)\phi(u)-\theta(1-\gamma)w^n(s)|+ \Phi(u, w^n(s))\big(n-Z^n_2(s)\big)\\
    & \quad +|Q^n(s)-nw^n(s)|(\phi(u)+\theta).
\end{align*}
It follows from Lemma \ref{Lemphi}(i) that $\phi(s)\le K$ for all $s>0$ and from Lemma \ref{LemPhi}(i) that $0\le \Phi(u,w)\le \theta w$ for all $u\ge0$ and $w\ge0$ which, together with the fact that $\wh Z^n_{2}=n^{-1/2}(Z^n_{22}-n)\le 0$, imply that, w.p.q and for all $u \in [0,t]$,
\begin{align*}
    |\mathcal{E}^n_{21}(u)|&\le  nt\sup_{s\in[0,t], u\in[\varepsilon,t]}|\Phi(u,w^n(s))-\phi(u)w^n(s)-\theta(1-\gamma)w^n(s)|\\
    &\quad +\theta n^{1/2}\|w^n\|_t\Big|\int^t_0\wh Z^n_2(s)ds\Big| +t(K+\theta)\|Q^n-nw^n\|_t
\end{align*}
and
\begin{equation*}
    |\mathcal{E}^n_{22}(u)| \le \varepsilon \theta n\|w^n\|_t+\varepsilon(K+\theta)\|Q^n\|_t.
\end{equation*}
Therefore,
\begin{equation} \label{eqEn2}
\begin{split}
    \|\mathcal{E}^n_{2}\|_t&\le  nt\sup_{s\in[0,t], u\in[\varepsilon,t]}|\Phi(u,w^n(s))-\phi(u)w^n(s)-\theta(1-\gamma)w^n(s)| \\
    & \quad +\theta n^{1/2} \|w^n\|_t\Big\| \int^\eta_0\wh Z^n_2(s)ds\Big\|_t+t(K+\theta)\|Q^n-nw^n\|_t+\varepsilon\theta n\|w^n\|_t+\varepsilon(K+\theta)\|Q^n\|_t.
    \end{split}
\end{equation}
To bound the first term on the RHS of the inequality in \eqref{eqEn2}, note that by Lemma \ref{LemPhi}, there exists $w_0 > 0$ such that
\begin{equation*}
    |\Phi(u, w)-w\phi(u)-\theta(1-\gamma)w|\le \varepsilon w, \qforq u\ge\varepsilon\qandq w\in[0, w_0],
\end{equation*}
implying that on the event $\{\|w^n\|_t\le w_0\}$,
\begin{align*}
   nt \sup_{s\in[0, t], u\in[\varepsilon,t]}|\Phi(u, w^n(s))-w^n(s)\phi(u)-\theta(1-\gamma)w^n(s)|\le\varepsilon nt\|w^n\|_t.
\end{align*}
Since $P(\|w^n\|_t\le w)\ra1$ as $n\tinf$ for any $w > 0$, it holds that
\begin{equation} \label{limProb11}
   \lim_{n\tinf} P\Big(nt\sup_{s\in[0, t], u\in[\varepsilon,t]}|\Phi(u, w^n(s))-w^n(s)\phi(u)-\theta(1-\gamma)w^n(s)|\le\varepsilon n t \|w^n\|_t\Big) = 1.
\end{equation}
To bound the second and third terms on the RHS of \eqref{eqEn2}, we exploit the fact that, by Assertion (i) and (iii) proved above,
\begin{align*}
    &\|Q^n\|_t=O_P(n^{1/2}), \quad\int^\eta_0\wh Z^n_2(s)ds=O_P(1),\\
    &\|w^n\|_t=O_P(n^{-1/2}) \qandq \|Q^n-nw^n\|_t=o_P(n^{1/2}),
\end{align*}
implying that
\begin{equation} \label{limProb12}
    \lim_{n\tinf}P\Big(\theta n^{1/2} \|w^n\|_t\Big\| \int^\eta_0\wh Z^n_2(s)ds\Big\|_t+t(K+\theta)\|Q^n-nw^n\|_t\le \varepsilon n^{1/2}\Big) = 1.
\end{equation}
Using \eqref{limProb11} and \eqref{limProb12} in \eqref{eqEn2} gives
\begin{equation*}
    \lim_{n\tinf} P\Big(\|\mathcal E^n_2\|_t\le \varepsilon n (t+\theta)\|w^n\|_t+\varepsilon n^{1/2}+ \varepsilon(K+\theta) \|Q^n\|_t\Big) = 1,
\end{equation*}
and since $Q^n=O_P(n^{1/2})$, $w^n=O_P(n^{-1/2})$ and $\varepsilon > 0$ is arbitrary, it holds that $\|\mathcal E^n_2\|_t = o_P(n^{1/2})$, from which the statement of Assertion (v) of the lemma follows.
\hfill$\square$


\subsection{Proof of Lemma \ref{lemTight}} \label{secProofTight}
We now prove the last remaining result.

{\em Proof of Lemma \ref{lemTight}.}
We prove both assertions by establishing sample-path stochastic-order bounds for $X^n$ via coupling arguments.

\paragraph*{Proof of Assertion (i)}
Recall that $\mathcal P^n$ denotes the system under consideration, whose number-in-system process is $X^n$. Let $\mathcal{L}^n$ denote a loss system, having no buffer for waiting customers, so that any arrival that finds all agents busy is lost, and let $X^n_L$ be the number-in-system process in $\mathcal L^n$. We first show that $X^n\ge_{st.} X^n_L$ by coupling the two systems $\mathcal P^n$ and $\mathcal L^n$ on the same probability space in such a way that the ordering of the two number-in-system processes holds w.p.1 for all $t \ge 0$.
To this end, we give the two systems the same arrival stream, take $X^n(0)= X^n_L(0)=0$, and sequentially construct the coupling based on the sequence of inter-arrival times $\{[a_k, a_{k+1}] : k \ge 1\}$, where $a_k$ denotes the arrival epoch of the $k$th customer to the two systems.
It is thus sufficient to show that, for the two coupled systems, if $X^n(a_k-)\ge X^n_L(a_k-)$ holds w.p.1 for some $k$, then $X^n(t)\ge X^n_L(t)$ w.p.1 for all $t\in [a_k, a_{k+1})$, from which it follows that the statement holds for all $t\ge0$ by induction.

Take the induction hypothesis that $X^n(a_k-) \ge X^n_L(a_k-)$ w.p.1. Then under this induction hypothesis it must hold that $X^n(a_k)\ge X^n_L(a_k)$ w.p.1. Indeed, if $X^n_L(a_k-)=n$, then customer $k$ is rejected and does not enter system $\mathcal{L}^n$, implying that $X^n(a_k)\ge X^n_L(a_k)$; if both $X^n_L(a_k-) < n$ and $X^n(a_k-)<n$, then customer $k$ is admitted to system $\mathcal{L}^n$ and system $\mathcal{P}^n$, so that $X^n_L(a_k) \ge X^n(a_k)$.
To show that $X^n(t)\ge X^n_L(t)$ holds w.p.1 for all $t\in(a_k, a_{k+1}]$, let $X'^n_L$ be the number-in-system process in system $\mathcal{L}^n$ with the arrivals ``turned off'' after the $k$th arrival, so that $X'^n_L(a_k + \;\cdot\;)$ is a pure death process on $\{0, 1, \dots, X'^n_L(a_k)\}$, with $0$ being an absorbing state, with death rate $d_L(j) = j$ at state $j > 0$. Clearly,
\begin{equation}
  \label{EqX'XJ}
X^n_L(t)=X'^n_L(t) \text{ w.p.1 for all } t \in [a_k, a_{k+1}].
\end{equation}
Similarly, let $X'^n$ be the number-in-system process in system $\mathcal{P}^n$ with the arrivals ``turned off'' immediately after the $k$th arrival.
Then $X'^n(a_k+\;\cdot\;)$ is a pure-jump process with negative unit-size jumps, state space $\{0, 1,  \dots, X^n(a_k)\}$ and with $0$ being an absorbing state. In this case as well, it clearly holds that
\begin{equation}
  \label{EqX'X}
  X^n(t)=X'^n(t) \text{ w.p.1 for all } t \in[a_k, a_{k+1}].
\end{equation}
For $j = 0, 1, \dots, X'^n(a_k)$, let $\Delta_j$ denote the sojourn time of $X'^n(a_k+\;\cdot\;)$ in state $j$. On the event $\{X'(t)=j\}$, it holds that, for all $t\in[a_k,\infty)$,
\begin{itemize}
  \item [(i)] The number of customers in queue is $\max\{j-n,0\}$. For each waiting customer, the hazard function of the {\em remaining} patience is $\theta$.
  \item [(ii)] The number of customers in service is $j \wedge n$.
  For each customer that is being served, the hazard function of the remaining service time is bounded from above by $1$ (by Lemma \ref{LemHazard}).
\end{itemize}
Then $\Delta_j$ is stochastically bounded from above by an exponentially distributed random variable with rate $d(j)$, where
\begin{equation*}
  d(j):=\theta\max\{j-n,0\}+ j \wedge n,\qforq j=0,1,2,\cdots X'^n_L(a_k);
\end{equation*}
in particular, $d(j) = d_L(j)$ for $j \le n$, so that the sojourn time $\Delta_j$ is bounded from above by the sojourn time of $X'^n_L$ in state $j\le n$.
Now, since $X'^n_L(a_k) \le X'^n(a_k)$ w.p.1 according to the induction hypothesis, the ordering of the sojourn times in each state implies that, if the two processes are at the same state, a jump of $X'^n_L$ out of that state will precede the corresponding jump of $X'^n$, if we use a common uniform random variable to generate the sojourn times of the two processes in that state. Hence, we can ensure that the ordering between the two processes is maintained throughout, namely, that $X'^n_L(a_k+t)\le X'^n(a_k+t)$ holds w.p.1 for all $t\ge0$.
Since $a_{k+1}-a_k$ is independent of $(X'^n_L(a_k+\cdot), X'^n(a_k+\cdot))$, \eqref{EqX'XJ} and \eqref{EqX'X} imply that $X^n_L(a_{k+1}-)\le X^n(a_{k+1}-)$ w.p.1 for the two coupled systems, implying that $X^n_L(t)\le X^n(t)$ w.p.1 for all $t\ge0$.

Next, denote by $X^n_L(\infty)$ the number of customers in system $\mathcal L^n$ in steady state.
Because $X^n_L$ is a finite and irreducible CTMC, $X^n_L(t)\Ra X^n_L(\infty)$ as $t\tinf$.
Therefore, the weak convergence $X^n(t)\Ra X^n(\infty)$ as $t\tinf$ established in Lemma \ref{lemErgodic-Xn}, implies that $X^n(\infty)\ge_{st.}X^n_L(\infty)$ since stochastic order is maintained under weak convergence by \cite[Proposition 3]{kamae1977stochastic}.
Clearly, $X^n_L(\infty)\le n$ w.p.1.
Also, $Z^n(\infty)=\min\{X^n(\infty),n\}\ge_{st.} \min\{X^n_L(\infty), n\}=X^n_L(\infty)$, implying that
\begin{equation*}
    E[Z^n(\infty)]\ge E[X^n_L(\infty)] \qforallq n\in \ZZ_+.
\end{equation*}
Let $\nu^n_L$ denote the stationary rate at which arrivals are blocked from entering system $\mathcal{L}^n$, and are thus lost. Since there is no waiting in $\mathcal L^n$, customers that enter the system have service time that is exponentially distributed with rate $1$. Thus,
\begin{equation*}
    \lambda^n=\nu^n_L+E[X^n_L(\infty)].
\end{equation*}
It is well-known (see, e.g., \cite[Equation (17)]{whitt1984heavy}) that $\nu^n_L=O(n^{1/2})$, from which it immediately follows that
$\lambda^n-E[X^n_L(\infty)]=O(n^{1/2})$, implying that $E[\wh Z^n(\infty)]=O(1)$ and, in turn, that
$$E[|\wh Z^n(\infty)|]=-E[\wh Z^n(\infty)]=O(1).$$

\paragraph*{Proof of Assertion (ii)}
We consider the two cases, $\beta > 0$ and $\gamma > 0$, separately, starting with the former.

{\bf Case 1: $\mathbf{\beta>0}$. }
Consider the system $\mathcal U^n$ defined for the coupling in the proof of Lemma \ref{LemCoupling}, and let $\mathcal P^n$ denote the system under consideration, as above.
We initialize both systems $\mathcal U^n$ and $\mathcal P^n$ empty, so that $\mathcal U^n$ is an $M/M/n$ system.
By Lemma \ref{LemCoupling}, $X^n\le_{st.} X^n_U$, and since $\beta>0$, there exists $n_0$ such that $\lambda^n<n$ for all $n>n_0$, implying that system $\mathcal{U}^n$ is an ergodic $M/M/n$ system. Thus, for all $n>n_0$, there exists a unique stationary distribution, such that, for a random variable $X^n_U(\infty)$ having that unique stationary distribution, it holds that $X^n_U(t)\Ra X^n_U(\infty)$ as $n\tinf$. Further, by Lemma \ref{lemErgodic-Xn}, $X^n(t) \Ra X^n(\infty)$ as $t\tinf$.
As a result, $X^n(\infty)\le_{st.} X^n_U(\infty)$ by \cite[Proposition 3]{kamae1977stochastic}.
Now,
\begin{equation*}
    Q^n(\infty)=\max\{X^n(\infty)-n,0\}\qandq Q^n_U(\infty)=\max \{X^n_U(\infty)-n,0\},
\end{equation*}
where $Q^n_U(\infty)$ is the stationary queue length of system $\mathcal{U}^n$,
so that $E[Q^n(\infty)]\le E[Q^n_U(\infty)]$.
Since $\mathcal U^n$ is an $M/M/n$ operating under SRS, $E[Q^n_U(\infty)]=O(n^{1/2})$ by \cite[Corollary 1]{halfin1981heavy}, implying that $E[\wh Q^n(\infty)]=n^{-1/2}E[Q^n(\infty)]=O(1)$.

{\bf Case 2: $\mathbf{\gamma>0}$. }
To show that $E[\wh Q^n(\infty)]=O(1)$, let $V^n(\infty)$ be the {\em offered waiting time} of a customer arriving in steady state, namely, the waiting time that such a customer would have to wait if he had infinite patience.
With $S$ denoting the service time of a generic customer, an arrival that is admitted to the system and ends up in service contributes to the workload $S$ time units. Hence, the rate at which {\em actual work} (namely, work that ends up being processed) is added to the system is $\lambda E[1\{V^n(\infty)\le T\}S]$. On the other hand, each working agent reduces the workload at a constant rate $1$, so that the agent pool reduces the workload at an instantaneous rate $z$ when there are $z$ agents working. In steady state, the rate at which the actual work arrives is equal to the rate at which work departs from service, so that
\begin{equation}
  \label{EqEZStationary}
  E [Z^n(\infty)] = \lambda^n E[1\{V^n(\infty)\le T\} S].
\end{equation}
Note that $V^n(\infty)$ is independent of the bivariate $(S, T)$.
It then follows from Lemma \ref{LemHazard} that $E[S|T>V^n(\infty)]>1$, and in turn,
\begin{equation*}
    E [Z^n(\infty)] \ge \lambda^n E[S|T>V^n(\infty)]P(T>V^n(\infty))\ge\lambda^nP(T>V^n(\infty)).
\end{equation*}
Next, an arriving customer waits in queue for $T \wedge V^n(\infty)$ time units, and Little's law implies that
\begin{equation}
    \label{EqLittle}
    E[Q^n(\infty)]=\lambda^n E[T \wedge V^n(\infty)].
\end{equation}
Since $\gamma>0$, it follows from \eqref{gamma} that, for some $v_0 > 0$,
\begin{equation*}
    E[1\{T>v\}S]\le E[1\{T>0\}S]- (\theta\gamma/2)v \qforallq v\in[0, v_0].
\end{equation*}
From the facts that
\begin{equation*}
    E[1\{T>v_2\}S]\le E[1\{T>v_1\}S] \qforallq v_2\ge v_1\ge0, \qandq E[1\{T>0\}S]=E[S]=1,
\end{equation*}
it follows that
\begin{equation*}
    E[1\{T>v\}S]\le 1- (\theta\gamma/2)\min\{v, v_0\}, \qforallq v\ge0.
\end{equation*}
Taking $v=V^n(\infty)$, rearranging terms in the latter inequality, and combining it with \eqref{EqEZStationary}, we get
\begin{equation*}
  (\theta\gamma)E[\min\{V^n(\infty), v_0\}]/2\le 1-E[1\{T>V^n(\infty)\} S]\le  1-E [Z^n(\infty)]/\lambda^n.
\end{equation*}
Because $\gamma>0$ and $E[\wh Z^n(\infty)]=O(1)$, as was proved above, it holds that $E[\min\{V^n(\infty), v_0\}]=O(n^{-1/2})$.
By Markov's inequality,
\begin{equation*}
    P(V^n(\infty)> v_0) \le v_0^{-1}E[\min\{V^n(\infty),v_0\}]=O(n^{-1/2}).
\end{equation*}
Therefore, it follows from \eqref{EqLittle} that
\begin{align*}
    E[\wh Q^n(\infty)]
    &=n^{-1/2}\lambda ^nE[\min\{V^n(\infty), T\}]\\
    &= n^{-1/2}\lambda^n E[\min\{V^n(\infty), T\}1\{V^n(\infty)\le v_0\}]\\
    & \quad +n^{-1/2}\lambda^nE[\min\{V^n(\infty), T\}1\{V^n(\infty)>v_0\}]\\
    &\le n^{-1/2}\lambda ^n E[V^n(\infty)1\{V^n(\infty)\le v_0\}]+ n^{-1/2}\lambda^n E[T1\{V^n(\infty)>v_0\}]\\
    &\le  n^{-1/2}\lambda^n E[\min\{V^n(\infty), v_0\}]+\theta^{-1}n^{-1/2}\lambda^n P(V^n(\infty)>v_0)\\
    &=O(1),
\end{align*}
as stated. \hfill $\square$

\bibliographystyle{imsart-number} 
\bibliography{bibfile}       


\end{document}